\documentclass[12pt,a4paper,reqno]{amsart}

\allowdisplaybreaks[4]
\renewcommand{\baselinestretch}{1.4}
\let\origfootnotesize\footnotesize
\renewcommand{\footnotesize}{\def\baselinestretch{1}\origfootnotesize}

\usepackage{appendix}
\usepackage{xspace}
\usepackage{mathrsfs}
\usepackage{amsmath}
\usepackage{amsfonts}
\usepackage{amssymb}
\usepackage{amsthm}
\usepackage{enumerate}
\usepackage[abbrev]{amsrefs}

\usepackage{hyperref}

\theoremstyle{definition}
\newtheorem{definition}{Definition} 
\theoremstyle{plain}
\newtheorem{theorem}[definition]{Theorem}
\newtheorem{corollary}[definition]{Corollary}
\newtheorem{lemma}[definition]{Lemma}
\newtheorem{proposition}[definition]{Proposition}
\theoremstyle{remark}
\newtheorem{remark}[definition]{Remark}

\newtheorem{example}[definition]{Example}

\DeclareMathOperator\USC{USC}
\DeclareMathOperator\LSC{LSC}

\DeclareMathOperator\BUC{BUC}
\DeclareMathOperator\Lip{Lip}
\DeclareMathOperator\C{C}
\DeclareMathOperator\osc{osc}

\DeclareMathOperator\tr{tr}
\DeclareMathOperator\LL{L}
\def\A{\mathcal{A}}
\def\Bd{\mathrm{B}}
\def\Bor{\mathscr{B}}
\def\F{\mathcal{F}}
\def\M{\mathbb{T}^d}
\def\R{\mathbb{R}}

\def\Z{\mathbb{Z}}
\def\N{\mathbb{N}}

\def\cH{\mathcal{H}}
\def\stm{\setminus}
\def\fr{\frac}
\def\du#1{\left\langle#1\right\rangle}
\def\eqr{\eqref}
\def\bcases{\begin{cases}}
\def\ecases{\end{cases}}
\def\beq{\begin{equation}}\def\eeq{\end{equation}}
\def\bald{\begin{aligned}}\def\eald{\end{aligned}}
\def\beq{\begin{equation}}\def\eeq{\end{equation}}
\def\beqq{\begin{equation*}}\def\eeqq{\end{equation*}}
\def\bproof{\begin{proof}}\def\eproof{\end{proof}}
\def\bmat{\begin{pmatrix}}\def\emat{\end{pmatrix}}
\def\tim{\times}
\def\ol{\overline}

\def\pl{\partial}
 \def\IN{\text{ in } }
\def\AND{\text{ and }}
\def\AS{\text{ as }}
\def\FOR{\text{ for }}
\def\FORALL{\text{ for all }}
\def\ON{\text{ on }} 
\def\OW{\text{ otherwise}}
\def\IF{\text{ if }}

 \def\gD{\Delta}
\def\gz{\zeta}\def\go{\omega} \def\gth{\theta} \def\gl{\lambda}
\def\ep{\varepsilon}
\def\gb{\beta} \def\ga{\alpha}
\def\gd{\delta}
\def\gL{\Lambda}
\def\1{\mathbf{1}}

\def\lan{\langle} \def\ran{\rangle}

\def\ep{\varepsilon}\def\gk{\kappa}

\def\hx{{\hat x}}
\def\hy{{\hat y}}\def\hp{\hat p}
\def\II{\mathcal{I}}
\def\JJ{\mathcal{J}}

\def\cS{\mathcal{S}}
\allowdisplaybreaks[4]

\def\Rd{\R^d}
\def\K{K}
\def\b{c_0}
\newcommand{\muone}{{\bf ($\boldsymbol{\mu}$1)}\xspace}
\newcommand{\mutwo}{{\bf ($\boldsymbol{\mu}$2)}\xspace}
\newcommand{\mutwop}{{\bf ($\boldsymbol{\mu}$2$'$)}\xspace}

\begin{document}
\def\gG{\Gamma}

\def\gs{\sigma}

\title[Lipschitz regularity and comparison principles for nonlocal HJ equations]{Nonlocal viscous Hamilton-Jacobi equations\\ with state-dependent measures on abstract spaces:\\ Lipschitz regularity and comparison principles}

\author[A.\ Davini \and H. Ishii]{Andrea Davini \and Hitoshi Ishii}
\address[\textsc{Andrea Davini}]{Dipartimento di Matematica\newline \indent {Sapienza} Universit\`a di
  Roma\newline \indent P.le Aldo Moro 2, 00185 Roma Italy}
\email{davini@mat.uniroma1.it}
\address[\textsc{Hitoshi Ishii}]{Institute for Mathematics and Computer Science\newline
\indent Tsuda University  \newline
\indent   2-1-1 Tsuda-machi, Kodaira-shi, Tokyo, 187-8577 Japan.}
\email{hitoshi.ishii@waseda.jp}

\begin{abstract}
We study a class of nonlocal, possibly degenerate second-order Hamilton-Jacobi equations, with a Hamiltonian which is superlinearly coercive in the gradient variable and an integro-differential operator of L\'evy-It\^o type, in which both the jump function and the measures depend on the space variable, and the measures are defined on an abstract measurable space. The assumptions on the nonlocal term are formulated in integral form and allow for measures with infinite mass. When the equation is posed on the $d$-dimensional torus, we establish a comparison principle, existence and uniqueness of solutions in the discounted case, and Lipschitz estimates which are independent of the discount factor. Under an additional condition on the measure of the set of large jumps, the comparison principle, the existence and uniqueness result and the Lipschitz regularity of bounded uniformly continuous solutions are extended to equations posed in the whole space.
\end{abstract}


\date{\today}

\maketitle

\section*{Introduction}

In this paper we are concerned with comparison principles and Lipschitz regularity for viscosity solutions of nonlocal Hamilton-Jacobi (HJ) equations of the form
\beq\label{intro eq}
\gl u-\II u+H(x,Du)-\tr[A(x)D^2u]=0\qquad\IN M, \tag{HJ$_\gl$}
\eeq
where $M$ is either the flat $d$-dimensional torus $\M$ or the whole space $\R^d$, $\gl\geq 0$ is a constant, called the {\em discount factor} when $\gl>0$, $H$ is a continuous Hamiltonian on $M\tim\R^d$ with superlinear growth in the gradient variable, $A$ is a possibly degenerate matrix-valued function of the form $\gs^{\rm T}\gs$, for some bounded and Lipschitz continuous function $\gs$, and $\II$ is an integro-differential operator of L\'evy-It\^o type, which acts on smooth functions as
\[
\II\varphi(x):=\int_Z\big(\varphi(x+j(x,z))-\varphi(x)-\1_W(z)\du{D\varphi(x),j(x,z)}\big)\,\nu_x(dz),\qquad x\in M.
\]
Here $(Z,\F)$ is a measurable space, $W$ is a measurable subset of $Z$ which plays the role of the unit ball in the classical L\'evy-It\^o form, $j:M\tim Z\to\R^d$ is a {\em jump function} and $\{\nu_x\mid x\in M\}$ is a family of positive measures on $Z$, possibly with infinite mass on $W$, which depend on the space variable $x$. No topological or linear structure is assumed on $Z$. The classical L\'evy-It\^o form corresponds to the case when $Z=\R^d$, $W$ is the unit ball and $\nu_x\equiv\nu$ is a L\'evy measure independent of $x$, while the L\'evy form corresponds to the case when $Z=\R^d$, $W$ is the unit ball and $j(x,z)=z$. The precise assumptions are listed in Section~\ref{sec preliminaries}. We only mention here that the measures $\nu_x$ are required to depend on $x$ continuously, and in a Lipschitz fashion as far as the Lipschitz estimates are concerned, in a sense which is weak enough to allow them to have infinite mass, see conditions {\bf (K)}, {\bf (KL)} and Remark~\ref{rem K infinite}, and that the conditions on the jump function are formulated in terms of integrals of $j$ and of its increments with respect to the measures $\nu_x$, rather than through pointwise bounds on $j$.

The dependence of the measures on $x$ is a delicate issue already as far as the comparison principle is concerned: the validity of the comparison principle for equations involving general $x$-dependent L\'evy operators is still, to a large extent, an open problem, see \cite{CLLT24}. In the L\'evy-It\^o case, namely with a measure independent of $x$ and with the dependence on $x$ encoded in the jump function, comparison principles for second-order equations are available under classical structure conditions \cite{JK06,BI08}, which in general do not cover Hamiltonians that are superlinear in the gradient variable and depend on $x$ as in condition {\bf (H2)}; see \cite{BLT17} for this case. For operators in L\'evy form, i.e., with $Z=\R^d$ and $j(x,z)=z$, and general $x$-dependent measures, comparison results have been obtained in \cite{AT96} for finite measures, in \cite{Sa91a,Sa91b} for first-order HJ equations with nonlocal terms, in \cite{GMS19} for Bellman-Isaacs equations without gradient terms, and in \cite{CLLT24} for nonlocal HJ equations with a superlinear and coercive Hamiltonian, possibly including a second-order term. In these last two works, where the operators are in L\'evy form, i.e., with $j(x,z)=z$, the continuity of the map $x\mapsto\nu_x$ is formulated in terms of transport distances between the measures, which allows the part of the measures with infinite mass near the origin to depend on $x$ as well, in contrast with the present paper.

As for Lipschitz estimates, the dependence of the measures on $x$ has been considered only in a few works. For nonlocal first-order HJ equations with $x$-dependent measures, H\"older estimates and oscillation bounds have been established in \cite{BKLT15} when the growth of the Hamiltonian dominates the order of the nonlocal operator; these H\"older estimates turn into interior Lipschitz estimates when the order of the operator is less than $1$. In the L\'evy-It\^o case, Lipschitz estimates for operators of any order have been obtained in \cite{BLT17}, see below. Lipschitz estimates for nonlocal first-order HJ equations in L\'evy form with $x$-dependent measures have been very recently obtained in \cite{CLLT26}, under a weak ellipticity condition on the nonlocal operator and a Lipschitz dependence of the measures on $x$; without ellipticity, Lipschitz estimates are obtained there only for operators of order less than $1$, and an example shows that they may fail when the dependence on $x$ is merely H\"older continuous.

Compared with these works, the main feature of the present paper is that the nonlocal operators are of L\'evy-It\^o type on an abstract measurable space, with both the jump function and the measures depending on $x$. No structure is required on $Z$, and the maps $j(x,\cdot)$ need neither be invertible nor satisfy pointwise bounds, so that the dependence of the operator on $x$ can be distributed between the jump function and the measures in the most convenient way. In this setting, we provide Lipschitz estimates in addition to the comparison principle; these estimates require no ellipticity of the nonlocal operator and hold in the presence of a possibly degenerate second-order term. This is achieved under conditions {\bf (K)} and {\bf (KL)}, which allow the measures $\nu_x$ to have infinite mass, but only to differ from each other by finite measures, see Remark~\ref{rem K rigidity}. A dependence on $x$ of the part of the operator $\II$ involving infinitely many small jumps can nevertheless be handled by encoding it in the jump function $j$.

Examples of operators covered by our results include the fractional Laplacian and, more generally, the operators in L\'evy-It\^o form considered in \cite{BLT17}, operators with absolutely continuous kernels, of the form $\int_{\R^d}\big(u(x+z)-u(x)\big)K(x,z)\,dz$ with $K$ Lipschitz continuous in $x$ with values in $L^1(\R^d)$, generators of pure jump Markov processes with finitely many types of jumps occurring with state-dependent intensities, and fractional Laplacians with variable coefficients, see Section~\ref{sec examples}. The last two classes illustrate what is gained by working in the present setting. The generators of jump processes are of the form 
\[
\sum_{k} q_k(x)\big(u(x+j_k(x))-u(x)\big),
\] 
and, in general, do not fit into the frameworks of \cite{BLT17,CLLT24,CLLT26}. They are instead easily handled by taking as $Z$ a finite set, see Example~\ref{ex4}. As for the operator 
\[
a(x)(-\gD)^s\qquad\hbox{with $s\in(0,\fr12]$,} 
\]
neither its L\'evy form nor its L\'evy-It\^o form complies with our assumptions. Here we exploit the freedom in the choice of the space $Z$: we take as $Z$ the disjoint union of the unit ball and of $\R^d$, and we write the small jumps in L\'evy-It\^o form on the first component, with the dependence on $x$ in the jump function, and the large ones in L\'evy form on the second one, with the dependence on $x$ in the measures, see Example~\ref{ex5}. For this operator, the comparison principle is covered by \cite{CLLT24}, and Lipschitz estimates in the absence of second-order terms follow from \cite{BKLT15,CLLT26}; the Lipschitz estimates in the presence of a degenerate second-order term provided in the present paper are new, to the best of our knowledge. Finally, operators of different kinds can be added together by taking as $Z$ the disjoint union of the corresponding spaces, see Remark~\ref{rem sums}. Since the equation is nonlinear, the results for the sum of two operators cannot be deduced from the ones for each of them.

The starting point of our analysis is the work \cite{BLT17}, where the authors adapt the weak Bernstein method of \cite{Ba91} to the nonlocal setting and prove Lipschitz estimates for bounded solutions of equations of the form \eqref{intro eq} posed in $\R^d$, together with a comparison principle and, in the periodic setting, the large time behavior of the solutions of the associated evolution problem. In \cite{BLT17} the L\'evy measure $\nu$ is independent of $x$ and the jump function satisfies $|j(x,z)|\leq C_j|z|$ and $|j(x,z)-j(y,z)|\leq C_j|z||x-y|$. These results were used in \cite{DI25} in the study of the vanishing discount problem for nonlocal HJ equations on the torus. The present work originates from the attempt to enlarge the class of equations to which the analysis of \cite{DI25} applies.

Our aim is to establish Lipschitz regularity, a comparison principle and existence of solutions for \eqref{intro eq}, both on the torus and in the whole space, under assumptions on the nonlocal term, see conditions {\bf (NJ0)}, {\bf (NJ1)}, {\bf (NJ2)}, {\bf (K)} and {\bf (KL)} in Section~\ref{sec preliminaries}, that are implied by those of \cite{BLT17} when $\nu_x\equiv\nu$, see Remark~\ref{rem3}, and that cover the case of $x$-dependent measures on an abstract measurable space.

We first consider the case when $M=\M$. Our main results in this setting can be summarized as follows, where $H_0:=1+\|H(\cdot,0)\|_\infty$:
{\csname @clubpenalty\endcsname=150 \clubpenalty=150 \widowpenalty=150 \brokenpenalty=100 
\listisep=-3pt 
\begin{itemize}
\item[\rm (A)] when $\gl>0$, a comparison principle holds for bounded semicontinuous sub and supersolutions of \eqref{intro eq}, and \eqref{intro eq} admits a unique (bounded) continuous solution, see Theorems~\ref{thm2} and \ref{thm existence};
\item[\rm (B)] for every $\gl\geq 0$, the oscillation of any continuous solution $u$ of \eqref{intro eq} is bounded by a constant which only depends on $H_0$ and on the constants appearing in the assumptions, and is therefore independent of $\gl$, see Proposition~\ref{prop1};
\item[\rm (C)] for every $\gl\geq 0$, any continuous solution $u$ of \eqref{intro eq} is Lipschitz continuous, with a Lipschitz constant which only depends on $\osc(u)$, $H_0$ and on the constants appearing in the assumptions, see Theorem~\ref{thm1}; in view of {\rm (B)}, the Lipschitz constant can be chosen independent of $\gl\geq 0$, see Corollary~\ref{cor1}.
\end{itemize}}
\vspace{4pt}
We stress that the results in {\rm (A)} and {\rm (B)} only require the measures $\nu_x$ to depend continuously on $x$, in the sense of condition {\bf (K)}, while {\rm (C)} is proved under the Lipschitz condition {\bf (KL)}.

The proof of the Lipschitz estimate follows the weak Bernstein method in the form adapted to nonlocal HJ equations in \cite{BLT17}: after an exponential change of variables $u=e^v$, one argues by contradiction on the maximum of $v(x)-v(y)-L|x-y|$ and compares the lower bound of order $L^{m+1}$ coming from the coercivity of $H$, see condition {\bf (H1)}, with the upper bounds of order $L^2$ satisfied by all the remaining terms. Two aspects of our approach differ from \cite{BLT17} and deserve a comment. First, in \cite{BLT17} the nonlocal operator is split into two parts, one evaluated on the test function, over a small ball $B_\gd$, and the other on the solution, over its complement, and $\gd$ is sent to $0$ at the end of the argument. Here we use instead the sub and supersolution tests in the form where the nonlocal operator is evaluated on the function itself on the whole of $Z$, see Proposition~\ref{prop jets}, in combination with a version of the maximum principle for semicontinuous functions derived from a result of Ishii and Roch \cite[Theorem~4.2]{IR21}, see Appendix~\ref{app maximum principle}. No truncation parameter is needed, which is convenient on an abstract measurable space, where small jumps are not described by small values of $z$. Second, the dependence of the measures $\nu_x$ on $x$ requires passing to the limit in integrals with respect to varying measures, with integrands that are only bounded from above by an integrable function. The real analysis tools needed to this end, namely a Fatou-type lemma and related convergence results for sequences of measures satisfying condition {\bf (K)}, are collected in Appendix~\ref{app real analysis}. The oscillation bound in {\rm (B)} is derived from the same scheme, applied to the function $u(x)-Ru(y)-RL|x-y|$ with $R>1$, and it is the only result of the paper which is specific to the periodic setting.

We then consider the case when $M=\R^d$. Under an additional condition on the measures of the sets of large jumps, see condition {\bf (NJ4)}, we show that the comparison principle and the existence and uniqueness result in {\rm (A)} still hold, and that the Lipschitz estimate in {\rm (C)} holds for bounded uniformly continuous solutions, see Theorems~\ref{thm comparison whole}, \ref{thm existence whole} and \ref{thm Lip whole}. The oscillation bound in {\rm (B)} is instead not available, and the Lipschitz constant of the solution depends, when $\gl>0$, on the discount factor, through the bound $\|u\|_\infty\leq H_0/\gl$. The lack of compactness is compensated for by a localization procedure in the spirit of \cite{BLT17}, which requires the mass that the measures $\nu_x$ assign to large jumps to be small, uniformly with respect to $x$. The comparison principle is established in a form which also yields the uniform continuity of bounded solutions when $\gl>0$, see Corollary~\ref{cor whole}. This piece of information is relevant to the Lipschitz estimate: in the localized argument, the points where the relevant maximum is attained depend on the localization, and a positive lower bound on their distance is needed in order to conclude. As in \cite{BLT17}, this bound is derived from the uniform continuity of the solution, which is therefore assumed when $\gl=0$, while it is guaranteed by the comparison principle when $\gl>0$.

We also point out that, as in \cite{BLT17}, the results of this paper should extend to equations which are nonlinear in the second-order and nonlocal terms, such as Bellman-Isaacs type equations, see Remark~\ref{rem6}.

The paper is organized as follows. Section~\ref{sec preliminaries} introduces the notation, the standing assumptions and the notion of viscosity solution, together with some equivalent formulations of the sub and supersolution tests that are used throughout the paper and an estimate on the nonlocal terms; the material of this section is presented for HJ equations posed either on $\M$ or on $\R^d$, while in Sections~\ref{sec existence}--\ref{sec Lipschitz} we work on the torus. Section~\ref{sec existence} is devoted to the comparison principle and to the existence of a continuous solution in the discounted case, Section~\ref{sec oscillation} to the oscillation bound, and Section~\ref{sec Lipschitz} to the Lipschitz estimate. In Section~\ref{sec whole space} we extend the comparison principle, the existence result and the Lipschitz estimate to HJ equations posed in $\R^d$. In Section~\ref{sec examples} we present some examples of nonlocal operators to which our results apply. The paper ends with two appendices, where we prove the version of the maximum principle for semicontinuous functions that we need and the convergence results for integrals with respect to varying measures mentioned above.\smallskip\\
{\small
\noindent{\textsc{Acknowledgements.\,$-$}} This paper originates from work carried out by the authors between April and July 2025. It was developed into its present form, with the aid of AI tools in the editing process, on the occasion of a recent visit of the first author to Tsuda University, which he warmly thanks for its kind hospitality. The authors also acknowledge the use of Claude (Fable 5.2, by Anthropic) for the extension of the results to the whole space presented in Section~\ref{sec whole space} and for Examples~\ref{ex4} and \ref{ex5}. This research was partially supported by the JSPS KAKENHI Grant No.~JP25K07072, by the KAUST project Competitive Research Grant (CRG10) 2021 -- 4674-CRG2021, by the INdAM-GNAMPA Project 2026 ``Giochi a campo medio ed equazioni di Hamilton-Jacobi con irregolarit\`a'' (CUP E53C25002010001), and by the Sapienza University of Rome project ``Asymptotic and qualitative properties for elliptic and parabolic PDEs'' (Ricerca 2024). The first author is a member of the INdAM Research Group GNAMPA.
}

\numberwithin{definition}{section}
\numberwithin{equation}{section}

\section{Preliminaries}\label{sec preliminaries}

\subsection{Notation}\label{sec notation}
Throughout the paper, $d\geq 1$ is a fixed integer, $\M:=\R^d/\Z^d$ is the flat $d$-dimensional torus, and $M$ stands either for the Euclidean space $\R^d$ or for the torus $\M$. Real-valued and vector-valued functions on $\M$ will be identified with their $\Z^d$-periodic representatives on $\R^d$ whenever this is needed. For $x\in\R^d$ and $R>0$, we denote by $B_R(x)$ the open ball of radius $R$ centered at $x$, and we set $B_R:=B_R(0)$ and $B:=B_1$. We denote by $\du{\cdot,\cdot}$ and $|\cdot|$ the scalar product and the Euclidean norm on $\R^d$, by $\cS(d)$ the space of symmetric $d\tim d$ matrices, endowed with the usual partial order, by $I_d$ the identity matrix, by $\tr[S]$ the trace of a matrix $S$, by $p\otimes q$ the matrix with entries $p_iq_j$ for $p,q\in\R^d$, and by $|S|$ the operator norm of a matrix $S$. For a matrix-valued function $\gs$ with values in $\R^{d'\tim d}$, $\gs^{\rm T}$ denotes its transpose.

Given a metric space $X$, we denote by $\Bd(X)$, $\USC(X)$, $\LSC(X)$, $\C(X)$, $\C_{\rm b}(X)$, $\BUC(X)$ and $\Lip(X)$ the spaces of real functions on $X$ that are, respectively, bounded, upper semicontinuous, lower semicontinuous, continuous, bounded and continuous, bounded and uniformly continuous, and Lipschitz continuous. For $f\in\Bd(X)$ we set $\|f\|_\infty:=\sup_X|f|$ and we denote by $\osc(f)=[f]:=\sup_X f-\inf_X f$ the oscillation of $f$. We write $f^+:=f\vee 0$ and $f^-:=(-f)\vee 0$ for the positive and negative part of $f$, and $\1_E$ for the indicator function of a set $E$. For $N\in\N$, we denote by $\C^2(\R^N)$ the space of functions of class $C^2$ on $\R^N$; convergence in $\C^2_{\rm loc}(\R^N)$ means local uniform convergence of the functions and of their derivatives up to the second order. We denote by $\C^2(M)$ the space of functions of class $C^2$ on $M$ and by $\C^2_{\rm b}(M)$ the subspace of $\C^2(M)$ made up of bounded functions with bounded derivatives up to the second order. In view of the identification above, $\C^2(\M)$ is the space of $\Z^d$-periodic functions of class $C^2$ on $\R^d$, and $\C^2_{\rm b}(\M)=\C^2(\M)$. Second-order semijets $J^{2,\pm}$ are recalled in Definition~\ref{def jets}.

Given a measurable space $(Z,\F)$ and a positive measure $\nu$ on $Z$, we denote by $\LL^1(Z,\nu)$ the space of $\nu$-integrable functions. For a measurable function $f:Z\to\R$ such that either $f^+$ or $f^-$ belongs to $\LL^1(Z,\nu)$, the integral $\int_Z f\,d\nu$ is well defined as an element of $[-\infty,+\infty]$. For a signed measure $\mu$ on $Z$ and $E\in\F$, $|\mu|(E)$ denotes the total variation of $\mu$ on $E$. We denote by $\Bor(M)$ the Borel $\gs$-algebra of $M$.

\subsection{Setting and standing assumptions}\label{sec assumptions}

We will be interested in the nonlocal HJ equation
\beq\label{eq5}
\tag{HJ$_{\gl}$}
\gl u-\II u+H(x,Du)-\tr[A(x) D^2u]=0 \ \ \IN M,
\eeq
where $\gl\geq 0$ is a given parameter, called the {\em discount factor} when $\gl>0$, $M$ is either $\R^d$ or $\M$, and the nonlocal operator $\II$ is defined, for $v\in\C^2_{\rm b}(M)$, by
\[
\II v(x):=\int_Z \big(v(x+j(x,z))-v(x)-\1_{W}(z)\du{Dv(x),j(x,z)}\big)\,\nu_x(dz),\qquad x\in M.
\]
Here and henceforth, $(Z,\F)$ is a measurable space, $W$ is a (possibly empty) measurable subset of $Z$, $j:M\tim Z\to \R^d$ is a $\Bor(M)\otimes\F$-measurable function, and  $\{\nu_x\mid x\in M\}$ is a family of positive measures on $(Z,\F)$. The convention that $M$ stands either for $\R^d$ or for $\M$ allows us to state the standing assumptions and the preliminary results of this section in a uniform way. In Sections~\ref{sec existence}--\ref{sec Lipschitz} we will work on the torus $\M$, where the compactness of the underlying space plays a crucial role, while the case $M=\R^d$ is addressed in Section~\ref{sec whole space}.

Throughout the paper, the Hamiltonian $H$, the diffusion matrix $A$, the jump function $j$ and the measures $\{\nu_x\mid x\in M\}$ will be assumed to satisfy conditions chosen from the following list:
\begin{enumerate}
\item[{\bf(H0)}] $H\in \BUC(M\tim B_R)$ for every $R>0$.\smallskip
\item[{\bf(H1)}] There exist $m>1$, $\b>0$, and $D_0\geq 0$ such that for $\mu\in(0,1)$, $x\in M$ and $p\in\R^d$,
\[
\mu H(x,\mu^{-1}p)\geq H(x,p)+(1-\mu)(\b|p|^m-D_0).
\]
\item[{\bf(H2)}] There exists $L_H>0$ such that for $x,y\in M$ and $p\in\R^d$,
\[
|H(x,p)-H(y,p)|\leq L_H|x-y|(|p|^m+1).
\]
\item[{\bf(A)}] There exist $d'\in\N$ and a bounded and Lipschitz continuous function $\gs:M\to\R^{d'\tim d}$ such that $A(x)=\gs^\mathrm{T}(x)\gs(x)$ for $x\in M$.
Accordingly, for some $C_\gs>0$,
\[
|\gs(x)-\gs(y)|\leq C_\gs|x-y| \ \ \AND \ \ \ |\gs(x)|\leq C_\gs \ \ \FOR x,y \in M.
\]
\item[{\bf(NJ0)}]
For every $z\in Z$, the function $j(\cdot,z)$ is a continuous vector field on $M$. Furthermore, there exists a constant $C_0>1$ such that
\[
\nu_x(Z\stm W)\leq C_0\qquad \FORALL x\in M,
\]
and, for $j(z):=\sup_{x\in M}|j(x,z)|$,
\[
\sup_{z\in W} j(z)\leq C_0,\qquad   \int_{W}j^2(z)\,\nu_x(dz)\leq C_0
\qquad
\FORALL x\in M.
\]
\item[{\bf(NJ1)}] There exists a constant $C_1>0$ such that for all $x,y\in M$ and $\xi\in\{x,y\}$,
\[\left\{\, \bald
&\int_W |j(x,z)-j(y,z)||j(x,z)|\nu_\xi(dz)\leq C_1|x-y|,
\\&
\int_W|j(x,z)-j(y,z)|^2\nu_\xi(dz)\leq C_1|x-y|^2.
\eald \right.
\]
\item[{\bf(NJ2)}]  There is a constant $C_2>0$ such that for all $x,y\in M$ and $\xi\in\{x,y\}$,
\[
\int_{Z\stm W} |j(x,z)-j(y,z)|\nu_\xi(dz)\leq C_2|x-y|.
\]
\item[{\bf(K)}] There exists a modulus of continuity $\go_\nu$ such that, for all $x, y\in M$ and for every bounded and measurable function $f:Z\to [0,+\infty)$,
\[
\int_Z f(z) \nu_y(dz)-\|f\|_\infty\,\go_\nu(|x-y|)
\leq
\int_Z f(z) \nu_x(dz)
\leq
\int_Z f(z) \nu_y(dz)
+\|f\|_\infty\, \go_\nu(|x-y|).
\]
\item[{\bf(KL)}] Condition {\bf (K)} holds with $\go_\nu(r)=K_0r$ for some constant $K_0>0$.
\end{enumerate}

Condition {\bf (K)} expresses the continuity of the map $x\mapsto\nu_x$, and suffices for the comparison principle, the existence of solutions and the oscillation bound, while the Lipschitz estimates require its Lipschitz version {\bf (KL)}.

\begin{remark}\label{rem K infinite}
We remark that condition {\bf (K)} above allows the integral of $f$ with respect to $\nu_y$ (or, equivalently, $\nu_x$) to be $+\infty$.  This possibility is crucial for handling cases where the measures $(\nu_x)_{x\in M}$ have infinite mass.
\end{remark}

\begin{remark}
It follows from condition {\bf (K)} that a bounded measurable function $f:Z\to\R$ belongs to $\LL^1(Z,\nu_x)$ if and only if it belongs to  $\LL^1(Z,\nu_y)$, for every fixed $x,y\in M$.
\end{remark}

\begin{remark}
Let $x,y\in M$ and $f:Z\to\R$ be a bounded measurable function such that either $f^+=f\vee 0$ or $f^-=(-f)\vee 0$ belongs
to $\LL^1(Z,\nu_x)$ (equivalently, $\LL^1(Z,\nu_y)$), so that the integral of $f$ with respect to $\nu_x$ (equivalently, $\nu_y$) is well defined and possibly equal to $+\infty$ or $-\infty$. Then the following holds, cf. Lemma~\ref{app lemma trivial3}:
\begin{enumerate}
\item[{\bf (K$'$)}] \quad $\displaystyle\int_Z f(z) \nu_y(dz)-2\|f\|_\infty\,\go_\nu(|x-y|) 
\leq
\int_Z f(z) \nu_x(dz)
\leq
\int_Z f(z) \nu_y(dz)
+2\|f\|_\infty\, \go_\nu(|x-y|) .$
\end{enumerate}
\end{remark}

\begin{remark}\label{rem K rigidity}
Condition {\bf (K)}, while compatible with measures of infinite mass, is rather restrictive as far as the dependence of the measures on $x$ is concerned. Indeed, let $x,y\in M$ and let $A\in\F$ be such that $\nu_y(A)<+\infty$. By applying {\bf (K)} with $f:=\1_E$, where $E\in\F$ is any subset of $A$, we get $|\nu_x(E)-\nu_y(E)|\leq \go_\nu(|x-y|)$. In particular, $\nu_x(A)<+\infty$ and, by the Hahn decomposition theorem, the restriction of $\nu_x-\nu_y$ to $A$ is a finite signed measure satisfying
\[
|\nu_x-\nu_y|(A)\leq 2\go_\nu(|x-y|).
\]
When the measures $\nu_x$ are $\sigma$-finite, this amounts to saying that $\nu_x+\mu^-=\nu_y+\mu^+$ for some finite positive measures $\mu^+,\mu^-$ on $Z$ with $\mu^\pm(Z)\leq \go_\nu(|x-y|)$. Conversely, condition {\bf (K)} is satisfied whenever $\nu_x=\nu+\mu_x$ for all $x\in M$, where $\nu$ is a positive measure on $Z$ and $\{\mu_x\mid x\in M\}$ is a family of finite signed measures on $Z$ such that $|\mu_x-\mu_y|(Z)\leq \go_\nu(|x-y|)$ for all $x,y\in M$, and condition {\bf (KL)} is satisfied when this holds with $\go_\nu(r)=K_0r$. Loosely speaking, the measures $\nu_x$ are allowed to have infinite mass, but they can differ from each other only by finite measures. A dependence on $x$ of the part of the operator $\II$ involving infinitely many small jumps has to be encoded in the jump function $j$, see Example~\ref{ex5} for an illustration.
\end{remark}

\begin{remark}\label{rem H1}
When $M=\M$, condition {\bf (H0)} is equivalent to $H\in\C(\M\tim\R^d)$, by compactness. Condition {\bf (H1)} is the structure condition introduced in \cite{BLT17} in order to apply the weak Bernstein method. It encodes the superlinear coercivity of $H$ in the gradient variable, see Remark~\ref{rem1}. It is satisfied, for instance, by any Hamiltonian $H:M\tim\R^d\to\R$ which is convex in $p$ and such that $\alpha_0|p|^m-1/\alpha_0\leq H(x,p)\leq \alpha_1(|p|^m+1)$ for all $(x,p)\in M\tim\R^d$, for some constants $\alpha_0,\alpha_1>0$, see \cite[Lemmas~5.1 and 5.2]{DI25}. Condition {\bf (H2)} expresses the Lipschitz dependence of $H$ on the state variable, with a growth in $p$ which is consistent with {\bf (H1)}. We finally remark that, when $M=\M$, the supremum in the definition of $j(z)$ in {\bf (NJ0)} is a maximum.
\end{remark}

Since {\bf(H1)} still holds for smaller values of $\b$, throughout the paper we shall assume, without loss of generality, that $0<\b\leq 1$.

In the comparison principle, in the existence result and in the oscillation bound, condition {\bf (NJ1)} is used only through the following weaker one, which is the second inequality therein.

\begin{enumerate}
\item[{\bf(NJ3)}] There exists a constant $C_1>0$ such that, for $x,y\in M$  and $\xi\in\{x,y\}$,
\[
\int_W|j(x,z)-j(y,z)|^2\nu_\xi(dz)\leq C_1|x-y|^2.
\]
\end{enumerate}
Accordingly, these results will be stated under conditions {\bf (NJ3)} and {\bf (K)}, which are implied by {\bf (NJ1)} and {\bf (KL)}, respectively.

The nonlocal differential operator $\II$ is well defined when acting on $\C^2_{\rm b}(M)$. In fact, the following holds.

\begin{lemma}\label{lemma I well defined}  Assume {\bf (NJ0),\,(K)}.
Let $\varphi\in \C^2_{\rm b}(M)$. Then, for every $x,y\in M$, the function
\beq\label{eq L^1 integrability}
z\mapsto \varphi(x+j(x,z))-\varphi(x)- \1_W(z)\lan D\varphi(x),j(x,z)\ran\quad\hbox{belongs to $\LL^1(Z,\nu_y)$,}
\eeq
in particular, the following quantity
\begin{equation*}
\II \varphi(x):=\int_Z\big(\varphi(x+j(x,z))-\varphi(x)-\1_W(z)\,\du{j(x,z),D\varphi(x)}\,\big)\,\nu_x(dz)
\end{equation*}
is a well defined real number.
Furthermore, the function $x\mapsto \II\varphi(x)$ is in $\C_{\rm b}(M)$. When $M=\M$, this means in particular that $\II\varphi$ is $\Z^d$-periodic.
\end{lemma}

\bproof We begin by remarking that there exists a constant $C=C\left(\|\varphi\|_\infty,\,\|D^2\varphi\|_\infty\right)>0$ such that
\begin{align}\label{eq1 L^1 integrability}
|\varphi(x+j(x,z))-\varphi(x)-\1_W(z)\,\langle D\varphi(x),j(x,z)\rangle|
&\leq C \left(\1_W(z)\, |j(x,z)|^2 + \1_{Z\setminus W}(z)\,  \right)
\end{align}
for all $x\in M$ and $z\in Z$, in view of Taylor's theorem and the fact that $\varphi$ is in $\C^2_{\rm b}(M)$.  This proves the first assertion, as well as the fact that the function $\II \varphi$ is bounded, in view of assumption {\bf (NJ0)}.

Let us proceed to prove that $\II \varphi$ is continuous on $M$.
For any fixed $x,y\in M$, let us set, for notational simplicity,
\begin{flalign*}\small
\Delta_{x,y}\varphi(z):=&\varphi(x+j(x,z))-\varphi(x)- \1_W(z)\du{j(x,z),D\varphi(x)}\\
&-
\big(
\varphi(y+j(y,z))-\varphi(y)- \1_W(z)\du{j(y,z),D\varphi(y)}
\big)
\qquad
\FORALL\ z\in Z.
\end{flalign*}
We have
\begin{flalign*}
\left|
\II \varphi(x)-\II \varphi(y)
\right|
\leq
\left|
\int_Z \!  \Delta_{x,y}\varphi(z)
\,\nu_x(dz)
\right|
+
\Delta_{x,y} \II,
\end{flalign*}
where
\begin{flalign*}
\Delta_{x,y}\II
&:=
\left|
\int_Z
\Big(
\varphi(y+j(y,z))-\varphi(y)- \1_W(z)\du{j(y,z),D\varphi(y)}
\Big)
\, \nu_x(dz)
\right.
\\
&\qquad\qquad\qquad \qquad
-
\left.
\int_Z
\Big(
\varphi(y+j(y,z))-\varphi(y)- \1_W(z)\du{j(y,z),D\varphi(y)}
\Big)
\, \nu_y(dz)
\right|.
\end{flalign*}
In view of \eqref{eq L^1 integrability} and  \eqref{eq1 L^1 integrability} and by {\bf (K$'$)}, we have
\[
\Delta_{x,y} \II
\leq
2C(C^2_0+1)\,\go_\nu(|x-y|) .
\]
We infer
\begin{flalign}\label{eq0 continuity I}
\left|
\II \varphi(x)-\II \varphi(y)
\right|
\leq
\left|
\int_Z \!  \Delta_{x,y}\varphi(z)
\,\nu_x(dz)
\right|
+
2C(C^2_0+1)\,\go_\nu(|x-y|) .
\end{flalign}
Let us estimate the integral of $\Delta_{x,y}\varphi(z)$ over $Z$. To ease notation, we will write $j_x:=j(x,z)$ and $j_y:=j(y,z)$.
By using the integral form for the remainder in Taylor's theorem, for every $z\in Z$ we have
\begin{flalign*}
\Delta_{x,y}\varphi(z)
&=
\1_{Z\setminus W}(z)
\Big(
\varphi(x+j(x,z))-\varphi(x)
-
\varphi(y+j(y,z))+\varphi(y)
\Big)
\\
&+
\1_W(z)
\int_0^1
\Big(
\langle D^2\varphi(x+tj_x)j_x,j_x\rangle
-
\langle D^2\varphi(y+tj_{y })j_{y },j_{y }\rangle
\Big)
(1-t)
\, dt\,.
\end{flalign*}
For $(t,x,y,z)\in [0,1]\tim M\tim M\tim Z$, let us set
\begin{flalign*}
g(t,x,y,z)
&:=
\1_{Z\setminus W}(z)
\Big(
\varphi(x+j(x,z))-\varphi(x)
-
\varphi(y+j(y,z))+\varphi(y)
\Big)
\\
&\qquad\qquad\qquad\qquad
+
\1_W (z)
\Big(
\langle D^2\varphi(x+tj_x)j_x,j_x\rangle
-
\langle D^2\varphi(y+tj_{y })j_{y },j_{y }\rangle
\Big)(1-t).
\end{flalign*}
By assumption {\bf (NJ0)}, for every fixed $(t,x,y)\in[0,1]\tim M\tim M$ we have
\[
|g(t,x,y,z)|
\leq
2
\left(
\1_{Z\setminus W}(z) 2\|\varphi\|_\infty
+
\1_{W}(z)
\|D^2\varphi\|_\infty |j(z)|^2
\right)
\quad
\FORALL\ z\in Z,
\]
where the function appearing on the right-hand side belongs to $\LL^1(Z,\nu_x)$. Furthermore,
for every fixed $(t,x)\in [0,1]\tim M$, we have
\[
\lim_{y\to x} g(t,x,y,z)=g(t,x,x,z)=0
\qquad
\FORALL\ z\in Z,
\]
in view of the continuity of $j(\cdot,z)$, $\varphi$ and $D^2\varphi$. Hence, by  the Dominated Convergence Theorem, we deduce that
\[
\lim_{y\to x}
\int_Z \Delta_{x,y}\varphi(z)\,\nu_x(dz)
=\lim_{y\to x} \int_Z\int_0^1 g(t,x,y,z)\,dt\,\nu_x(dz)=0.
\]
By passing to the limit in \eqref{eq0 continuity I} as $y\to x$, we get the continuity of $\II\varphi$ on $M$.

Finally, when $M=\M$, the function $\II\varphi$ is $\Z^d$-periodic on $\R^d$, since $\varphi$ and $j(\cdot,z)$ are $\Z^d$-periodic for every $z\in Z$, and $\nu_{x+k}=\nu_x$ for every $x\in\R^d$ and $k\in\Z^d$, the measures $\nu_x$ being indexed by $x\in\M$.
\eproof

\subsection{Viscosity sub and supersolutions}\label{sec viscosity}

Throughout this subsection we assume {\bf (H0)}, {\bf (A)}, {\bf (NJ0)}, {\bf (K)}, and $\gl\geq 0$ is fixed. We stress that all the results of this subsection hold for every $\gl\geq 0$, including the case $\gl=0$. Given $u\in\Bd(M)$, we denote by $u^*,u_*$ its upper and lower semicontinuous envelopes, i.e.
\[
u^*(x):=\inf_{\rho>0} \sup_{|y-x|<\rho} u(y),
\qquad
u_*(x):=\sup_{\rho>0} \inf_{|y-x|<\rho} u(y)
\qquad
\FORALL x\in M.
\]
For $\varphi\in\C^2_{\rm b}(M)$ we set
\[
F_\gl[\varphi](x):=\gl\varphi(x)-\II\varphi(x)+H(x,D\varphi(x))-\tr[A(x)D^2\varphi(x)],\qquad x\in M,
\]
and we remark that $F_\gl[\varphi]\in\C(M)$, in view of Lemma~\ref{lemma I well defined}, {\bf (H0)} and {\bf (A)}.

\begin{definition}\label{def viscosity}
Let $U$ be an open subset of $M$ and $u\in\Bd(M)$.
\begin{itemize}
\item[\em (i)] We say that $u$ is a {\em (viscosity) subsolution} of \eqref{eq5} in $U$ if, whenever $\varphi\in\C^2_{\rm b}(M)$ and $u^*-\varphi$ attains its maximum over $M$ at some point $\hx\in U$, we have
\[
\gl u^*(\hx)-\II\varphi(\hx)+H(\hx,D\varphi(\hx))-\tr[A(\hx)D^2\varphi(\hx)]\leq 0.
\]
\item[\em (ii)] We say that $u$ is a {\em (viscosity) supersolution} of \eqref{eq5} in $U$ if, whenever $\varphi\in\C^2_{\rm b}(M)$ and $u_*-\varphi$ attains its minimum over $M$ at some point $\hx\in U$, we have
\[
\gl u_*(\hx)-\II\varphi(\hx)+H(\hx,D\varphi(\hx))-\tr[A(\hx)D^2\varphi(\hx)]\geq 0.
\]
\item[\em (iii)] We say that $u$ is a {\em (viscosity) solution} of \eqref{eq5} in $U$ if it is both a sub and a supersolution of \eqref{eq5} in $U$.
\end{itemize}
When $U=M$, we simply say that $u$ is a sub/super/solution of \eqref{eq5}.
\end{definition}

Note that, when $M=\M$, the maximum of $u^*-\varphi$ over $\M$ in Definition~\ref{def viscosity} is the same as the maximum over $\R^d$ of the corresponding $\Z^d$-periodic function, so the test in Definition~\ref{def viscosity} is of global nature in both cases.

\begin{remark}\label{rem classical}
If $\varphi\in\C^2_{\rm b}(M)$ satisfies $F_\gl[\varphi]\leq 0$ (respectively, $F_\gl[\varphi]\geq 0$) in $U$, then $\varphi$ is a viscosity subsolution (resp., supersolution) of \eqref{eq5} in $U$. Indeed, if $\psi\in\C^2_{\rm b}(M)$ and $\varphi-\psi$ attains its maximum at $\hx\in U$, then $D\psi(\hx)=D\varphi(\hx)$, $D^2\psi(\hx)\geq D^2\varphi(\hx)$ and $\psi(\hx+j(\hx,z))-\psi(\hx)\geq \varphi(\hx+j(\hx,z))-\varphi(\hx)$ for every $z\in Z$, hence $\II\psi(\hx)\geq \II\varphi(\hx)$. Since $A(\hx)\geq 0$, we get
\[
\gl\varphi(\hx)-\II\psi(\hx)+H(\hx,D\psi(\hx))-\tr[A(\hx)D^2\psi(\hx)]\leq F_\gl[\varphi](\hx)\leq 0.
\]
In particular, if $\gl>0$ and $H_0:=1+\|H(\cdot,0)\|_\infty$, where $H(\cdot,0)$ is bounded by {\bf (H0)}, the constant functions $-H_0/\gl$ and $H_0/\gl$ are, respectively, a sub and a supersolution of \eqref{eq5}, since $\II$ vanishes on constant functions.
\end{remark}

The following stability result can be proved along the same lines as \cite[Proof of Proposition 2.11]{bardi}, see also \cite[Proposition~1.4]{DI25}; note that in Definition~\ref{def viscosity} the nonlocal term is evaluated on the test function only.

\begin{proposition}\label{prop sup inf} Let $U$ be an open subset of $M$.
\begin{itemize}
\item[\em (a)] Let $\cS^-$ be a family of functions in $\Bd(M)$ such that $v^*$ is a subsolution of \eqref{eq5} in $U$ for all $v\in\cS^-$, and set $u(x):= \sup_{v\in\cS^-} v(x)$ for $x\in M$. If $u$ is bounded, then $u^*$ is a subsolution of \eqref{eq5} in $U$.
\item[\em (b)] Let $\cS^+$ be a family of functions in $\Bd(M)$ such that $w_*$ is a supersolution of \eqref{eq5} in $U$ for all $w\in\cS^+$, and set $u(x):= \inf_{w\in\cS^+} w(x)$ for $x\in M$. If $u$ is bounded, then $u_*$ is a supersolution of \eqref{eq5} in $U$.
\end{itemize}
\end{proposition}

In the proofs of Sections~\ref{sec existence}--\ref{sec whole space}, the sub and supersolution properties are used in an equivalent form, where the nonlocal term is evaluated on the function itself rather than on the test function. To state it, we introduce the following notation: for a bounded Borel function $\psi:M\to\R$, a point $x\in M$ and a vector $p\in\R^d$, we set
\beq\label{def I u p}
\II(x,\psi,p):=\int_Z\big(\psi(x+j(x,z))-\psi(x)-\1_W(z)\du{p,j(x,z)}\big)\,\nu_x(dz),
\eeq
whenever the integral is meaningful as an element of $[-\infty,+\infty]$, i.e. whenever either the positive or the negative part of the integrand belongs to $\LL^1(Z,\nu_x)$. Note that $\II\varphi(x)=\II(x,\varphi,D\varphi(x))$ for every $\varphi\in\C^2_{\rm b}(M)$ and $x\in M$, by Lemma~\ref{lemma I well defined}. The equivalence between the two formulations is stated in the next theorem, which is the counterpart of \cite[Theorem~2.1]{DI25} in the present setting.

\begin{theorem}\label{thm sub equivalent}
Let $\gl\geq 0$, $u\in\Bd(M)\cap\USC(M)$ and $\hx\in M$. The following facts are equivalent:
\begin{itemize}
\item[\em (i)] for every $\varphi\in\C^2_{\rm b}(M)$ such that $u-\varphi$ attains its maximum over $M$ at $\hx$,
\[
\gl u(\hx)-\II\varphi(\hx)+H(\hx,D\varphi(\hx))-\tr[A(\hx)D^2\varphi(\hx)]\leq 0;
\]
\item[\em (ii)] for every $\varphi\in\C^2_{\rm b}(M)$ such that $u-\varphi$ attains its maximum over $M$ at $\hx$,
\[
\gl u(\hx)-\II(\hx,u,D\varphi(\hx))+H(\hx,D\varphi(\hx))-\tr[A(\hx)D^2\varphi(\hx)]\leq 0,
\]
where $\II(\hx,u,D\varphi(\hx))$ is defined according to \eqref{def I u p}.
\end{itemize}
Furthermore, if either one of the above facts holds, then, for every such $\varphi$,
\beq\label{eq inequality I}
\II(\hx,u,D\varphi(\hx))\leq \II\varphi(\hx)
\eeq
and each term in this inequality is finite.
\end{theorem}

The proof of Theorem~\ref{thm sub equivalent} relies on the following approximation lemma, see \cite[Lemma~A.1]{DI25}. When $M=\M$, the sequence can be chosen in $\C^2(\M)$ since the proof of \cite[Lemma~A.1]{DI25}, based on sup-convolution and mollification, preserves $\Z^d$-periodicity.

\begin{lemma}\label{lemma approx}
Let $v\in\Bd(M)\cap\USC(M)$. Then there exists a sequence $\{v_k\mid k\in\N\}\subset\C^2_{\rm b}(M)$ such that
\[
v_k(x)\geq v_{k+1}(x)\geq v(x)\ \ \FOR (x,k)\in M\tim\N
\quad\AND\quad
\lim_{k\to+\infty} v_k(x)=v(x)\ \ \FOR x\in M.
\]
\end{lemma}

\begin{proof}[Proof of Theorem~\ref{thm sub equivalent}]
Let $\varphi\in\C^2_{\rm b}(M)$ be such that $u-\varphi$ attains its maximum over $M$ at $\hx$. Up to adding a constant to $\varphi$, we may assume that $(u-\varphi)(\hx)=0$, so that $u\leq\varphi$ on $M$ and $u(\hx)=\varphi(\hx)$. Then, for every $z\in Z$,
\[
u(\hx+j(\hx,z))-u(\hx)-\1_W(z)\du{D\varphi(\hx),j(\hx,z)}
\leq
\varphi(\hx+j(\hx,z))-\varphi(\hx)-\1_W(z)\du{D\varphi(\hx),j(\hx,z)},
\]
where the right-hand side belongs to $\LL^1(Z,\nu_{\hx})$ by Lemma~\ref{lemma I well defined}. Hence the positive part of the left-hand side is in $\LL^1(Z,\nu_{\hx})$, $\II(\hx,u,D\varphi(\hx))$ is well defined in $[-\infty,+\infty)$ and \eqref{eq inequality I} holds. This shows that {\em (ii)}$\,\Rightarrow\,${\em (i)}, and that $\II(\hx,u,D\varphi(\hx))>-\infty$ whenever the inequality in {\em (ii)} holds for $\varphi$.

Let us now assume that {\em (i)} holds, and let $\varphi$ be as above. By Lemma~\ref{lemma approx}, there exists a sequence $\{\psi_k\mid k\in\N\}\subset\C^2_{\rm b}(M)$ such that $\psi_k\geq\psi_{k+1}\geq u$ on $M$ and $\psi_k\to u$ pointwise on $M$. Fix $\chi\in\C^2_{\rm b}(M)$ with $0\leq\chi\leq 1$ on $M$ and $\chi=1$ in a neighborhood of $\hx$, and set
\[
\varphi_k:=(1-\chi)\psi_k+\chi\varphi\in\C^2_{\rm b}(M)\qquad\FOR k\in\N.
\]
Then $\varphi_k=\varphi$ in a neighborhood of $\hx$, $\varphi_k\geq u$ on $M$ (as a convex combination of two functions which are $\geq u$) and $\varphi_k(\hx)=u(\hx)$, so $u-\varphi_k$ attains its maximum over $M$ at $\hx$, with $D\varphi_k(\hx)=D\varphi(\hx)$ and $D^2\varphi_k(\hx)=D^2\varphi(\hx)$. By {\em (i)} applied to the test function $\varphi_k$ we get
\beq\label{eq1 equivalent}
\gl u(\hx)+H(\hx,D\varphi(\hx))-\tr[A(\hx)D^2\varphi(\hx)]\leq \II\varphi_k(\hx)=\int_Z g_k(z)\,\nu_{\hx}(dz)\qquad\FORALL k\in\N,
\eeq
where $g_k(z):=\varphi_k(\hx+j(\hx,z))-\varphi(\hx)-\1_W(z)\du{D\varphi(\hx),j(\hx,z)}$. The functions $g_k$ belong to $\LL^1(Z,\nu_{\hx})$ by Lemma~\ref{lemma I well defined}, they are nonincreasing in $k$, and they converge pointwise to
\[
g_\chi(z):=\big((1-\chi)u+\chi\varphi\big)(\hx+j(\hx,z))-\varphi(\hx)-\1_W(z)\du{D\varphi(\hx),j(\hx,z)}.
\]
By applying the Monotone Convergence Theorem to the nondecreasing sequence $(g_1-g_k)_k$ of nonnegative functions, we infer from \eqref{eq1 equivalent} that
\beq\label{eq2 equivalent}
\gl u(\hx)+H(\hx,D\varphi(\hx))-\tr[A(\hx)D^2\varphi(\hx)]\leq \int_Z g_\chi(z)\,\nu_{\hx}(dz)\in[-\infty,+\infty).
\eeq
Next, we choose a sequence $\{\chi_i\mid i\in\N\}\subset\C^2_{\rm b}(M)$ such that $0\leq\chi_i\leq 1$ on $M$, $\chi_i=1$ in a neighborhood of $\hx$, $\chi_i\geq\chi_{i+1}$ on $M$ and $\chi_i(x)\to 0$ for every $x\in M\stm\{\hx\}$. Since $\varphi-u\geq 0$, the functions $(1-\chi_i)u+\chi_i\varphi=u+\chi_i(\varphi-u)$ are nonincreasing in $i$ and converge pointwise to $u$ on $M$ (recall that $u(\hx)=\varphi(\hx)$). Hence the functions $g_{\chi_i}$ are nonincreasing in $i$, with $g_{\chi_1}^+\in\LL^1(Z,\nu_{\hx})$, and converge pointwise to
$u(\hx+j(\hx,z))-u(\hx)-\1_W(z)\du{D\varphi(\hx),j(\hx,z)}$. By the Monotone Convergence Theorem again, we infer from \eqref{eq2 equivalent} with $\chi:=\chi_i$ that
\[
\gl u(\hx)+H(\hx,D\varphi(\hx))-\tr[A(\hx)D^2\varphi(\hx)]\leq \II(\hx,u,D\varphi(\hx)),
\]
i.e. the inequality in {\em (ii)} holds for $\varphi$. Since $\varphi$ is arbitrary, this proves that {\em (i)}$\,\Rightarrow\,${\em (ii)}. The last assertion of the statement follows from what was shown at the beginning of the proof, since $\II\varphi(\hx)$ is a real number by Lemma~\ref{lemma I well defined}.
\end{proof}

An analogous statement holds for supersolutions: if $w\in\Bd(M)\cap\LSC(M)$ and $\hx\in M$, then the inequality
\[
\gl w(\hx)-\II\varphi(\hx)+H(\hx,D\varphi(\hx))-\tr[A(\hx)D^2\varphi(\hx)]\geq 0
\]
holds for every $\varphi\in\C^2_{\rm b}(M)$ such that $w-\varphi$ attains its minimum over $M$ at $\hx$ if and only if
\[
\gl w(\hx)-\II(\hx,w,D\varphi(\hx))+H(\hx,D\varphi(\hx))-\tr[A(\hx)D^2\varphi(\hx)]\geq 0
\]
holds for every such $\varphi$. In this case, $\II(\hx,w,D\varphi(\hx))$ is a real number satisfying $\II(\hx,w,D\varphi(\hx))\geq\II\varphi(\hx)$. This follows by applying Theorem~\ref{thm sub equivalent} to $u:=-w$, which satisfies the subsolution test at $\hx$ for the equation $\gl u-\II u+\widetilde H(x,Du)-\tr[AD^2u]=0$ with $\widetilde H(x,p):=-H(x,-p)$, in view of the identities $\II(-\varphi)=-\II\varphi$ and $\II(\hx,-w,-p)=-\II(\hx,w,p)$, cf. \cite[Theorem~2.2]{DI25}.

We now derive a formulation of the sub and supersolution tests in terms of second-order semijets, which is the one actually employed in the proofs of Proposition~\ref{prop2}, Proposition~\ref{prop1} and Theorem~\ref{thm1}. We recall their definition, see \cite{users}.

\begin{definition}\label{def jets}
Let $u:M\to\R$ be a function and $\hx\in M$.
\begin{itemize}
\item[\em (i)] The {\em second-order superjet} $J^{2,+}u(\hx)$ of $u$ at $\hx$ is the set of pairs $(p,S)\in\R^d\tim\cS(d)$ such that
\[
u(x)\leq u(\hx)+\du{p,x-\hx}+\fr12\du{S(x-\hx),x-\hx}+o(|x-\hx|^2)\qquad\AS\ x\to\hx.
\]
\item[\em (ii)] The {\em second-order subjet} $J^{2,-}u(\hx)$ of $u$ at $\hx$ is the set of pairs $(p,S)\in\R^d\tim\cS(d)$ such that
\[
u(x)\geq u(\hx)+\du{p,x-\hx}+\fr12\du{S(x-\hx),x-\hx}+o(|x-\hx|^2)\qquad\AS\ x\to\hx.
\]
\end{itemize}
Clearly, $J^{2,-}u(\hx)=-J^{2,+}(-u)(\hx)$.
\end{definition}

The sub and supersolution tests of Definition~\ref{def viscosity} involve test functions that touch $u^*$ from above, or $u_*$ from below, globally on $M$. The next lemma shows that the elements of the superjet are exactly the first- and second-order derivatives of such test functions.

\begin{lemma}\label{lemma jets}
Let $u\in\Bd(M)\cap\USC(M)$, $\hx\in M$ and $(p,S)\in\R^d\tim\cS(d)$. Then $(p,S)\in J^{2,+}u(\hx)$ if and only if there exists $\varphi\in\C^2_{\rm b}(M)$ such that $u-\varphi$ attains its maximum over $M$ at $\hx$ and $(D\varphi(\hx),D^2\varphi(\hx))=(p,S)$.
\end{lemma}

\bproof
If $\varphi$ is as in the statement, then $(p,S)\in J^{2,+}u(\hx)$, as can be readily seen by applying Taylor's formula to $\varphi$ at $\hx$. Let us prove the converse implication. We first remark that, both when $M=\R^d$ and when $M=\M$, the map $y\mapsto\hx+y$ is injective on $B_{1/2}:=B_{1/2}(0)$, where, when $M=\M$, $\hx+y$ is understood as an element of $\M$. Indeed, two distinct points of $B_{1/2}$ cannot differ by an element of $\Z^d$.

As is well known, see \cite{users}, there exist $r\in(0,1/4)$ and $\psi_0\in\C^2(\R^d)$ such that $\psi_0(0)=u(\hx)$, $(D\psi_0(0),D^2\psi_0(0))=(p,S)$ and $u(\hx+y)\leq\psi_0(y)$ for every $y\in B_{2r}$. Pick $\chi\in\C^2(\R^d)$ such that $0\leq\chi\leq 1$ on $\R^d$, $\chi=1$ on $B_r$ and $\chi=0$ on $\R^d\stm B_{2r}$, and set $C:=\|u\|_\infty+1$. We define $\varphi:M\to\R$ by
\[
\varphi(x):=
\bcases
C+\chi(y)\big(\psi_0(y)-C\big) &\IF x=\hx+y\ \text{with}\ y\in B_{1/2},\\[3pt]
C &\OW.
\ecases
\]
The function $\varphi$ is well defined by the injectivity of $y\mapsto\hx+y$ on $B_{1/2}$. Since $\chi$ vanishes outside $B_{2r}$ and $2r<1/2$, $\varphi$ is equal to $C$ in a neighborhood of every point of $M$ not of the form $\hx+y$ with $y\in B_{2r}$. Hence $\varphi\in\C^2_{\rm b}(M)$; when $M=\M$, this means that $\varphi$, regarded as a function on $\R^d$, is $\Z^d$-periodic and of class $C^2$.

Moreover, $\varphi\geq u$ on $M$. Indeed, for $x=\hx+y$ with $y\in B_{2r}$, $\varphi(x)$ is a convex combination of $\psi_0(y)\geq u(x)$ and $C\geq u(x)$, while $\varphi=C\geq u$ elsewhere. Finally, $\varphi(\hx)=\psi_0(0)=u(\hx)$, and $\varphi(\hx+y)=\psi_0(y)$ for $y\in B_r$, so that $(D\varphi(\hx),D^2\varphi(\hx))=(D\psi_0(0),D^2\psi_0(0))=(p,S)$. Hence the assertion follows.
\eproof

We are now in a position to state the announced characterization of sub and supersolutions in terms of semijets, which is the one we shall use throughout the paper.

\begin{proposition}\label{prop jets}
Let $\gl\geq 0$ and $U$ be an open subset of $M$.
\begin{itemize}
\item[\em (a)] A function $u\in\Bd(M)\cap\USC(M)$ is a subsolution of \eqref{eq5} in $U$ if and only if, for every $\hx\in U$ and $(p,S)\in J^{2,+}u(\hx)$,
\beq\label{eq jet sub}
\gl u(\hx)-\II(\hx,u,p)+H(\hx,p)-\tr[A(\hx)S]\leq 0.
\eeq
Here, for every $(p,S)\in J^{2,+}u(\hx)$, the quantity $\II(\hx,u,p)$ is well defined in $[-\infty,+\infty)$, and it is a real number when \eqref{eq jet sub} holds.
\item[\em (b)] A function $w\in\Bd(M)\cap\LSC(M)$ is a supersolution of \eqref{eq5} in $U$ if and only if, for every $\hx\in U$ and $(p,S)\in J^{2,-}w(\hx)$,
\beq\label{eq jet super}
\gl w(\hx)-\II(\hx,w,p)+H(\hx,p)-\tr[A(\hx)S]\geq 0.
\eeq
Here, for every $(p,S)\in J^{2,-}w(\hx)$, the quantity $\II(\hx,w,p)$ is well defined in $(-\infty,+\infty]$, and it is a real number when \eqref{eq jet super} holds.
\end{itemize}
\end{proposition}

\bproof
We only prove (a), the proof of (b) being symmetric. Let $u$ be a subsolution of \eqref{eq5} in $U$, $\hx\in U$ and $(p,S)\in J^{2,+}u(\hx)$. By Lemma~\ref{lemma jets}, there is $\varphi\in\C^2_{\rm b}(M)$ such that $u-\varphi$ attains its maximum over $M$ at $\hx$ and $(D\varphi(\hx),D^2\varphi(\hx))=(p,S)$. Then item {\em (i)} of Theorem~\ref{thm sub equivalent} holds by definition, hence item {\em (ii)} holds as well, and the corresponding inequality for this $\varphi$ is precisely \eqref{eq jet sub}; the assertions on $\II(\hx,u,p)$ are also part of Theorem~\ref{thm sub equivalent} and its proof. Conversely, assume that \eqref{eq jet sub} holds for every $\hx\in U$ and $(p,S)\in J^{2,+}u(\hx)$. Let $\hx\in U$. For every $\varphi\in\C^2_{\rm b}(M)$ such that $u-\varphi$ attains its maximum over $M$ at $\hx$, we have $(D\varphi(\hx),D^2\varphi(\hx))\in J^{2,+}u(\hx)$, so that \eqref{eq jet sub} with $(p,S):=(D\varphi(\hx),D^2\varphi(\hx))$ is the inequality in item {\em (ii)} of Theorem~\ref{thm sub equivalent}. Hence item {\em (ii)} holds, which yields item {\em (i)}, i.e. the subsolution test at $\hx$.
\eproof

\subsection{\texorpdfstring{An estimate on the nonlocal terms}{An estimate on the nonlocal terms}}\label{sec nonlocal estimate}

We end this section with a lemma which will be used in the proofs of the comparison principles and of the oscillation bound. It provides an upper bound on the difference of the nonlocal terms appearing in the sub and supersolution tests, when these are evaluated along the sequences of points and of test functions provided by the maximum principle stated in Appendix~\ref{app maximum principle}. We state and prove it in $\R^d$, i.e., with $M=\R^d$; in view of the identification of Section~\ref{sec notation}, it applies in particular to the periodic setting.

\begin{lemma}\label{lemma L1 upper bound}
{Assume {\bf (NJ0),\,(NJ3),\,(K)} with $M=\R^d$.}
Let $v\in\Bd(\R^d)\cap\USC(\R^d)$, $w\in\Bd(\R^d)\cap\LSC(\R^d)$ and $u(x,y)=v(x)-w(y)$ for all $(x,y)\in \R^{2d}$.
Let  $(\phi_n)_n$ be a sequence of functions in $\C^2(\R^{2d})$ such that
\begin{align*}
\max_{\R^{2d}}(u-\phi_n)&=(u-\phi_n)(x_n,y_n) \ \ \FOR n\in\N,
\\
\lim_{n\to\infty}(x_n,y_n)&=(\hx,\hy),
\\
\lim_{n\to \infty}\phi_n(x,y) &= \eta(x,y)=\frac {L}2|x-y|^2 \ \ \IN \C^2_{\rm loc}(\R^{2d}).
\end{align*}
Set $p_n:=D_x\phi_n(x_n,y_n)$, $q_n=-D_y\phi_n(x_n,y_n)$ and
 $\bar p:=D_x \eta(\hx,\hy)=-D_y \eta(\hx,\hy)=L(\hx-\hy)$. Finally, set $\gD_{\hx}v(z):=v(\hx+j(\hx,z))-v(\hx)$ and $\gD_{\hy}w(z):=w(\hy+j(\hy,z))-w(\hy)$ for $z\in Z$.

\begin{itemize}
\item[\em(i)] For each $n\in\N$, we have
\beq\label{eq0 oscillation bound}
\bald
|v(x_n+j(x_n,z))-v(x_n)-\1_{W}(z)\langle p_n,j(x_n,z)\rangle|
&\leq [v]+C_0|p_n|
\quad &\ON Z,\\
|w(y_n+j(y_n,z))-w(y_n)+\1_{W}(z)\langle -q_n,j(y_n,z)\rangle|
&\leq [w]+C_0|q_n|
\quad
&\ON Z.
\eald
\eeq
\item[\em(ii)] For every $n\in\N$ large enough, we have
\begin{flalign}
\label{eq Delta x upper bound}
v(x_n+j(x_n,z))-v(x_n)-\1_{W}(z)\langle p_n,j(x_n,z)\rangle
\leq
[v]\1_{Z\setminus W}(z)+\1_{W}(z) (L+1)j^2(z),\\
\label{eq Delta y upper bound}
-w(y_n+j(y_n,z))+w(y_n)-\1_{W}(z)\langle -q_n,j(y_n,z)\rangle
\leq
[w]\1_{Z\setminus W}(z)+\1_{W}(z) (L+1)j^2(z),
\end{flalign}
for all $z\in Z$.\smallskip
\item [\em (iii)] The following holds:
\[
\bald
\limsup_n\Big( \II(x_n,v,p_n)-\II(y_n,w,q_n)\Big)
&\leq
\int_{Z\stm W}\big(\gD_{\hx}v(z)-\gD_{\hy}w(z)\big)\,\nu_{\hy}(dz)\\
&\quad +\fr 12 C_1L |\hx-\hy|^2+
2\big([v]+C_0L|\hx-\hy|\big)\,\go_\nu(|\hx-\hy|). 
\eald
\]
In particular,
\[
\limsup_n\Big( \II(x_n,v,p_n)-\II(y_n,w,q_n)\Big)
\leq
C_0\big([v]+[w]\big)
+\fr 12 C_1L |\hx-\hy|^2
+
2\big([v]+C_0L|\hx-\hy|\big)\,\go_\nu(|\hx-\hy|). 
\]

\end{itemize}
\end{lemma}

\bproof
To ease notation, we will write:
\[
\bald
j_x=j(x,z),\quad&\quad j_y=j(y,z),
\\\gD_x v=v(x+j_x)-v(x),\quad&\quad \gD_y w=w(y+j_y)-w(y)
\qquad
\FOR\ x,y\in\Rd.
\eald
\]
\indent (i) The inequalities \eqref{eq0 oscillation bound} trivially follow in view of condition {\bf (NJ0)}.\smallskip\\
\indent
(ii) It suffices to prove the first inequality, as the argument is analogous for the second.
Since
\[
\gD_{x_n}v(z)-\1_{W}(z)\langle p_n,j_{x_n}(z)\rangle
\leq
[v]
\qquad
\FORALL z\in Z\setminus W,
\]
it suffices to prove the first inequality on $W$.
Let us set $\psi_n(\cdot):=\phi_n(\cdot,y_n)$. We recall that
$\psi_n\in\C^2(\Rd)$ and
\[
\max_{\Rd} (v-\psi_n)=(v-\psi_n)(x_n),\quad D\psi_n(x_n)=p_n.
\]
Hence, for every fixed $z\in W$, there exists $\xi_n=\xi_n(z)$ on the segment joining $x_n$ to $x_n+j_{x_n}(z)$ such that
\[
\gD_{x_n}v(z)-\langle p_n,j_{x_n}(z)\rangle
\leq
\psi_n(x_n+j_{x_n})-\psi_n(x_n)-\langle D\psi_n(x_n),j_{x_n}\rangle
=
\frac12 \langle D^2\psi_n(\xi_n) j_{x_n},j_{x_n}\rangle,
\]
yielding
\[
\gD_{x_n}v(z)-\langle p_n,j_{x_n}(z)\rangle
\leq
\frac12  |D^2\psi_n(\xi_n)||j(z)|^2
\qquad
\ON W.
\]
Since $\psi_n\to \eta(\cdot,\hy)=\frac12 L|\cdot-\hy|^2$ in $\C^2_{\rm loc}(\Rd)$, we derive that, for $n\in\N$ large enough,
$|D^2\psi_n(\xi_n)| \leq L+1$, thus proving the assertion.\smallskip

(iii) Due to
inequality \eqref{eq Delta x upper bound} and the fact that $j^2(\cdot)\in\LL^1(W,\nu_{x_n})$ by {\bf (NJ0)},
we infer that the function $g_n(z):=\gD_{x_n}v(z)-\1_{W}(z)\langle p_n,j_{x_n}(z)\rangle$ is such that $g_n^+\in \LL^1(Z,\nu_{x_n})$.
In view of {\bf (K$'$)}, we infer
\begin{flalign}\label{eq1 oscillation bound}
\II(x_n,v,p_n)&-\II(y_n,w,q_n)
\leq
\int_{Z}  \big(\gD_{x_n}v- \1_{W}(z)\du{p_n,j_{x_n}}\big) \nu_{y_n}(dz) \nonumber\\
&+
\int_{Z}  \big(-\gD_{y_n}w - \1_{W}(z)\du{-q_n,j_{y_n}}\big) \nu_{y_n}(dz)\nonumber\\
&+
2 \|\Delta_{x_n}{v}-\1_{W}(z)\langle p_n,j_{x_n}\rangle\|_\infty\, \go_\nu(|x_n-y_n|). 
\end{flalign}
By \eqref{eq Delta x upper bound}, \eqref{eq Delta y upper bound} and the fact that $j^2(\cdot)\in\LL^1(Z,\nu_{y_n})$ by {\bf (NJ0)}, we derive
\begin{flalign*}
\int_{Z}  \big(\gD_{x_n}v- \1_{W}(z)\du{p_n,j_{x_n}}\big)& \nu_{y_n}(dz)
+
\int_{Z}  \big(-\gD_{y_n} w-\1_{W}(z) \du{-q_n,j_{y_n}}\big) \nu_{y_n}(dz)\\
&=
\int_Z \underbrace{\big(\gD_{x_n}v-\gD_{y_n} w-
\1_{W}(z)\du{p_n,j_{x_n}}
- \1_{W}(z)\du{-q_n,j_{y_n}}\big)}_{f_n(z)}
\nu_{y_n}(dz).
\end{flalign*}
According to \eqref{eq0 oscillation bound}, \eqref{eq Delta x upper bound}, \eqref{eq Delta y upper bound} and {\bf (NJ0)}, the functions $(f_n)_n$ are bounded, and bounded from above by
the function $g:= ([v]+[w])\1_{Z\setminus W}(z) +\1_{W}(z) 2(L+1)j^2(z)$ on $Z$, which belongs to $\LL^1(Z,\nu_y)$ for every $y\in\R^d$ by {\bf (NJ0)}, in particular to $\LL^1(Z,\nu_{\hy})$. Moreover, they satisfy
\beq\label{eq continuity issue}
\limsup_n f_n(z)
\leq
\gD_{\hx} v -\gD_{\hy} w -
\1_{W}(z)\du{\bar p,j_{\hx}-j_{\hy}}
\quad\FORALL z\in Z.
\eeq
Indeed, from the fact that $(x_n,y_n)$ is a maximum point of $u-\phi_n$ on $\R^{2d}$ for each $n\in\N$,
$u-\phi_n$ converges to $u-\eta$ locally uniformly on $\R^{2d}$,
$\lim_n(x_n,y_n)=(\hx,\hy)$ and $u$ is upper semicontinuous, we infer that $(\hx,\hy)$ is a maximum point of $u-\eta$ and
\[
\liminf_n u(x_n,y_n)=\limsup_n u(x_n,y_n)=u(\hx,\hy).
\]
By the upper semicontinuity of $v$ and $-w$, this is only possible if $\lim_n v(x_n)=v(\hx)$ and $\lim_n w(y_n)=w(\hy)$. This, together with the upper semicontinuity of $v$ and $-w$ again, readily implies \eqref{eq continuity issue}.\smallskip

By taking the limsup of \eqref{eq1 oscillation bound} and by making use of Lemma~\ref{Fatou limsup} (note that, by {\bf (K)}, the measures $(\nu_{y_n})_n$ and $\nu_{\hy}$ satisfy condition \mutwo of Appendix~\ref{app real analysis} with $K=1$ and $\delta_n=\go_\nu(|y_n-\hy|)$), we get
\[
\bald
\limsup_n\Big( &\II(x_n,v,p_n)-\II(y_n,w,q_n)\Big)\\
&\leq
\underbrace{\int_Z \big(\gD_{\hx} v -\gD_{\hy} w - \1_{W}(z)\du{\bar p,j_{\hx}-j_{\hy}}\big)\,\nu_{\hy}(dz)}_{I}
+
2\big([v]+C_0L|\hx-\hy|\big)\,\go_\nu(|\hx-\hy|), 
\eald
\]
where we also used the first inequality in \eqref{eq0 oscillation bound}, the fact that $p_n\to\bar p$ with $|\bar p|=L|\hx-\hy|$, and the continuity of $\go_\nu$.

Now we use the fact, remarked above, that $(\hx,\hy)$ is a maximum point of $u-\eta$, namely
\[
 v(x)-w(y)-(v(\hx)-w(\hy))\leq \fr L2 (|x-y|^2-|\hx-\hy|^2)
 \qquad
 \FORALL\ x,y\in\R^d.
 \]
We derive, for every $z\in Z$,
 \[\bald
 \gD_\hx v
 -\gD_{\hy} w -\du{\bar p,j_{\hx}-j_{\hy}}
 &\leq
 \fr L2 (|\hx-\hy+j_{\hx}-j_{\hy}|^2-|\hx-\hy|^2)-\du{\bar p,j_{\hx}-j_{\hy}}
\\&=\fr L2 |j_{\hx}-j_{\hy}|^2+L\du{\hx-\hy,j_{\hx}-j_{\hy}}-L\du{\hx-\hy,j_{\hx}-j_{\hy}},
\eald\]
i.e.,
 \[
 \gD_{\hx} v -\gD_{\hy} w -\du{\bar p,j_{\hx}-j_{\hy}}
 \leq \fr L2 |j_{\hx}-j_{\hy}|^2\qquad\FORALL\ z\in Z.
\]
By splitting the integral $I$ over $Z\stm W$ and $W$ and by using {\bf (NJ3)}, we find that
\[
\bald
I
&=
\int_{Z\stm W}\big(\gD_{\hx} v -\gD_{\hy} w\big)\,\nu_{\hy}(dz)
+
\int_W \big(\gD_{\hx} v -\gD_{\hy} w - \du{\bar p,j_{\hx}-j_{\hy}}\big)\,\nu_{\hy}(dz)\\
&\leq
\int_{Z\stm W}\big(\gD_{\hx} v -\gD_{\hy} w\big)\,\nu_{\hy}(dz)
+
\fr 12 L\int_W|j_{\hx}-j_{\hy}|^2\,\nu_{\hy}(dz)\\
&\leq
\int_{Z\stm W}\big(\gD_{\hx} v -\gD_{\hy} w\big)\,\nu_{\hy}(dz)
+
\fr 12 C_1L|\hx-\hy|^2,
\eald
\]
which, together with the inequality obtained above for the $\limsup$, gives the first assertion in (iii).
The last assertion in (iii) follows from this by noticing that $\gD_{\hx} v -\gD_{\hy} w\leq [v]+[w]$ on $Z$ and that $\nu_{\hy}(Z\stm W)\leq C_0$ by {\bf (NJ0)}.
\eproof

\section{Comparison principle and existence of solutions on the torus}\label{sec existence}

In this section and in Sections~\ref{sec oscillation} and \ref{sec Lipschitz}, we will work exclusively on the torus, i.e. we take $M:=\M$ in \eqref{eq5} and in the standing assumptions of Section~\ref{sec preliminaries}. Accordingly, in view of the identification of Section~\ref{sec notation}, functions on $\M$ will be regarded as $\Z^d$-periodic functions on $\R^d$, and $\C^2(\M)=\C^2_{\rm b}(\M)$ is the class of test functions in Definition~\ref{def viscosity}.

In this section we prove that, for any $\gl>0$, equation \eqref{eq5} admits a unique continuous solution. As usual, the key step consists in establishing a comparison principle for semicontinuous sub and supersolutions of \eqref{eq5}.

\begin{theorem}\label{thm2}  Assume {\bf(H0)},{\bf (H1)},{\bf (H2)},{\bf (A)},{\bf (NJ0)},{\bf (NJ3)},{\bf (K)},
and let $\gl>0$.
Let $v\in\Bd(\M)\cap\USC(\M)$ and $w\in\Bd(\M)\cap\LSC(\M)$ be sub and supersolutions to
\eqref{eq5},
respectively.
Then $v\leq w$ in $\M$.
\end{theorem}

{Once the above theorem is established, Perron's method yields the existence of a unique continuous solution to \eqref{eq5}, see Theorem~\ref{thm existence} at the end of this section.}

{Theorem~\ref{thm2}} is a straightforward consequence of the following proposition.

\begin{proposition}\label{prop2} Assume {\bf(H0)},{\bf (H1)},{\bf (H2)},{\bf (A)},{\bf (NJ0)},{\bf (NJ3)},{\bf (K)},
and let $\lambda>0$. Let $U$ be a nonempty, open subset of $\M$.
Let $v\in\Bd(\M)\cap\USC(\M)$ and $w\in\Bd(\M)\cap\LSC(\M)$ be sub and supersolutions to
\[
\gl u+H(x,Du)-\II u-\tr[A D^2u]=0 \ \ \ \IN U,
\]
respectively.
Then, we have\, $\sup\limits_U(v-w)\leq \max\limits_{\M\stm U}(v-w)_+$, where
the right-hand side of the inequality is understood as zero if $U=\M$.
\end{proposition}

\bproof Suppose, by contradiction, that $\sup_U(v-w)>\max_{\M\stm U}(v-w)_+$.
We choose $\gth>1$ close enough to $1$ so that $\sup_U(v-\gth w)>\max_{\M\stm U}(v-\gth w)_+$.  We may also assume that
\beq\label{prop2.1}
\gl \sup_U(v-\gth w)>(\gth-1)(D_0+2),
\eeq
where $D_0$ is the constant from {\bf(H1)}.

We set $w_\gth=\gth w$. Observe that, in the viscosity sense,
\[
\gl w_\gth-\II w_\gth+\gth H(x,\gth^{-1} Dw_\gth)-\tr[A D^2w_\gth]\geq 0 \ \ \IN\, U.
\]
Let $k\in\N$ and consider the function
\[
\Phi_k(x,y)=v(x)-w_\gth(y)-\fr k2 |x-y|^2 \ \ \IN \R^{2d}.
\]
Let $(x_k,y_k)$ be a
maximum point of $\Phi_k$, which, by the periodicity of $v$ and $w$, can be chosen with $x_k\in[0,1]^d$. By passing to a subsequence, we may assume, cf. \cite[Proposition 3.7]{users}, that
\begin{equation}\label{eq users}
\lim_{k\to\infty} k|x_k-y_k|^2=0 \quad \AND\quad \lim_{k\to\infty} x_k=\bar x
\end{equation}
for some $\bar x\in\R^{d}$. It follows that $\lim\limits_{k\to\infty} y_k=\bar x$.
The standard observation is that
\[
\lim_{k\to\infty} v(x_k)=v(\bar x), \quad \lim_{k\to\infty} w_\gth (y_k)=w_\gth(\bar x), \quad\AND\quad (v-w_\gth)(\bar x)=\max_{\M} (v-w_\gth)>0.
\]
By the assumption that $\sup_U(v-w_\gth)>\max_{\M\stm U}(v-w_\gth)_+$, we have
$\bar x\in U$. Hence, we may assume that $x_k,y_k \in U$ and
\[
\max_{\R^{2d}} \Phi_k(x,y)=\Phi_k(x_k,y_k)>0
\]
for all $k\in\N$.
Note that, from \eqref{prop2.1}, we have
\beq\label{prop2.2}
\gl (v(x_k)-w_\gth(y_k))
\geq
\gl \Phi_k(x_k,y_k)
\geq
\gl \Phi_k(\bar x,\bar x)
=
\gl \max_{\M}(v-w_\gth)>(\gth-1)(D_0+2).
\eeq
We now invoke the maximum principle stated in Proposition~\ref{app prop maximum principle}, with $(w_\gth,k)$ in place of $(w,L)$, to infer that,
if we set
$\eta(x,y):=\fr k2|x-y|^2$ and $u(x,y):=v(x)-w_\gth(y)$, then there exist $\{(\xi_n,\eta_n)\}_{n\in\N}\subset \R^{2d}$,
$\{(X_n,Y_n)\}_{n\in\N}\subset \cS(d)\tim\cS(d)$, and $\{\phi_n\}_{n\in\N}\subset \C^2(\R^{2d})$
such that
\begin{align}
\notag
\lim_{n\to\infty}(\xi_n,\eta_n)&=(x_k,y_k),
\\
\notag \max_{\R^{2d}}(u-\phi_n)&=(u-\phi_n)(\xi_n,\eta_n) \ \ \FOR n\in\N,
\\
\notag (D_x\phi_n(\xi_n,\eta_n),X_n)&\in J^{2,+}v(\xi_n) \ \ \FOR n\in\N,
\\\notag
(D_y\phi_n(\xi_n,\eta_n),Y_n)&\in J^{2,+}(-w_\gth)(\eta_n) \ \ \FOR n\in\N,
\\
\notag
\bmat X_n&0 \\ 0 &Y_n\emat&\leq k \bmat I_d&-I_d\\ -I_d&I_d\emat +\fr 1n I_{2d}
 \ \ \FOR n\in\N,
\\ \notag
\lim_{n\to \infty}\phi_n &= \eta \ \ \IN \C^2_{\rm loc}(\R^{2d}).
\end{align}
Since $x_k,y_k\in U$, we may assume, up to passing to a subsequence,
that $\xi_n,\eta_n\in U$ for all $n\in\N$.
Hence, by the viscosity properties of $v,w_\gth$ (see Proposition~\ref{prop jets}), we obtain, for each $n\in\N$,
\beq\label{prop2.3}\left\{\,\bald
&\gl v(\xi_n)+H(\xi_n,p_n)\leq \II(\xi_n,v,p_n)+\tr [A(\xi_n)X_n],
\\&
\gl w_\gth(\eta_n)+\gth H(\eta_n, \gth^{-1} q_n)\geq \II(\eta_n, w_\gth,q_n)+\tr[A(\eta_n)(-Y_n)],
\eald
\right.
\eeq
where $p_n:=D_x\phi_n(\xi_n,\eta_n)$, $q_n=-D_y\phi_n(\xi_n,\eta_n)$, and $\II(x,\psi,p)$ is
the quantity defined by \eqref{def I u p}. By subtracting the two inequalities in \eqref{prop2.3}, we get, for every $n\in\N$,
\beq\label{prop2.3 bis}
\gl u(\xi_n,\eta_n)+H(\xi_n,p_n)-\gth H(\eta_n,\gth^{-1}q_n)\leq J_n+M_n,
\eeq
where
\[
J_n:=\II(\xi_n,v,p_n)-\II(\eta_n,w_\gth,q_n),\qquad M_n:=\tr[A(\xi_n)X_n+A(\eta_n)Y_n].
\]
We now send $n\to\infty$ in \eqref{prop2.3 bis}. Since $(\xi_n,\eta_n)$ is a maximum point of $u-\phi_n$ and $u\in \USC(\R^{2d})$, it follows that
\[
\lim_{n\to \infty}u(\xi_n,\eta_n)=u(x_k,y_k)=v(x_k)-w_\gth(y_k).
\]
Let us set $r_k:=x_k-y_k$ and note that
\[
\lim_{n\to\infty}(p_n, -q_n)=\lim_{n\to \infty}D\phi_n(\xi_n,\eta_n)=D\eta(x_k,y_k)=
(k(x_k-y_k),k(y_k-x_k))=k(r_k,-r_k).
\]
Hence, by {\bf (H0)},
\[
\lim_{n\to\infty}\big(H(\xi_n,p_n)-\gth H(\eta_n,\gth^{-1}q_n)\big)=H(x_k,kr_k)-\gth H(y_k,\gth^{-1}kr_k).
\]
Furthermore, we deduce by Lemma~\ref{lemma trace estimate} that
\[
M_n\leq d'kC_\gs^2|\xi_n-\eta_n|^2+\fr{2d'C_\gs^2}{n},
\]
hence,
\[
\limsup_{n\to \infty}M_n\leq d'kC_\gs^2|x_k-y_k|^2=d'C_\gs^2 k|r_k|^2.
\]
Also, we infer from Lemma~\ref{lemma L1 upper bound}-(iii), applied with $(w_\gth,k,x_k,y_k)$ in place of $(w,L,\hx,\hy)$, that
\[
\limsup_{n\to\infty}J_n\leq
E_k+\fr 12 C_1k |r_k|^2+2\big([v]+C_0k|r_k|\big)\,\go_\nu(|r_k|), 
\]
where
\[
E_k:=\int_{Z\stm W}\big(v(x_k+j(x_k,z))-v(x_k)-w_\gth(y_k+j(y_k,z))+w_\gth(y_k)\big)\,\nu_{y_k}(dz).
\]
We claim that
\beq\label{prop2.4}
\limsup_{k\to\infty} E_k\leq 0.
\eeq
Indeed, the integrands
\[
f_k(z):=v(x_k+j(x_k,z))-v(x_k)-w_\gth(y_k+j(y_k,z))+w_\gth(y_k),\qquad z\in Z\stm W,
\]
are bounded from above by the constant $[v]+[w_\gth]$, which belongs to $\LL^1(Z\stm W,\nu_{\bar x})$ since $\nu_{\bar x}(Z\stm W)\leq C_0$ by {\bf (NJ0)}. Furthermore, by the continuity of $x\mapsto j(x,z)$, the upper semicontinuity of $v$, the lower semicontinuity of $w_\gth$ and the fact that $\lim_k v(x_k)=v(\bar x)$ and $\lim_k w_\gth(y_k)=w_\gth(\bar x)$, we have, for every $z\in Z\stm W$,
\[
\limsup_{k\to\infty} f_k(z)\leq (v-w_\gth)(\bar x+j(\bar x,z))-(v-w_\gth)(\bar x)\leq 0,
\]
where the last inequality holds since $\bar x$ is a maximum point of the $\Z^d$-periodic function $v-w_\gth$ on $\R^d$. Since, by {\bf (K)}, the measures $(\nu_{y_k})_k$ and $\nu_{\bar x}$, restricted to $Z\stm W$, satisfy condition \mutwo of Appendix~\ref{app real analysis} with $K=1$ and $\delta_k=\go_\nu(|y_k-\bar x|)$, the claim \eqref{prop2.4} follows from Lemma~\ref{Fatou limsup}.

By letting $n\to\infty$ in \eqref{prop2.3 bis} and by taking into account the above limits, we find that, for all $k$,
\beq\label{prop2.5}
\bald
\gl(v(x_k)-w_\gth(y_k))&+H(x_k,kr_k)-\gth H(y_k,\gth^{-1}kr_k)\\
&\leq
\Big(d'C_\gs^2+\fr 12 C_1\Big)k |r_k|^2+2\big([v]+C_0k|r_k|\big)\,\go_\nu(|r_k|) +E_k.
\eald
\eeq
Appealing to {\bf(H1),\,(H2)}, we may calculate that
\[\bald
H(x_k,kr_k)&=\gth \gth^{-1}H(x_k,\gth\gth^{-1}kr_k)
\\&
\geq \gth\left(H(x_k, \gth^{-1}kr_k)+(1-\gth^{-1})(\b|\gth^{-1}kr_k|^m-D_0)\right)
\\&
\geq \gth H(y_k, \gth^{-1}kr_k)-\gth L_H|r_k|(|\gth^{-1}kr_k|^m+1)
+(\gth-1)\b|\gth^{-1}kr_k|^m-(\gth-1) D_0,
\eald
\]
i.e.
\[
H(x_k,kr_k)-\gth H(y_k,\gth^{-1}kr_k)\geq -\gth L_H|r_k|\big(|\gth^{-1}kr_k|^m+1\big)+(\gth-1)\b|\gth^{-1}kr_k|^m-(\gth-1) D_0.
\]
By plugging this inequality and \eqref{prop2.2} into \eqref{prop2.5}, we get
\[
\bald
(\gth-1)(D_0+2)&-\gth L_H|r_k|\big(|\gth^{-1}kr_k|^m+1\big)+(\gth-1)\b|\gth^{-1}kr_k|^m-(\gth-1) D_0\\
&<
\Big(d'C_\gs^2+\fr 12 C_1\Big)k |r_k|^2+2\big([v]+C_0k|r_k|\big)\,\go_\nu(|r_k|) +E_k,
\eald
\]
that is, after canceling out the terms $\pm(\gth-1)D_0$ and rearranging,
\[
\bald
2(\gth-1)&+|\gth^{-1}kr_k|^m\big(\b(\gth-1) -\gth L_H|r_k|\big)-\gth L_H|r_k|\\
&\leq
\Big(d'C_\gs^2+\fr 12 C_1\Big)k |r_k|^2+2[v]\,\go_\nu(|r_k|)+2C_0k|r_k|\,\go_\nu(|r_k|) +E_k.
\eald
\]
The term $2C_0k|r_k|\,\go_\nu(|r_k|)$ need not be infinitesimal as $k\to\infty$, unless {\bf (KL)} holds, and we absorb it into the coercive term appearing on the left-hand side. By Young's inequality
\[
ab\leq \fr{\ep^m}{m}\,a^m+\fr{\ep^{-m'}}{m'}\,b^{m'}\qquad\text{for all $a,b\geq 0$ and $\ep>0$, with $m':=\fr{m}{m-1}$},
\]
we have
\[
2C_0k|r_k|\,\go_\nu(|r_k|)=\big|\gth^{-1}kr_k\big|\,\big(2C_0\gth\,\go_\nu(|r_k|)\big)
\leq
\fr{\b(\gth-1)}{2}\,|\gth^{-1}kr_k|^m+C_\gth\,\go_\nu(|r_k|)^{m'},
\]
where $C_\gth:=\fr{1}{m'}\big(m\b(\gth-1)/2\big)^{-\fr{m'}{m}}(2C_0\gth)^{m'}$. Hence
\[
\bald
2(\gth-1)&+|\gth^{-1}kr_k|^m\Big(\fr{\b(\gth-1)}{2} -\gth L_H|r_k|\Big)-\gth L_H|r_k|\\
&\leq
\Big(d'C_\gs^2+\fr 12 C_1\Big)k |r_k|^2+2[v]\,\go_\nu(|r_k|)+C_\gth\,\go_\nu(|r_k|)^{m'}+E_k.
\eald
\]
Since $\lim_{k\to \infty} r_k=0$, we may assume, by possibly extracting a subsequence (not relabeled),  that
\[
\b(\gth-1)>2\gth L_H|r_k| 
\qquad
\FORALL k\in\N,
\]
which implies also that $\gth-1>\gth L_H|r_k|$ (recall that $\b\leq 1$). With this choice, we have
\[
\gth-1 \leq
\Big(d'C_\gs^2+\fr 12 C_1\Big)k |r_k|^2+2[v]\,\go_\nu(|r_k|)+C_\gth\,\go_\nu(|r_k|)^{m'} +E_k.
\]
Now we send $k\to +\infty$. Recalling that  $\lim_k k|r_k|^2=0$ in view of \eqref{eq users}, that $\lim_k\go_\nu(|r_k|)=0$ and that $\limsup_k E_k\leq 0$ by \eqref{prop2.4},
we conclude that $\gth-1\leq 0$, yielding a contradiction.
\eproof

We end this section by stating the announced existence result.

\begin{theorem}\label{thm existence}
Assume {\bf(H0)}, {\bf (H1)}, {\bf (H2)}, {\bf (A)}, {\bf (NJ0)}, {\bf (NJ3)}, {\bf (K)}, let $\gl>0$ and let $H_0:=1+\|H(\cdot,0)\|_\infty$. Then there exists a unique solution $u\in\C(\M)$ of \eqref{eq5}. Furthermore, $\|u\|_\infty\leq H_0/\gl$.
\end{theorem}

Uniqueness and the bound $\|u\|_\infty\leq H_0/\gl$ follow from Theorem~\ref{thm2}, the constant functions $-H_0/\gl$ and $H_0/\gl$ being a sub and a supersolution of \eqref{eq5} by Remark~\ref{rem classical}. Existence is obtained through Perron's method, starting from these constant functions and making use of Proposition~\ref{prop sup inf} and of the comparison principle stated in Theorem~\ref{thm2}; the argument is the same as in \cite[Theorem~2.5]{DI25}, to which we refer for the details, see also the proof of Theorem~\ref{thm existence whole}. The Lipschitz continuity of the solution will be established in Section~\ref{sec Lipschitz}, under stronger assumptions on the nonlocal term.

\section{Oscillation bounds on the torus}\label{sec oscillation}

In this section we establish a bound on the oscillation of continuous solutions of equation \eqref{eq5}, which is independent of the discount factor $\gl\geq 0$. The precise statement is the following.

\begin{proposition}\label{prop1} Assume {\bf (H0)},{\bf (H1)},{\bf (H2)},{\bf (A)},{\bf (NJ0)},{\bf (NJ3)},{\bf (K)}.
Let $\gl\geq 0$ and $u\in \C(\M)$ be a solution of \eqref{eq5}.
Let $H_0:=1+\|H(\cdot,0)\|_\infty$.
Then, there is a constant $C>0$, depending only on $H_0$, $C_0$, $C_1$, $\b$, $m$, $D_0$, $L_H$, $C_\gs$, $d'$, $d$, and $\go_\nu(\sqrt d)$, such that
$\osc(u)\leq C$.
\end{proposition}

\bproof  First of all, we observe that
we may assume that $\min_{\M} u=0$, which means that $\max_{\M} u=\osc(u)$.

Indeed, if we set $v:=u-\min u$, then $\min v=0$ and $v$ satisfies
\[
\gl v+\widetilde{H}(x, Dv)-\II v-\tr[AD^2v]=0 \ \ \IN \M,
\]
where $\widetilde{H}(x,p):=H(x,p)+\gl\min u$. Since $u$ is a solution of \eqref{eq5}, we have
$\gl u(x)+H_0\geq 0$ and $\gl u(y)-H_0\leq 0$ at any minimum point $x$ and maximum
point $y$, respectively, which show that $\gl|\min u|\leq H_0$ and $\|\widetilde{H}-H\|_\infty \leq H_0$.
It is clear that $\widetilde{H}$ satisfies {\bf(H0),\,(H2)}. Let $m,\,\b,\,D_0$ be the constants from
{\bf(H1)} and let $\mu\in(0,1)$ and $x,p\in \R^d$. We compute that
\[\bald
\mu\widetilde{H}(x,\mu^{-1}p)
&=\mu(H(x,\mu^{-1}p)+\gl \min u)
\\&\geq H(x,p)+(1-\mu)(\b|p|^m-D_0)+\mu\gl\min u
\\&=H(x,p)+\gl \min u+(1-\mu)(\b|p|^m-D_0-\gl \min u)
\\&\geq \widetilde{H}(x,p)+(1-\mu)(\b|p|^m-D_0-H_0).
\eald\]
Furthermore, note that $\osc(v)=\osc(u)$.  Thus, replacing $(u,H,D_0)$ with $(v,\widetilde{H},D_0+H_0)$ if necessary,
we may assume that $\min_{\M} u=0$.

Let $R_i>1$, $i=1,2$, be constants. Using {\bf(H1)} twice, we deduce that
\begin{align}\label{eq5+}
H(x,R_1R_2p)&=R_1R_1^{-1}H(x,R_1R_2p)
\\&\notag
\geq R_1(H(x,R_2p)+(1-R_1^{-1})(\b R_2^m|p|^m-D_0))
\\&\notag
=R_1R_2R_2^{-1}H(x,R_2p)+(R_1-1)(\b R_2^m|p|^m-D_0)
\\&\notag
\geq R_1R_2(H(x,p)+(1-R_2^{-1})(\b|p|^m-D_0))+(R_1-1)\b R_2^m|p|^m
\\&\notag
\quad -(R_1-1)D_0
\\&\notag
=R_1R_2 H(x,p)+R_1(R_2-1)\b|p|^m -R_1(R_2-1)D_0
\\
&\notag
\quad+(R_1-1)\b R_2^m|p|^m-(R_1-1)D_0
\\&\notag
\geq R_1R_2 H(x,p)+(R_1-1)\b R_2^m|p|^m-(R_1-1+R_1(R_2-1))D_0
\\&\notag
\geq R_1R_2H(x,p)+(R_1-1)\b R_2^m|p|^m-R_1R_2D_0.
\end{align}
Let $L_H$ be the constant from {\bf(H2)}.
We fix $R_1>1$ arbitrarily (for example, $R_1=2$) and then select $R_2>1$ so that
\[
2R_1R_2L_H\sqrt{d}\leq (R_1-1)\b R_2^m,
\]
which is possible since $m>1$. For such a pair $(R_1,R_2)$, we set $R=R_1R_2$, to obtain
\beq\label{eq6}
H(x,Rp)\geq RH(x,p)+2RL_H\sqrt{d}\,|p|^m-RD_0.
\eeq

Set $\gd:=1/(2\sqrt{d}R)$. For $\gL>0$, set $L:=\gL+\gd[u]$. Consider the function
\[
\Phi(x,y):=u(x)-Ru(y)-RL|x-y| \ \ \ON \R^{2d}.
\]

We show that, for sufficiently large $\gL>0$,
\beq\label{eq7}
\max \Phi\leq 0.
\eeq
For such an $\gL$, we have
\[
\max u-R\min u=u(\bar x)-Ru(\bar y)\leq RL|\bar x-\bar y|,
\]
where $(\bar x,\bar y)\in\R^{2d}$ is chosen so that $u(\bar x)=\max_{\M} u$
and $u(\bar y)=\min_{\M} u=0$. Here, by the periodicity of $u$, we may assume that
$|\bar x-\bar y|\leq \sqrt{d}$.
Thus, we deduce that $[u]=\max_{\M} u\leq RL\sqrt{d}=R\sqrt{d}\,\gL+\fr12[u]$ and hence,
$\osc(u)=[u]\leq 2R\gL\sqrt{d}$.

We will indeed show that there is a constant $\gL_0>0$, depending only on
the structure constants (i.e., $H_0,\, C_0,\, C_1,\, \b,\, m,\, D_0,\,L_H,\,C_\gs,\,d'$ and $\go_\nu(\sqrt d)$) and $d$, such that for any $\gL\geq \gL_0$, \eqref{eq7} holds.
In particular, we have
\beq\label{eq7+}
\osc(u)\leq 2R\gL_0\sqrt{d}.
\eeq

To see this, given a constant $\gL>0$, we assume that
\[
\max_{\R^{2d}}\Phi>0.
\]
Let $(\hx,\hy)$ be a maximum point of the function $\Phi$. By the periodicity of $u$, we may assume that $|\hx-\hy|\leq \sqrt{d}$. Observe that $\hx\not=\hy$. Indeed, otherwise,  we have $\hx=\hy$
and, since $u\geq 0$ and $R>1$,
\[
0<\Phi(\hx,\hx)=u(\hx)-Ru(\hx)=(1-R)u(\hx)\leq 0, \ \ \text{ a contradiction.}
\]

Set $v:=Ru$ and note that $v$ is a solution of
\[
\gl v-\II v+RH(x,R^{-1}Dv)-\tr[A D^2v]=0 \ \ \IN \M.
\]

We apply the maximum principle stated in Appendix~\ref{app maximum principle}, see Proposition~\ref{app prop maximum principle}, with $(u,v)$ in place of $(v,w)$.  Set $w(x,y):=u(x)-v(y)$
for $(x,y)\in\R^{2d}$. Since $\Phi$ attains its maximum at $(\hx,\hy)$ and $\hx\not=\hy$, Lemma~\ref{app lemma useful} (with $(u,v,RL)$ in place of $(v,w,L)$) shows that, for $\gb:=\fr{1}{|\hx-\hy|}$, the function $w(x,y)-2^{-1}RL\gb|x-y|^2$
has a maximum at $(\hx,\hy)$ as well. Set $\eta(x,y):=2^{-1}RL\gb|x-y|^2$ for $(x,y)\in\R^{2d}$.
We may choose
sequences
$\{(x_n,y_n)\}_{n\in\N}\subset \R^{2d}$, $\{(X_n,Y_n)\}_{n\in\N}\subset \cS(d)\tim\cS(d)$,
and $\{\phi_n\}_{n\in\N}\subset \C^2(\R^{2d}) $ having the properties:
\begin{align}
\label{eq8}
\lim_{n\to\infty}(x_n,y_n)&=(\hx,\hy),
\\
\notag\max_{\R^{2d}}(w-\phi_n)&=(w-\phi_n)(x_n,y_n) \ \ \FOR n\in\N,
\\
\label{eq10}(D_x\phi_n(x_n,y_n),X_n)&\in J^{2,+}u(x_n) \ \ \FOR n\in\N,
\\\label{eq11}
(D_y\phi_n(x_n,y_n),Y_n)&\in J^{2,+}(-v)(y_n) \ \ \FOR n\in\N,
\\
\label{eq12}
\bmat X_n&0 \\ 0 &Y_n\emat&\leq RL\gb \bmat I_d&-I_d \\ -I_d&I_d\emat + \fr 1n I_{2d} \ \ \FOR n\in\N,
\\\label{eq13}
\lim_{n\to \infty}\phi_n &= \eta \ \ \IN \C^2_{\rm loc}(\R^{2d}).
\end{align}

Set $p_n:=D_x\phi_n(x_n,y_n)$ and $q_n:=-D_y\phi_n(x_n,y_n)$. Since $J^{2,+}(-v)(y_n)=-J^{2,-}v(y_n)$, conditions \eqref{eq10} and \eqref{eq11} read $(p_n,X_n)\in J^{2,+}u(x_n)$ and $(q_n,-Y_n)\in J^{2,-}v(y_n)$. Hence, by the viscosity properties of $u,v$ in the form given by Proposition~\ref{prop jets}, we obtain, for $n\in\N$,
\beq\label{eq14}\left\{\,\bald
&\gl u(x_n)-\II (x_n,u,p_n)
+H(x_n,p_n)-\tr[A(x_n)X_n]\leq 0,
\\&\gl v(y_n)-\II(y_n,v,q_n)
+RH(y_n,R^{-1}q_n)-\tr[A(y_n)(-Y_n)]\geq 0,
\eald\right.
\eeq
where $\II(x,\psi,p)$ is the quantity defined in \eqref{def I u p}.
We note by \eqref{eq8} and \eqref{eq13} that
\[
\lim_{n\to\infty}(p_n,q_n)=(D_x\eta(\hx,\hy),-D_y\eta(\hx,\hy))
=RL\gb(\hx-\hy, \hx-\hy).
\]
Hence, setting $\hp:=\fr{\hx-\hy}{|\hx-\hy|}=\gb (\hx-\hy)$, we have
\[
\lim_{n\to \infty}p_n=\lim_{n\to \infty}q_n=RL\hp.
\]
From \eqref{eq14} we get, for all $n\in\N$,
\begin{flalign}
\gl(u(x_n)-v(y_n))+H(x_n,p_n)-RH(y_n,R^{-1}q_n)
&\leq
\II (x_n,u,p_n)-\II(y_n,v,q_n) \notag\\
&+
\tr[A(x_n)X_n+A(y_n)Y_n].\label{eq14 bis}
\end{flalign}
We make use of Lemma~\ref{lemma L1 upper bound}-(iii) with $RL\beta$ in place of $L$ and $(u,v)$ in place of $(v,w)$ to get
\[
\bald
\limsup_n\big( \II(x_n,u,p_n)&-\II(y_n,v,q_n)\big)\\
&\leq
C_0\big([u]+[v]\big)+
\fr 12 C_1LR \beta |\hx-\hy|^2
+
2\big([u]+C_0LR\beta|\hx-\hy|\big)\,\go_\nu(|\hx-\hy|) \\
&=
C_0(1+R)[u]+
\fr 12 C_1LR |\hx-\hy|
+
2\big([u]+C_0LR\big)\,\go_\nu(|\hx-\hy|), 
\eald
\]
{where we have used that $\beta=1/|\hx-\hy|$ and $[v]=R[u]$.}
By recalling that $|\hx-\hy|\leq \sqrt d$ and that $\go_\nu$ is nondecreasing, we conclude that
\beq\label{claim1 oscillation bound}
\limsup_n\big( \II(x_n,u,p_n)-\II(y_n,v,q_n)\big)
\leq
C_3[u]+C_4L
\eeq
with $C_3:=C_0(1+R)+2\go_\nu(\sqrt{d})$ and $C_4:=R\big(\fr 12 C_1\sqrt{d}+2C_0\go_\nu(\sqrt{d})\big)$.\smallskip

By \eqref{eq12}, we can apply Lemma~\ref{lemma trace estimate} with $RL\gb$ in place of $L$, and we furthermore have
\[
\tr[A(x_n)X_n+A(y_n)Y_n]
\leq
 d'RL\gb C_\gs^2|x_n-y_n|^2
+\fr{2d' C_\gs^2}{n},
\]
hence
\beq\label{eq19}
\limsup_{n\to+\infty}\tr[A(x_n) X_n+A(y_n)Y_n]\leq d'RL\gb C_\gs^2|\hx-\hy|^2=d'RL C_\gs^2|\hx-\hy|
\leq d'RLC_\gs^2\sqrt{d}.
\eeq

Since $\Phi(\hx,\hy)>0$ and $\gl\geq 0$, we have $\gl(u(\hx)-v(\hy))\geq 0$. Hence, by letting $n\to\infty$ in \eqref{eq14 bis} and by using
\eqref{claim1 oscillation bound} and \eqref{eq19}, we obtain
\begin{align}\label{eq20}
H(\hx,RL\hp)-RH(\hy,L\hp)
&\leq
\limsup_n\big( \II (x_n,u,p_n)-\II (y_n,v,q_n)\big)\\
&\notag
\quad +\limsup_{n\to +\infty}\tr[A(x_n)X_n+A(y_n)Y_n]\\
&\notag
\leq C_3[u]+(C_4+d' C_\gs^2\sqrt{d}R)L.
\end{align}
Thanks to \eqref{eq6}, we have
\[
H(\hx,RL\hp)\geq RH(\hx,L\hp)+2RL_H\sqrt{d}\,L^m-RD_0.
\]
By {\bf (H2)}, we have
\[
H(\hx,L\hp)\geq H(\hy,L\hp)-L_H|\hx-\hy|(|L\hp|^m+1)
\geq H(\hy,L\hp)-L_H(L^m+1)\sqrt{d}.
\]
Combining these two yields
\beq\label{eq20+}
H(\hx,RL\hp)-RH(\hy,L\hp)\geq RL_H\sqrt{d}\,L^m-RD_0-RL_H\sqrt{d}.
\eeq
This, together with \eqref{eq20}, yields
\[
RL_H\sqrt{d}\,L^m\leq RD_0+RL_H\sqrt{d} +(C_4+d'C_\gs^2\sqrt{d}R)L+C_3[u].
\]
By the definition of $L$ and $\delta$, we have
\[L=\gL+\gd[u]=\gL+\fr{[u]}{2\sqrt{d}R}> \fr{1}{2\sqrt{d}RC_3}C_3[u],
\]
hence
\beq\label{eq21}
RL_H\sqrt{d}\,L^m\leq RD_0+RL_H\sqrt{d} +(C_4+d'C_\gs^2\sqrt{d}R)L+2\sqrt{d}RC_3 L.
\eeq
Since $m>1$, we can select $\gL_0>0$ so that for all $\gL\geq \gL_0$,
\[
RL_H\sqrt{d}\,L^m>RD_0+RL_H\sqrt{d}
+(C_4+d' C_\gs^2\sqrt{d}R+2\sqrt{d}C_3R)L,
\]
contradicting \eqref{eq21}. Thus \eqref{eq7} holds if $\gL=\gL_0$.
\eproof

\begin{remark}\label{rem1} Condition {\bf(H1)} implies that
\beq\label{eq21+}
\lim_{r\to +\infty}\inf_{(x,p)\in \M\tim (\R^d\stm B_r(0))}H(x,p)=+\infty.
\eeq
Indeed, taking the minimum of both sides of \eqref{eq5+}, with $R_1=2$, on $\M\tim\pl B$, we find that
\[
\min_{\M\tim \pl B_{2R_2}(0)}H\geq 2R_2\min_{\M\tim\pl B}H +\b R_2^m-2R_2D_0.
\]
Since $m>1$, the right-hand side of the inequality above diverges to $+\infty$ as $R_2\to +\infty$, which
proves \eqref{eq21+}.
\end{remark}

The following remark is not needed in the sequel; we record it since it clarifies which features of the Hamiltonian are actually used in the proof of Proposition~\ref{prop1}.

\begin{remark}\label{rem2}
Conditions {\bf (H1)} and {\bf (H2)} enter the proof above only through inequality \eqref{eq20+}, which follows from an application of {\bf(H2)}, with $p=L\hp$, and two applications of {\bf(H1)}, with $(p,\mu)=(R_2L\hp,R_1^{-1})$ and $(L\hp,R_2^{-1})$, respectively. Once $R=R_1R_2$ has been fixed, $\gL_0>0$ can be chosen as any positive number such that
\[
RL_H\sqrt{d}\,t^m>RD_0+RL_H\sqrt{d}+(C_4+d' C_\gs^2\sqrt{d}R+2\sqrt{d}C_3R)\,t\qquad\FORALL t\geq \gL_0,
\]
to conclude \eqref{eq7+}. Moreover, one possible choice of $(R_1,R_2)$ is
\[
R_1=2 \ \ \AND \ \ R_2=\max\Big\{2, \Big(\fr{4L_H\sqrt{d}}{\b}\Big)^{1/(m-1)}\Big\}.
\]
These observations show that, in Proposition~\ref{prop1}, the behavior of $H(x,p)$ for $p\in \R^d\stm B_{RL}(0)$, in fact, is irrelevant (recall that $|\hp|=1$).
\end{remark}

\section{Lipschitz regularity on the torus}\label{sec Lipschitz}

In this section we prove that continuous solutions of \eqref{eq5} are Lipschitz continuous. To this end, in addition to the assumptions of the previous sections, we shall require conditions {\bf (NJ1)} and {\bf (NJ2)} on the jump function, and the Lipschitz dependence of the measures $\nu_x$ on $x$ expressed by condition {\bf (KL)}.

\begin{theorem} \label{thm1}Assume {\bf(H0),\,(H1),\,(H2),\,(A),\,(NJ0),\,(NJ1),\,(NJ2),\,(KL)}. Let $\gl\geq 0$.  Let
$u\in \C(\M)$ be a solution of \eqref{eq5}. Then, there exists a constant $L>0$ such that
\beq\label{thm1.1}
|u(x)-u(y)|\leq L|x-y|\ \ \text{ for all }x,y\in \M.
\eeq
Moreover, if
$\osc(u)\leq \rho$ for some positive constant $\rho$, and $H_0:=1+\|H(\cdot,0)\|_\infty$, then
 the constant $L$ can be selected to depend only on $\rho,\,H_0$ and the constants appearing in {\bf(H1),\,(H2),\,(A),}  {\bf(NJ0),\,(NJ1),\,(NJ2),\,(KL)}.
\end{theorem}
\def\hx{\hat x}\def\hy{\hat y}\def\hp{\hat p}

Combining Proposition~\ref{prop1} and Theorem~\ref{thm1} readily yields the following:

\begin{corollary} \label{cor1}Assume that the hypotheses of Theorem~\ref{thm1} hold. Let
$\gl\geq 0$ and let $H_0:=1+\|H(\cdot,0)\|_\infty$. Then, there
exists a constant $L>0$, depending only on $H_0$, on $d$ and on the constants appearing in
{\bf(H1),\,(H2),\,(A),\,(NJ0),\,(NJ1),\,(NJ2),\,(KL)}, such that every solution $u\in\C(\M)$ of \eqref{eq5} satisfies the Lipschitz condition \eqref{thm1.1}.
\end{corollary}

In particular, when $\gl>0$, the unique solution of \eqref{eq5} provided by Theorem~\ref{thm existence} is Lipschitz continuous on $\M$, with a Lipschitz constant which is independent of $\gl$.

\begin{remark}\label{rem3} When the measures $\nu_x$ do not depend on $x$, the main advantage of Theorem~\ref{thm1} with respect to
\cite[Theorem~3.1]{BLT17} lies in the hypothesis {\bf(NJ1)}.
For comparison, we consider the case when $Z=\R^d$,  $W=B$ and $\{\nu_x\,\mid\,x\in \M\}=\{\nu\}$ (i.e., the measures $\nu_x$ do not depend on $x$) in  {\bf(NJ0)}, {\bf(NJ1)} and {\bf(NJ2)}.
In \cite[Theorem~3.1]{BLT17}, condition {\bf (NJ1)} is replaced by
the hypothesis consisting of {\bf(M$'$)} and {\bf(J1)}, where
\begin{enumerate}
\item[{\bf(M$'$)}]${\displaystyle \int_{\R^d} 1\wedge |z|^2\,\nu(dz)<+\infty,}$
\item[{\bf(J1)}]For some constant $C_j>0$,
$|j(x,z)|\leq C_j|z|$ and $|j(x,z)-j(y,z)|\leq C_j|z||x-y|.$
\end{enumerate}
Indeed, it follows from {\bf(J1)} that, for all $x,y\in\R^d$,
\[
\left\{\,\bald
&\int_W|j(x,z)-j(y,z)||j(x,z)|\,\nu(dz)\leq C_j^2|x-y|\int_B|z|^2\,\nu(dz),\\
&\int_W|j(x,z)-j(y,z)|^2\,\nu(dz)\leq C_j^2|x-y|^2\int_B|z|^2\,\nu(dz),
\eald\right.
\]
where the integral $\int_B|z|^2\,\nu(dz)$ is finite by {\bf(M$'$)}. Hence {\bf(NJ1)} holds with $C_1:=C_j^2\int_B|z|^2\,\nu(dz)$.
Moreover, {\bf(NJ2)} is an obvious consequence of condition {\bf(J2)} in \cite[Theorem~3.1]{BLT17}, which is stated as follows.
\begin{enumerate}
\item[{\bf(J2)}]For any $a>0$ and some $C_a>0$,
\[
\int_{\R^d\stm B_a}|j(x,z)-j(y,z)|\nu(dz)\leq C_a|x-y|.
\]
\end{enumerate}
\end{remark}

We begin by stating and proving an auxiliary result, which will be needed in the proof of Theorem~\ref{thm1}. It describes how the sub and supersolution properties, in the form given by Proposition~\ref{prop jets}, are transformed under the exponential change of variables $u=e^v$. To this end, for a bounded function $\psi$ on $\R^d$, $x\in\R^d$ and $p\in\R^d$, we set
\[
\JJ(x,\psi,p):=\int_Z\big(e^{\psi(x+j(x,z))-\psi(x)}-1-\1_W(z)\du{p,j(x,z)}\big)\,\nu_x(dz),
\]
whenever the integral is meaningful. For further use, we state the next proposition in a form that holds both in $\R^d$ and on the torus: accordingly, in its statement and proof, $M$ stands either for $\R^d$ or for $\M$, as in Section~\ref{sec preliminaries}.

\begin{proposition}\label{prop exp change}
Assume {\bf (H0)}, {\bf (A)}, {\bf (NJ0)}, {\bf (K)}. Let $\gl\geq 0$, let $u\in\C(M)$ be a solution of \eqref{eq5} such that $\inf_{M}u>0$, and set $v:=\log u$ and $\ol{H}(x,p):=e^{-v(x)}H(x,e^{v(x)}p)+\gl$ for $(x,p)\in M\tim\R^d$. Then, for every $x\in M$, the following holds:
\begin{itemize}
\item[\em (a)] if $(p,S)\in J^{2,+}v(x)$, then $\JJ(x,v,p)$ is a real number and
\[
\ol{H}(x,p)\leq \JJ(x,v,p)+\tr[A(x)S]+|\gs(x)p|^2;
\]
\item[\em (b)] if $(p,S)\in J^{2,-}v(x)$, then $\JJ(x,v,p)$ is a real number and
\[
\ol{H}(x,p)\geq \JJ(x,v,p)+\tr[A(x)S]+|\gs(x)p|^2.
\]
\end{itemize}
\end{proposition}

\bproof
We only prove {\em (a)}, the proof of {\em (b)} being analogous. Let $x\in M$ and $(p,S)\in J^{2,+}v(x)$. By Lemma~\ref{lemma jets}, there exists $\varphi\in\C^2_{\rm b}(M)$ such that $v-\varphi$ attains its maximum at $x$ and $(D\varphi(x),D^2\varphi(x))=(p,S)$. Up to adding a constant to $\varphi$, we may assume that $\varphi(x)=v(x)$. Then $\psi:=e^{\varphi}\in\C^2_{\rm b}(M)$, $u\leq\psi$ on $M$ and $u(x)=\psi(x)$, so that $u-\psi$ attains its maximum at $x$, with
\[
D\psi(x)=e^{v(x)}p,\qquad D^2\psi(x)=e^{v(x)}(S+p\otimes p).
\]
Since $u$ is a subsolution of \eqref{eq5}, by Definition~\ref{def viscosity} and Theorem~\ref{thm sub equivalent} the quantity $\II(x,u,e^{v(x)}p)$ is a real number and
\[
\gl u(x)-\II(x,u,e^{v(x)}p)+H(x,e^{v(x)}p)-e^{v(x)}\tr\big[A(x)(S+p\otimes p)\big]\leq 0.
\]
By definition, $\II(x,u,e^{v(x)}p)=e^{v(x)}\JJ(x,v,p)$. Moreover, by {\bf (A)}, $\tr[A(x)\,p\otimes p]=\du{A(x)p,p}=|\gs(x)p|^2$. The assertion follows by dividing the above inequality by $e^{v(x)}=u(x)>0$.
\eproof

\bproof[Proof of Theorem~\ref{thm1}] We divide the argument into several steps.\smallskip
 \vspace{-8pt} \subsection*{\quad Step 1}
Fix a constant $\rho>0$ such that $\osc(u)\leq\rho$.
As in the proof of Proposition~\ref{prop1}, we find that $-H_0\leq\gl\min_{\M}u\leq\gl\max_{\M}u\leq H_0$, hence $\gl\|u\|_\infty\leq H_0$.
Setting $w=u-\min_{\M} u+1$, we observe that $\min_{\M} w=1$, $\max_{\M} w=[w]+1$, $\osc(w)=\osc(u)$, that $w$ and $u$ have the same Lipschitz constant, and that
$w$ solves
\[
\gl (w+\min_{\M} u-1)-\II w +H(x,Dw)-\tr A D^2w= 0 \ \ \ \IN \M,
\]
i.e.,
\[  \gl w-\II w+(H(x,Dw)+\gl(\min_{\M} u-1))-\tr A D^2w=0 \ \ \ \IN \M.
\]
If we set $\widetilde H(x,p)=H(x,p)+\gl(\min_{\M} u-1)$, then we have
\[
\gl w-\II w+\widetilde H(x,Dw)-\tr[A D^2w]=0 \ \ \ \IN \M.
\]
It is obvious that $\widetilde H$ satisfies {\bf(H0),\,(H2)}, with the same constant $L_H$.
Observe by {\bf(H1)} that for $\mu\in(0,1)$,
\[\bald
\mu\widetilde H(x,\mu^{-1}p)&=\mu(H(x,\mu^{-1}p)+\gl (\min_{\M} u-1))
\\&\geq H(x,p)+(1-\mu)(\b|p|^m-D_0)+\mu\gl(\min_{\M} u-1)
\\&=\widetilde H(x,p)+(1-\mu)\big(\b|p|^m-D_0-\gl (\min_{\M} u-1)\big)
\\&\geq \widetilde H(x,p)+(1-\mu)(\b|p|^m-D_0-H_0).
\eald
\]
That is, $\widetilde H$ satisfies {\bf(H1)}, with $D_0+H_0$ in place of $D_0$.

\def\JJ{\mathcal{J}}
In view of the above, by replacing $(u,H,D_0)$ with $(w,\widetilde H,D_0+H_0)$ if necessary,
we may assume that
\[
\min_{\M} u=1.
\]
We introduce the function $v$ by
\[
u=e^{v};
\]
then $v$ satisfies
\[
\gl e^{v}-\II e^v +H(x, e^v Dv)-e^v\tr [A (D^2v+Dv\otimes Dv)]=0,
\]
and, furthermore,
\[
\gl -\JJ v+e^{-v}H(x,e^v Dv)-\tr A D^2v-|\gs Dv|^2=0,
\]
where
\[\bald
\JJ v(x)&:=e^{-v}\II e^v
\\&
=\int_{Z}e^{-v(x)}\big(e^{v(x+j(x,z))}-e^{v(x)}-\1_W(z)\du{e^{v(x)}Dv(x),j(x,z)}\big)
\nu_x(dz)
\\&=\int_{Z}\big(e^{v(x+j(x,z))-v(x)}-1 -\1_W(z)\du{Dv(x),j(x,z)}\big)\nu_x(dz).
\eald
\]
If we set $\ol{H}(x,p)=e^{-v(x)}H(x,e^{v(x)}p)+\gl$, then, in the viscosity sense,
\[
\ol{H}(x,Dv)= \JJ v(x)+\tr A D^2v+|\gs Dv|^2 \ \ \ \IN \M,
\]
in the sense made precise by Proposition~\ref{prop exp change}.

Writing $[f]=\osc(f)$ as before,
we remark that, since $\min u=1$,
\beq\label{thm1.2}
[v]=\log \max u-\log \min u=\log([u]+1).
\eeq

\subsection*{\quad Step 2} We want to show that for an appropriate constant $L>0$,
\beq\label{thm1.2+}
v(x)-v(y)\leq L|x-y| \ \ \ \FOR x,y\in\R^d.
\eeq
To prove this, we argue by contradiction. Let $L>0$ be a constant to be fixed at the end of our argument.  We suppose that
\beq\label{thm1.3}
\max_{x,y\in \R^d}(v(x)-v(y)-L|x-y|)>0.
\eeq
In view of the periodicity and continuity of $v$, we can choose $\hx,\hy\in\R^d$ so that
\[
m_L:=\max_{x,y\in\R^d}(v(x)-v(y)-L|x-y|)=v(\hx)-v(\hy)-L|\hx-\hy|.
\]
It follows from \eqr{thm1.3} that\,
$
m_L>0 \,  \AND \, \hx\not=\hy.
$
Also, it follows from the choice of $\hx,\hy$ that
\beq\label{thm1.4}
v(x)-v(y)-(v(\hx)-v(\hy))\leq L|x-y|-L|\hx-\hy| \ \ \ \FOR x,y\in\R^d.
\eeq

As observed in Appendix~\ref{app maximum principle}, see Lemma~\ref{app lemma useful} (with $v$ in place of $w$), if we set $\gb:=\fr{1}{|\hx-\hy|}$, the function
\[
v(x)-v(y)-\fr{L\gb}{2}|x-y|^2
\]
takes a maximum at $(\hx,\hy)$.
We set $\eta(x,y):=\fr{L\gb}2 |x-y|^2$ and $w(x,y):=v(x)-v(y)$ for $(x,y)\in\R^{2d}$.
By the maximum principle, see Proposition~\ref{app prop maximum principle} in Appendix~\ref{app maximum principle}, applied with $(v,L\gb)$ in place of $(w,L)$, there exist
$\{(x_n,y_n)\}_{n\in\N}\subset \R^{2d}$, $\{(X_n,Y_n)\}_{n\in\N}\subset \cS(d)\tim\cS(d)$,
and $\{\phi_n\}_{n\in\N}\subset \C^2(\R^{2d}) $ such that
\begin{align}
\notag
\lim_{n\to\infty}(x_n,y_n)&=(\hx,\hy),
\\
\label{thm1.6}
\max_{\R^{2d}}(w-\phi_n)&=(w-\phi_n)(x_n,y_n) \ \ \FOR n\in\N,
\\\label{thm1.7}
(D_{x}\phi_n(x_n,y_n),X_n)&\in J^{2,+}v(x_n) \ \ \FOR n\in\N,
\\\label{thm1.8}
(D_y\phi_n(x_n,y_n),Y_n)&\in J^{2,+}(-v)(y_n) \ \ \FOR n\in\N,
\\
\label{thm1.9}
\bmat X_n&0 \\ 0 &Y_n\emat&\leq L\gb\bmat I_d&-I_d \\ -I_d&I_d \emat
+\fr 1n I_{2d}  \ \ \FOR n\in\N,
\\\notag
\lim_{n\to \infty}\phi_n &= \eta \ \ \IN \C^2_{\rm loc}(\R^{2d}).
\end{align}

By \eqref{thm1.6}, \eqref{thm1.7}, \eqref{thm1.8}, and the viscosity property of $v$ in the form given by Proposition~\ref{prop exp change},
\beq \label{thm1.11}\left\{\bald
&\ol{H}(x_n,p_n)\leq \JJ(x_n,v,p_n) +\tr [A(x_n)X_n]+|\gs(x_n) p_n|^2,
\\
&
 \ol{H}(y_n,q_n)\geq \JJ(y_n,v, q_n)+\tr[A(y_n)(-Y_n)]+|\gs(y_n)q_n|^2,
\eald\right. \eeq
where
\[\bald
p_n&:=D_{x}\phi_n(x_n,y_n), \qquad q_n=-D_y\phi_n(x_n,y_n).
\eald
\]
By subtracting the two inequalities in \eqref{thm1.11}, we get, for every $n\in\N$,
\beq\label{thm1.11 bis}
\bald
&\ol{H}(x_n,p_n)-\ol{H}(y_n,q_n)\\
&\quad\leq\JJ(x_n,v,p_n)-\JJ(y_n,v,q_n)+\tr[A(x_n)X_n+A(y_n)Y_n]+|\gs(x_n)p_n|^2-|\gs(y_n)q_n|^2.
\eald
\eeq

\subsection*{\quad Step 3} Setting $\hat p:=(\hat x-\hat y)/|\hx-\hy|$, we notice that
\[
\lim_{n\to \infty}(p_n, -q_n)=
\lim_{n\to\infty} D\phi_n(x_n,y_n)
=D\eta(\hat x,\hat y)=L(\hat p, -\hat p).
\]
By the continuity of $v$ and $H$, we infer that
\[\bald
&\lim_{n\to \infty}\ol{H}(x_n,p_n)=\ol{H}(\hat x, L\hat p),
\\
&
\lim_{n\to\infty}\ol{H}(y_n,q_n)=\ol{H}(\hat y, L\hat p).
\eald
\]

We now give a lower bound on
\[
\cH:=\ol{H}(\hx,L\hp)-\ol{H}(\hy,L\hp)=e^{-v(\hx)}H(\hx,e^{v(\hx)}L\hp)-e^{-v(\hy)}H(\hy,e^{v(\hy)}L\hp).
\]
First,  note that since $m_L>0$,
\[
v(\hx)-v(\hy)>0,
\]
and compute by {\bf(H1), (H2)} that
\begin{align*}
\ol{H}(\hx,L\hp)-\gl&=e^{-v(\hx)}H(\hx,e^{v(\hx)}L\hp)
\\&\notag
=e^{-v(\hy)}e^{-(v(\hx)-v(\hy))}H(\hx, e^{v(\hx)-v(\hy)}e^{v(\hy)}L\hp)
\\&\notag
\geq e^{-v(\hy)}\big\{H(\hx,e^{v(\hy)}L\hp)+(1-e^{-(v(\hx)-v(\hy))})
(\b|e^{v(\hy)}L\hp|^m-D_0)\big\}
\\&\notag
\geq e^{-v(\hy)}\big\{
H(\hy,e^{v(\hy)}L\hp)-L_H|\hx-\hy|(|e^{v(\hy)}L\hp|^m+1)
\\&\notag
\quad +(1-e^{-(v(\hx)-v(\hy))})(\b|e^{v(\hy)}L\hp|^m-D_0)\big\}
\\&\notag
= \ol{H}(\hy,L\hp)-\gl
+(1-e^{-(v(\hx)-v(\hy))})(\b e^{v(\hy)(m-1)}L^m-e^{-v(\hy)}D_0)
\\&\notag
\quad-L_H|\hx-\hy|(e^{v(\hy)(m-1)}L^m+e^{-v(\hy)})
\\&\notag
\geq  \ol{H}(\hy,L\hp)-\gl
+(1-e^{-(v(\hx)- v(\hy))})(\b e^{v(\hy)(m-1)}L^m-D_0)
\\&\notag
\quad-L_H|\hx-\hy|(e^{ v(\hy)(m-1)}L^m+1) ,
\end{align*}
{where, in the last inequality, we have used that $v\geq 0$.} Recalling the definition of $\cH$, we have thus obtained
\beq\label{thm1.12}
\cH\geq (1-e^{-(v(\hx)- v(\hy))})\big(\b e^{v(\hy)(m-1)}L^m-D_0\big)-L_H|\hx-\hy|\big(e^{ v(\hy)(m-1)}L^m+1\big).
\eeq
Henceforth, we assume that $L$ is large enough, so that
\beq\label{thm1.13}
\b L^m\geq 2D_0 \ \ \AND \ \ L\geq 1,
\eeq
which implies, together with the normalization $v\geq 0$, that
\[\bald
\b e^{v(\hy)(m-1)}L^m-D_0&\geq \b e^{v(\hy)(m-1)}L^m-\fr{\b}2\, e^{v(\hy)(m-1)}L^m=\fr{\b}2\, e^{v(\hy)(m-1)}L^m,
\\ e^{v(\hy)(m-1)}L^m+1&\leq 2e^{v(\hy)(m-1)}L^m.
\eald
\]
Now, by \eqr{thm1.12}, we have
\beq\label{thm1.14}
\cH\geq \fr{\b}2 (1-e^{-(v(\hx)-v(\hy))})e^{v(\hy)(m-1)}L^m
-2L_He^{v(\hy)(m-1)}L^m|\hx-\hy|.
\eeq
Since
\[
0<m_L=v(\hx)-v(\hy)-L|\hx-\hy|, \quad \text{which implies } \ \ v(\hx)-v(\hy)> L|\hx-\hy|,
\]
we find by the mean value theorem that, for some $\gth\in\big(0,v(\hx)-v(\hy)\big)\subseteq(0,[v])$,
\[
1-e^{-(v(\hx)-v(\hy))}=\Big[1-e^{-x}\Big]_{x=0}^{x=v(\hx)-v(\hy)}=e^{-\gth}(v(\hx)-v(\hy))
\geq e^{-[v]}L|\hx-\hy|.
\]
Combining this with \eqr{thm1.14} yields
\[
\cH\geq e^{v(\hy)(m-1)}\Big( \fr{\b}2\, e^{-[v]} L^{m+1}-2 L_H L^m\Big)|\hx-\hy|.
\]
If we assume that $[u]=\osc{(u)}\leq \rho$, then, according to \eqref{thm1.2},
$[v]\leq\ell(\rho):=\log(\rho+1)$.
Up to choosing a larger $L$ if necessary, we henceforth assume that
\beq\label{thm1.15}
\fr{\b}{4}\,e^{-\ell(\rho)}L\geq 2L_H,
\eeq
which implies, since $[v]\leq\ell(\rho)$, that
\[
\fr{\b}2e^{-[v]}L^{m+1}-2L_HL^m\geq \fr{\b}4 e^{-[v]}L^{m+1}.
\]
Thus, since $e^{v(\hy)(m-1)}\geq 1$, we have
\beq\label{thm1.16}
\cH\geq \fr{\b}4 e^{-[v]}L^{m+1}|\hx-\hy|.
\eeq
A sufficient condition for \eqr{thm1.13} and \eqr{thm1.15} to hold is the following:
\[
L\geq \max\Big\{1, \fr{2D_0}{\b}, \fr{8e^{\ell(\rho)}L_H}{\b}\Big\}.
\]

\subsection*{\quad Step 4} We want to estimate from above the term \ $\JJ(x_n,v,p_n)-\JJ(y_n,v,q_n)$.
For notational simplicity, we set
\[
\bald
&j_{x}=j(x,z),\quad \gD_{x}v=v(x+j_{x})-v(x)
\qquad&\FOR\ x\in\M.
\eald
\]
We first note that, for each $n\in\N$,
\begin{flalign}
|e^{\gD_{x_n}v}-1 -\1_W(z)\langle p_n,j_{x_n}(z)\rangle|
\leq e^{[v]}+1+C_0|p_n|
&\qquad
\ON Z, \label{eq0 Lip bound}
\\
|e^{\gD_{y_n}v}-1-\1_W(z)\langle q_n,j_{y_n}(z)\rangle|
\leq e^{[v]}+1+C_0|q_n|
&\qquad
\ON Z. \label{eq0 Lip bound bis}
\end{flalign}
Furthermore, there exists a constant $C>0$ such that, for every $n\in\N$ large enough,
\begin{flalign}
\label{eq2 Delta x upper bound}
e^{\gD_{x_n}v}-1 -\1_W(z)\langle p_n,j_{x_n}(z)\rangle
\leq
\1_{Z\setminus W}(z) e^{[v]}
+
\1_W(z)C j^2(z)\qquad\ON\ Z,\\
\label{eq2 Delta y upper bound}
-e^{\gD_{y_n}v}+1 +\1_W(z)\langle q_n,j_{y_n}(z)\rangle
\leq
\1_{Z\setminus W}(z)  e^{[v]}
+
\1_W(z) C j^2(z)\qquad\ON\ Z.
\end{flalign}
These inequalities follow from Lemma~\ref{lemma Lip L1 upper bound} below, applied with $\psi_n:=\phi_n(\cdot,y_n)$ and with $\psi_n:=-\phi_n(x_n,\cdot)$ and $y_n$ in place of $x_n$, respectively. Indeed, by \eqref{thm1.6}, $v-\phi_n(\cdot,y_n)$ attains its maximum at $x_n$ and $v+\phi_n(x_n,\cdot)$ attains its minimum at $y_n$, and the functions $\phi_n(\cdot,y_n)$ and $-\phi_n(x_n,\cdot)$ converge in $\C^2_{\rm loc}(\R^d)$ to $\eta(\cdot,\hy)$ and $-\eta(\hx,\cdot)$, respectively. Due to
inequality \eqref{eq2 Delta x upper bound} and the fact that $j^2(\cdot)\in\LL^1(W,\nu_{x_n})$ by {\bf (NJ0)},
we infer that the function
\[
g_n(z):=e^{\gD_{x_n}v}-1 -\1_W(z)\langle p_n,j_{x_n}(z)\rangle
\]
is such that $g_n^+\in \LL^1(Z,\nu_{x_n})$.
In view of {\bf (K$'$)} with $\go_\nu(r)=K_0r$, we infer
\begin{flalign}\label{eq1 Lip bound}
\JJ(x_n,v,p_n)-\JJ(y_n,v,q_n)
&\leq
\int_{Z}  \Big( e^{\gD_{x_n}v}-1 -\1_W(z)\langle p_n,j_{x_n}(z)\rangle\Big) \nu_{y_n}(dz) \nonumber\\
&+
\int_{Z}  \Big( -e^{\gD_{y_n}v}+1 +\1_W(z)\langle q_n,j_{y_n}(z)\rangle
\Big) \nu_{y_n}(dz)\nonumber\\
&+
2K_0 \big(e^{[v]}+1+C_0|p_n|\big) |x_n-y_n|.
\end{flalign}
By \eqref{eq2 Delta x upper bound}, \eqref{eq2 Delta y upper bound} and the fact that $j^2(\cdot)\in\LL^1(W,\nu_{y_n})$ by {\bf (NJ0)}, we derive
\begin{flalign*}
&\int_{Z}  \Big( e^{\gD_{x_n}v}-1 -\1_W(z)\langle p_n,j_{x_n}(z)\rangle\Big) \nu_{y_n}(dz)
+
\int_{Z}  \Big( -e^{\gD_{y_n}v}+1 +\1_W(z)\langle q_n,j_{y_n}(z)\rangle
\Big) \nu_{y_n}(dz)\\
&=
\int_Z \underbrace{\big( e^{\gD_{x_n}v} -e^{\gD_{y_n}v}-
\1_W(z)\du{p_n,j_{x_n}}
-
\1_W(z)\du{-q_n,j_{y_n}}\big)}_{f_n(z)}
\nu_{y_n}(dz).
\end{flalign*}
According to \eqref{eq0 Lip bound}, \eqref{eq0 Lip bound bis}, \eqref{eq2 Delta x upper bound}, \eqref{eq2 Delta y upper bound}
and {\bf (NJ0)}, the functions $(f_n)_n$ are bounded, and bounded from above by
the function $g(z):=2\1_{Z\setminus W}(z) e^{[v]}
+
2C\1_W(z)j^2(z)$ on $Z$, which belongs to $\LL^1(Z,\nu_y)$ for every $y\in\M$ by {\bf (NJ0)}, in particular to $\LL^1(Z,\nu_{\hy})$. Moreover, by the continuity of $v$ and of $x\mapsto j(x,z)$, they satisfy
\[
\lim_n f_n(z)=e^{\gD_{\hx}v}-e^{\gD_{\hy}v}- \1_W(z)
L\du{\hat p,j_{\hx}-j_{\hy}}
\quad\FORALL z\in Z.
\]
By taking the limsup of \eqref{eq1 Lip bound} and by making use of Lemma~\ref{Fatou limsup} with $\mu_n:=\nu_{y_n}$ and $\mu:=\nu_{\hy}$ (note that, by {\bf (KL)}, these measures satisfy condition \mutwo of Appendix~\ref{app real analysis} with $K=K_0$ and $\delta_n=|y_n-\hy|$), we get
\begin{align}\label{eq limsup thm1.21}
&\limsup_n\Big( \JJ(x_n,v,p_n)-\JJ(y_n,v,q_n)\Big)\\
&\qquad\leq
\int_Z \underbrace{\big( e^{\gD_{\hx}v}-e^{\gD_{\hy}v}- \1_W(z)
L\du{\hat p,j_{\hx}-j_{\hy}}  \big)}_{\Psi(z)}
\,\nu_{\hy}(dz)
+
2K_0( e^{[v]}+1+C_0L)|\hx-\hy|.\notag
\end{align}
In order to estimate the integral of $\Psi$, we split it as
\beq\label{eq2 thm1.21}
\int_Z \Psi(z)\,\nu_{\hy}(dz)
=
\int_{Z\stm W}(e^{\gD_{\hx}v}-e^{\gD_{\hy}v})\,\nu_{\hy}(dz)
+
\int_W\Psi(z)\,\nu_{\hy}(dz).
\eeq
The first integral on the right-hand side, which takes into account the large jumps, will be estimated by means of {\bf (NJ2)}. As for the second one, we will linearize the exponential on the set of points $z\in W$ where $\Psi(z)\geq 0$, and then make use of {\bf (NJ1)}. All the estimates rely on some pointwise inequalities, which follow from the maximality of $(\hx,\hy)$ and which we now derive.\smallskip

\noindent{\em Consequences of the maximality of $(\hx,\hy)$.} Since the functions $v(x)-v(y)-L|x-y|$ and $v(x)-v(y)-\fr{L\gb}{2}|x-y|^2$ both take a maximum at $(\hx,\hy)\in\R^{2d}$, where $\gb=1/|\hx-\hy|$,
we have, for $x,y\in \R^d$,
\beq\label{thm1.21}
v(x)-v(y)\leq
\bcases
v(\hx)-v(\hy)+L(|x-y|-|\hx-\hy|),&\\[3pt]
v(\hx)-v(\hy)+\fr{L\gb}{2}(|x-y|^2-|\hx-\hy|^2).
\ecases
\eeq
By choosing $(x,y)$ equal to $(\hx+j_{\hx},\hy+j_{\hy})$, $(\hx+j_{\hx},\hy)$ and $(\hx,\hy+j_{\hy})$ in the first inequality in \eqref{thm1.21}, and $(x,y)=(\hx+j_{\hx},\hy+j_{\hy})$ in the second one, and by recalling that $\hp=\gb(\hx-\hy)$, we get, for every $z\in Z$,
\begin{align}
\label{P1}
&\gD_{\hx}v-\gD_{\hy}v\leq L|j_{\hx}-j_{\hy}|,\\
\label{P2}
&\gD_{\hx}v\leq L|j_{\hx}|,\qquad -\gD_{\hy}v\leq L|j_{\hy}|,\\
\label{P3}
&\gD_{\hx}v-\gD_{\hy}v\leq L\du{\hp,j_{\hx}-j_{\hy}}+\fr{L\gb}{2}|j_{\hx}-j_{\hy}|^2.
\end{align}

\noindent{\em Large jumps.} For every $z\in Z$, by the mean value theorem, there exists $\xi$ between $\gD_{\hy}v$ and $\gD_{\hx}v$, hence with $|\xi|\leq[v]$, such that $e^{\gD_{\hx}v}-e^{\gD_{\hy}v}=e^{\xi}(\gD_{\hx}v-\gD_{\hy}v)$. By \eqref{P1}, we infer that $e^{\gD_{\hx}v}-e^{\gD_{\hy}v}\leq e^{[v]}L|j_{\hx}-j_{\hy}|$, and hence, thanks to {\bf(NJ2)},
\beq\label{thm1.22}
\int_{Z\stm W}(e^{\gD_{\hx}v}-e^{\gD_{\hy}v})\,\nu_{\hy}(dz) \leq e^{[v]}L \int_{Z\stm W}|j_{\hx}-j_{\hy}|\,\nu_{\hy}(dz)\leq e^{[v]}C_2 L|\hx-\hy|.
\eeq

\noindent{\em Small jumps.} Let us set $P:=\{z\in W\mid \Psi(z)\geq 0 \}$, so that
\[
\int_W\Psi(z)\,\nu_{\hy}(dz)
\leq
\int_{P}\Psi(z)\,\nu_{\hy}(dz).
\]
We first show that, on $P$, the increments $\gD_{\hx}v$ and $\gD_{\hy}v$ are controlled by the jumps. More precisely, we claim that, for every $z\in P$,
\beq \label{thm1.18}
|\gD_{\hx}v-\gD_{\hy}v|\leq Q_1L|j_{\hx}-j_{\hy}|,\quad |\gD_{\hx}v|\leq Q_1L(|j_{\hx}|+|j_{\hy}|), \quad\AND\quad
|\gD_{\hy}v|\leq Q_1L(|j_{\hx}|+|j_{\hy}|),
\eeq
with $Q_1:=e^{\ell(\rho)}+1$. Let $z\in P$. In view of \eqref{P1}, in order to prove the first inequality we may assume that $\gD_{\hx}v-\gD_{\hy}v<0$. Since $\Psi(z)\geq 0$, by the mean value theorem we get, for some $\gth\in(-[v],[v])$,
\[
-L|j_{\hx}-j_{\hy}|\leq L\du{\hp,j_{\hx}-j_{\hy}}\leq e^{\gD_{\hx}v}-e^{\gD_{\hy}v}= e^\gth (\gD_{\hx}v-\gD_{\hy}v)\leq e^{-[v]}(\gD_{\hx}v-\gD_{\hy}v),
\]
i.e. $\gD_{\hx}v-\gD_{\hy}v\geq -e^{[v]}L|j_{\hx}-j_{\hy}|$. Together with \eqref{P1}, this gives
\beq\label{thm1.19}
|\gD_{\hx}v-\gD_{\hy}v|\leq e^{[v]}L|j_{\hx}-j_{\hy}|.
\eeq
By combining \eqref{thm1.19} with \eqref{P2}, we get
\[
\bald
&\gD_{\hx}v\geq \gD_{\hy}v-|\gD_{\hx}v-\gD_{\hy}v|
\geq -L|j_{\hy}|-e^{[v]}L(|j_{\hx}|+|j_{\hy}|),\\
&\gD_{\hy}v\leq \gD_{\hx}v+|\gD_{\hx}v-\gD_{\hy}v|\leq L|j_{\hx}|+e^{[v]}L(|j_{\hx}|+|j_{\hy}|),
\eald
\]
which, together with \eqref{P2} again, yields the last two inequalities in \eqref{thm1.18}, since $[v]\leq\ell(\rho)$.

Next, we linearize the exponential on $P$. We claim that, for every $z\in P$,
\beq\label{thm1.20}
e^{\gD_{\hx}v}-e^{\gD_{\hy}v}\leq \gD_{\hx}v-\gD_{\hy}v+Q_2L^2|j_{\hx}-j_{\hy}|(|j_{\hx}|+|j_{\hy}|),
\eeq
with
\[
Q_2:=Q_1^2 \Big(e^{\ell(\rho)}+\fr 12 \big(1+\ell(\rho)e^{\ell(\rho)}\big)e^{2\ell(\rho)}\Big).
\]
Let $z\in P$. Since $\gD_{\hx}v$ and $\gD_{\hy}v$ are differences of values of $v$, we have $|\gD_{\hx}v|\leq [v]$ and $|\gD_{\hy}v|\leq [v]$, hence $|\gD_{\hx}v-\gD_{\hy}v|\leq 2[v]$. By Taylor's formula with Lagrange remainder, applied to the exponential function at $0$, we have
\[
e^{\gD_{\hx}v-\gD_{\hy}v}-1\leq \gD_{\hx}v-\gD_{\hy}v+\fr 12 e^{2[v]}(\gD_{\hx}v-\gD_{\hy}v)^2,
\]
while, by the mean value theorem, $e^{\gD_{\hy}v}=1+e^{\tau}\gD_{\hy}v$ for some $\tau\in[-|\gD_{\hy}v|,|\gD_{\hy}v|]\subseteq[-[v],[v]]$. Hence
\[\bald
e^{\gD_{\hx}v}-e^{\gD_{\hy}v}&=e^{\gD_{\hy}v}(e^{\gD_{\hx}v-\gD_{\hy}v}-1)
\\&\leq e^{\gD_{\hy}v}\left(\gD_{\hx}v-\gD_{\hy}v+\fr 12 e^{2[v]}(\gD_{\hx}v-\gD_{\hy}v)^2\right)
\\&=(1+e^\tau \gD_{\hy}v )\left(\gD_{\hx}v-\gD_{\hy}v+\fr 12 e^{2[v]}(\gD_{\hx}v-\gD_{\hy}v)^2\right)
\\&\leq \gD_{\hx}v-\gD_{\hy}v +|\gD_{\hx}v-\gD_{\hy}v|e^{[v]}|\gD_{\hy}v|+\fr 12 (1+e^{[v]} |\gD_{\hy}v|)e^{2[v]}(\gD_{\hx}v-\gD_{\hy}v)^2.
\eald
\]
By \eqref{thm1.18}, we conclude that
\[\bald
e^{\gD_{\hx}v}-e^{\gD_{\hy}v}
&\leq \gD_{\hx}v-\gD_{\hy}v +(Q_1L)^2e^{[v]}|j_{\hx}-j_{\hy}|(|j_{\hx}|+|j_{\hy}|)+\fr 12 (1+e^{[v]} [v])e^{2[v]}(Q_1L)^2|j_{\hx}-j_{\hy}|^2
\\&\leq \gD_{\hx}v-\gD_{\hy}v +(Q_1L)^2\Big(e^{[v]}+\fr 12 (1+e^{[v]} [v])e^{2[v]}\Big)
|j_{\hx}-j_{\hy}|(|j_{\hx}|+|j_{\hy}|),
\eald
\]
and \eqref{thm1.20} follows since $[v]\leq\ell(\rho)$.

We can now estimate the integral of $\Psi$ over $W$. By \eqref{thm1.20} and \eqref{P3}, for every $z\in P$ we have
\[
\bald
\Psi(z)&\leq \gD_{\hx}v-\gD_{\hy}v -L\du{\hp,j_{\hx}-j_{\hy}} +Q_2 L^2|j_{\hx}-j_{\hy}|(|j_{\hx}|+|j_{\hy}|)\\
&\leq \fr{L\gb}{2}|j_{\hx}-j_{\hy}|^2+Q_2 L^2|j_{\hx}-j_{\hy}|(|j_{\hx}|+|j_{\hy}|).
\eald
\]
By integrating this inequality over $P$ and by making use of {\bf (NJ1)}, we get
\beq\label{thm1.22+}\bald
\int_W\Psi(z)\,\nu_{\hy}(dz)&\leq \fr{L \gb}{2}\,C_1|\hx-\hy|^2+2C_1Q_2 L^2|\hx-\hy|
=C_1\left(\fr 12 L+2Q_2 L^2\right)|\hx-\hy|.
\eald\eeq

\noindent{\em Conclusion.} We use inequalities \eqref{thm1.22} and \eqref{thm1.22+} in \eqref{eq2 thm1.21}. Hence \eqref{eq limsup thm1.21} becomes
\begin{align*}
\limsup_n\Big( \JJ(x_n,v,p_n) &-\JJ(y_n,v,q_n)\Big)\\
&\leq
\left\{
2K_0(
e^{[v]}+1+C_0L
)
+ C_2Le^{[v]}+C_1\Big(\fr 12 L+2Q_2L^2\Big)\right\}|\hx-\hy|.
\end{align*}
Finally, we set
\[Q_3=2K_0\big(e^{\ell(\rho)}+1\big),
\qquad
Q_4=2K_0C_0+C_2 e^{\ell(\rho)}+\frac{C_1}{2}
\ \ \AND \ \ Q_5= 2C_1Q_2,
\]
and conclude that
\beq \label{thm1.23}
\limsup_n\Big( \JJ(x_n,v,p_n) -\JJ(y_n,v,q_n)\Big)
\leq
(Q_3+Q_4L+Q_5L^2)|\hx-\hy|.
\eeq

\subsection*{\quad Step 5} We give an estimate on
\[
\cH_1:=|\gs(\hat x)L\hat p|^2-|\gs(\hat y)L\hat p|^2.
\]
Notice that
\[
\cH_1=\lim_{n\to\infty}(|\gs(x_n)p_n|^2-|\gs(y_n)q_n|^2).
\]
Moreover, it is easily seen by {\bf(A)} that
\beq \label{thm1.24}
\cH_1=L^2\du{(\gs(\hat x)-\gs(\hat y))\hat p, (\gs(\hat x)
+\gs(\hat y))\hat p}
\leq2L^2 C_\gs^2 |\hat x-\hat y|.
\eeq

\subsection*{\quad Step 6} Set
\[
M_n:=\tr[A(x_n)X_n]-\tr[A(y_n)(-Y_n)]
=\tr[A(x_n)X_n+A(y_n)Y_n].
\]
By \eqref{thm1.9}, we can apply Lemma~\ref{lemma trace estimate} with $L\gb$ in place of $L$, and we get
\[
M_n\leq d'L\gb C_\gs^2|x_n-y_n|^2+\fr{2d'C_\gs^2}{n},
\]
which yields, since $\gb=1/|\hx-\hy|$,
\beq\label{thm1.25}
\limsup_{n\to \infty}M_n\leq d'LC_\gs^2|\hat x-\hat y|.
\eeq

\subsection*{Final Step} According to \eqref{thm1.15} and \eqref{thm1.16}, we know that
\[
L\geq \max\Big\{1,\fr{2D_0}{\b},\fr{8e^{\ell(\rho)}L_H}{\b}\Big\} \implies
\cH\geq \fr{c_0}{4}e^{-[v]}L^{m+1}|\hx-\hy|.
\]
By letting $n\to\infty$ in \eqref{thm1.11 bis} and by taking into account Steps 3, 5 and 6, we find that
\[
\cH
\leq
\limsup_n\Big( \JJ(x_n,v,p_n) -\JJ(y_n,v,q_n)\Big)
+
\limsup_{n\to \infty}M_n +\cH_1.
\]
Furthermore, combining this with \eqref{thm1.23}, \eqref{thm1.25}, and \eqref{thm1.24}
yields
\[\bald
\cH&\leq (Q_3+Q_4L+Q_5L^2)|\hx-\hy|
+d'L C_\gs^2 |\hx-\hy|+2L^2 C_\gs^2|\hx-\hy|
\\&=\Big(Q_3+(Q_4+d' C^2_\gs) L+(Q_5+2C_\gs^2) L^2\Big)|\hx-\hy|.
\eald
\]
Since $m>1$, there exists a constant $L_0>0$, depending only on $Q_3$,
$Q_4$, $Q_5$, $d'$, $C_\gs$, $c_0$, $m$ and $\ell(\rho)$ such that
\beq\label{thm1.26}
\fr{\b}{4}e^{-\ell(\rho)}L^{m+1}>Q_3+(Q_4+d' C^2_\gs)L+(Q_5+2C_\gs^2)L^2 \ \ \FOR L\geq L_0.
\eeq
Choosing
\beq\label{thm1.27}
L\geq L_1:=\max\Big\{L_0,1,\fr{2D_0}{\b},\fr{8e^{\ell(\rho)} L_H}{\b}\Big\},
\eeq
we obtain
\[
\fr{\b}{4}e^{-\ell(\rho)}L^{m+1}|\hx-\hy|\leq\cH\leq
(Q_3+(Q_4+d' C_\gs^2)L+(Q_5+2C_\gs^2)L^2)|\hx-\hy|,
\]
which contradicts \eqref{thm1.26} since $\hx\not=\hy$. We thus deduce that \eqref{thm1.2+} holds with $L:=L_1$. By exchanging the roles of $x$ and $y$, we infer that $v$ is Lipschitz continuous in $\R^d$, with Lipschitz constant $L_1$.

We now recall that $u=e^v$, and that $0\leq v\leq[v]$ in $\R^d$, with $[v]=\log([u]+1)$ by \eqref{thm1.2}. By the mean value theorem, for any $x,y\in\R^d$ we get
\[
|u(x)-u(y)|\leq e^{[v]}\,|v(x)-v(y)|\leq([u]+1)L_1|x-y|\leq(\rho+1)L_1|x-y|.
\]
The proof is complete.
\eproof

The next lemma addresses the inequalities \eqref{eq2 Delta x upper bound} and \eqref{eq2 Delta y upper bound} stated in Step 4 above, whose proof was postponed. For further use, we state it in $\R^d$, i.e., with $M=\R^d$, and in a form that does not refer to the proof of Theorem~\ref{thm1}.

\begin{lemma}\label{lemma Lip L1 upper bound}
Assume {\bf (NJ0)} with $M=\R^d$. Let $v\in\Bd(\R^d)$, $\hx\in\R^d$, $\psi\in\C^2(\R^d)$, and let $(x_n)_n\subset\R^d$ and $(\psi_n)_n\subset\C^2(\R^d)$ be such that
\[
\lim_{n\to\infty}x_n=\hx\qquad\AND\qquad\lim_{n\to\infty}\psi_n=\psi\ \ \IN\C^2_{\rm loc}(\R^d).
\]
Set $p_n:=D\psi_n(x_n)$ and, for $x\in\R^d$ and $z\in Z$, $j_x:=j(x,z)$ and $\gD_xv:=v(x+j_x)-v(x)$. Then there exists a constant $C>0$ such that the following holds:
\begin{itemize}
\item[\em (a)] if $v-\psi_n$ attains its maximum over $\R^d$ at $x_n$ for every $n\in\N$, then, for every $n\in\N$ large enough,
\[
e^{\gD_{x_n}v}-1 -\1_W(z)\langle p_n,j_{x_n}\rangle
\leq
\1_{Z\setminus W}(z) e^{[v]}
+
\1_W(z) C j^2(z)\qquad\ON\ Z;
\]
\item[\em (b)] if $v-\psi_n$ attains its minimum over $\R^d$ at $x_n$ for every $n\in\N$, then, for every $n\in\N$ large enough,
\[
-e^{\gD_{x_n}v}+1 +\1_W(z)\langle p_n,j_{x_n}\rangle
\leq
\1_{Z\setminus W}(z)  e^{[v]}
+
\1_W(z) C j^2(z)\qquad\ON\ Z.
\]
\end{itemize}
\end{lemma}

\bproof
Let us first choose the constant $C$. Set $R:=\sup_n|x_n-\hx|+C_0$ and $K:=\ol{B}_R(\hx)$. By {\bf (NJ0)}, we have $|j_{x_n}|\leq j(z)\leq C_0$ for $z\in W$, hence $x_n+\tau j_{x_n}\in K$ for all $n\in\N$, $\tau\in[0,1]$ and $z\in W$. Since $\psi_n\to\psi$ in $\C^2_{\rm loc}(\R^d)$, there is $n_0\in\N$ such that
\[
\sup_K|D\psi_n|\leq C'\qquad\AND\qquad\sup_K|D^2\psi_n|\leq C'\qquad\FORALL n\geq n_0,
\]
where $C':=\sup_K|D\psi|+\sup_K|D^2\psi|+1$. We set $C:=\frac12 e^{C_0C'}(C'+C'^2)$.

On $Z\setminus W$, both inequalities follow from the fact that $|\gD_{x_n}v|\leq[v]$, which gives $e^{\gD_{x_n}v}-1\leq e^{[v]}$ and $-e^{\gD_{x_n}v}+1\leq 1\leq e^{[v]}$.

Let us then pick $z\in W$ and $n\geq n_0$. By applying Taylor's theorem to the function
\[
f(t):=e^{\psi_n(x_n+tj_{x_n})-\psi_n(x_n)}-1,
\]
we get that there exists $\tau_n\in (0,1)$ such that
\begin{flalign*}
&e^{\psi_n(x_n+j_{x_n})-\psi_n(x_n)}-1
=
f(1)-f(0)
=
f'(0)+\frac{f''(\tau_n )}{2}&&\\
&=
\langle p_n,j_{x_n}\rangle
+
\frac{f(\tau_n )+1}{2}
\Big(
\langle
D^2\psi_n(\xi_n)j_{x_n},j_{x_n}
\rangle
+
\left|
\langle
D\psi_n(\xi_n),j_{x_n}
\rangle
\right|^2
\Big),&&
\end{flalign*}
where $\xi_n:=x_n+\tau_n j_{x_n}\in K$. By the mean value theorem, $|\psi_n(\xi_n)-\psi_n(x_n)|\leq C'|j_{x_n}|\leq C_0C'$, hence $0<f(\tau_n)+1\leq e^{C_0C'}$. We infer that
\beq\label{eq Taylor exp}
\Big|e^{\psi_n(x_n+j_{x_n})-\psi_n(x_n)}-1-\langle p_n,j_{x_n}\rangle\Big|
\leq
\frac12 e^{C_0C'}(C'+C'^2)|j_{x_n}|^2\leq Cj^2(z).
\eeq
If $v-\psi_n$ attains its maximum at $x_n$, then $\gD_{x_n}v\leq\psi_n(x_n+j_{x_n})-\psi_n(x_n)$, and assertion {\em (a)} follows from \eqref{eq Taylor exp}. If $v-\psi_n$ attains its minimum at $x_n$, then $\gD_{x_n}v\geq\psi_n(x_n+j_{x_n})-\psi_n(x_n)$, and assertion {\em (b)} follows from \eqref{eq Taylor exp} as well.
\eproof

\begin{remark}\label{rem6} We expect that the results of this paper can be extended, without substantial changes in the proofs, to equations of the form
\[
\gl u+H(x,Du)+F(x,u(\cdot),Du(x),D^2u(x))=0 \ \ \IN \M,
\]
where
\[
F(x,u(\cdot),Du(x),D^2u(x))=\inf_{\ga\in\A}\sup_{\gb\in\mathcal{B}}\big(-\II_{\ga,\gb}u(x)-\tr[A_{\ga,\gb}(x)D^2u(x)]\big),
\]
$\A$ and $\mathcal{B}$ are index sets and, for every $(\ga,\gb)\in\A\tim\mathcal{B}$, $A_{\ga,\gb}=\gs_{\ga,\gb}^{\rm T}\gs_{\ga,\gb}$ and
\[
\II_{\ga,\gb} u(x)= \int_{Z_{\ga,\gb}} \big(u(x+j_{\ga,\gb}(x,z))-u(x)-\1_{W_{\ga,\gb}}(z)\du{Du(x),j_{\ga,\gb}(x,z)}\big)\,\nu^{\ga,\gb}_x(dz),
\]
with $(Z_{\ga,\gb},\F_{\ga,\gb})$, $W_{\ga,\gb}$, $j_{\ga,\gb}$ and $\{\nu^{\ga,\gb}_x\mid x\in\M\}$ as in Section~\ref{sec assumptions}. This should be the case provided conditions {\bf (A)}, {\bf (NJ0)}, {\bf (NJ1)}, {\bf (NJ2)} and {\bf (KL)} are satisfied by $\gs_{\ga,\gb}$, $j_{\ga,\gb}$ and $\{\nu^{\ga,\gb}_x\mid x\in\M\}$ with constants independent of $(\ga,\gb)$. An example is provided by the truncated fractional Laplacians introduced in \cite{BGT22}. Given $s\in(0,1)$, $k\in\N$ with $1\leq k\leq d$, and $\xi\in\R^d$ with $|\xi|=1$, set
\[
\II_\xi u(x):=\int_{\R}\big(u(x+z\xi)-u(x)-\1_{(-1,1)}(z)\du{Du(x),\xi}z\big)\fr{dz}{|z|^{1+2s}}
\quad\text{and}\quad
\II_k^- u(x):=\inf\ \sum_{i=1}^k\II_{\xi_i} u(x),
\]
where the infimum is taken over all collections of orthonormal vectors $\xi_1,\ldots,\xi_k$. Then $-\II_k^-$ is of the above form, with $A_{\ga,\gb}=0$, the index $\gb$ ranging over such collections and a trivial index set $\A$. For every such collection, the operator $\sum_{i=1}^k\II_{\xi_i}$ satisfies {\bf (NJ0)}, {\bf (NJ1)}, {\bf (NJ2)} and {\bf (KL)} with constants depending only on $s$ and $k$, by choosing $Z=\{1,\ldots,k\}\tim\R$, $W=\{1,\ldots,k\}\tim(-1,1)$, $j(x,(i,z))=z\xi_i$ and $\nu_x(\{i\}\tim dz)=|z|^{-1-2s}dz$ for every $x\in\M$. We do not pursue this issue here.
\end{remark}

\section{Extensions to the whole space}\label{sec whole space}

In this section we take $M:=\R^d$ in \eqref{eq5} and in the conditions of Section~\ref{sec assumptions}, and we show that the comparison principle, the existence result and the Lipschitz estimate established in Sections~\ref{sec existence} and \ref{sec Lipschitz} extend to bounded solutions of \eqref{eq5} in $\R^d$. The proofs follow the lines of those of Proposition~\ref{prop2} and Theorem~\ref{thm1}, the lack of compactness of $\R^d$ being compensated for by a localization procedure in the spirit of \cite{BLT17}. Two differences with respect to the periodic case should be pointed out. First, the localization requires the mass that the measures $\nu_x$ assign to large jumps to be small, uniformly with respect to $x$, see condition {\bf (NJ4)} below. Second, the proof of the Lipschitz estimate needs a positive lower bound, independent of the localization, on the distance between the points where the relevant maximum is attained. As in \cite{BLT17}, this bound is derived from the uniform continuity of the solution, which is therefore assumed in Theorem~\ref{thm Lip whole}; when $\gl>0$, it is a consequence of the comparison principle, see Corollary~\ref{cor whole}. We also remark that the oscillation bound of Proposition~\ref{prop1} relies on the compactness of the torus and is not available here. Accordingly, the Lipschitz constants obtained in this section depend on the oscillation of the solution.

Throughout this section, in addition to the conditions listed in Section~\ref{sec assumptions}, we shall make use of the following one:
\begin{enumerate}
\item[{\bf(NJ4)}] \quad $\displaystyle \lim_{R\to+\infty}\ \sup_{x\in\R^d}\ \nu_x\big(\{z\in Z\stm W\,\mid\, |j(x,z)|>R\,\}\big)=0.$
\end{enumerate}

\begin{remark}\label{rem NJ4}
Condition {\bf (NJ4)} is satisfied whenever the measures $\nu_x$ do not depend on $x$ and the function $j(z)=\sup_{x\in\R^d}|j(x,z)|$, which is measurable by the continuity of $j(\cdot,z)$, is finite for every $z\in Z\stm W$. Indeed, in this case the sets $\{z\in Z\stm W\mid j(z)>R\}$ have finite measure, in view of {\bf (NJ0)}, and decrease to the empty set as $R\to+\infty$. This is the case, for instance, for the operator considered in Example~\ref{ex1}. Under conditions {\bf (NJ2)} and {\bf (K)}, condition {\bf (NJ4)} is also satisfied when $j(\cdot,z)$ and $x\mapsto\nu_x$ are $\Z^d$-periodic. Indeed, set $g_R(x):=\nu_x(\{z\in Z\stm W\mid |j(x,z)|>R\})$. For every fixed $y\in\R^d$ we have $g_R(y)\to 0$ as $R\to+\infty$, since $\nu_y(Z\stm W)<+\infty$. Furthermore, by arguing as in the proof of Lemma~\ref{lemma localization} below and by applying {\bf (K)} with $f$ equal to the indicator function of a suitable subset of $Z\stm W$, we get $g_R(x)\leq g_{R/2}(y)+\go_\nu(|x-y|)+(2C_2/R)|x-y| $ for all $x,y\in\R^d$, and the assertion follows by the periodicity of $g_R$ and the compactness of $[0,1]^d$.
\end{remark}

We proceed to introduce the localization functions. We fix, once and for all, a function $\gz\in\C^2(\R^d)$ such that $0\leq\gz\leq 1$ on $\R^d$, $\gz=0$ on $B_1$ and $\gz=1$ on $\R^d\stm B_2$. Given $N>0$ and $\ep\in(0,1)$, we set
\beq\label{w.psi}
\psi_\ep(x):=N\gz(\ep x)\qquad\FOR x\in\R^d.
\eeq
Then $\psi_\ep\in\C^2_{\rm b}(\R^d)$, $0\leq\psi_\ep\leq N$ on $\R^d$, $\psi_\ep=0$ on $B_{1/\ep}$, $\psi_\ep=N$ on $\R^d\stm B_{2/\ep}$, and
\beq\label{w.kappa}
\gk_\ep:=\|D\psi_\ep\|_\infty+\|D^2\psi_\ep\|_\infty\leq N\big(\|D\gz\|_\infty+\|D^2\gz\|_\infty\big)\,\ep.
\eeq

\begin{lemma}\label{lemma localization}
Assume {\bf (NJ0)}, {\bf (NJ2)}, {\bf (K)}, {\bf (NJ4)} with $M=\R^d$, and let $N>0$. Then the following holds:
\begin{itemize}
\item[\em (i)] \quad $\displaystyle\lim_{\ep\to 0^+}\|\II\psi_\ep\|_\infty=0$;\smallskip
\item[\em (ii)] \quad for every $r>0$,\quad
$\displaystyle
\lim_{\ep\to 0^+}\ \sup_{|x-y|\leq r}\ \int_{Z\stm W}\big|\psi_\ep(x+j(x,z))-\psi_\ep(x)\big|\,\nu_y(dz)=0.
$
\end{itemize}
\end{lemma}

\bproof
For $R>0$, let us set $\varpi(R):=\sup_{x\in\R^d}\nu_x(\{z\in Z\stm W\mid |j(x,z)|>R\})$, so that $\varpi(R)\to 0$ as $R\to+\infty$ by {\bf (NJ4)}. Let $r>0$, $R>0$ and $x,y\in\R^d$ with $|x-y|\leq r$. Since $0\leq\psi_\ep\leq N$ and $\psi_\ep$ is $\gk_\ep$-Lipschitz, the quantity $|\psi_\ep(x+j(x,z))-\psi_\ep(x)|$ is not greater than $\gk_\ep R$ if $|j(x,z)|\leq R$, and than $N$ otherwise. Furthermore,
\[\thickmuskip=4mu
\{z\in Z\stm W\mid |j(x,z)|>R\}\subseteq\{z\in Z\stm W\mid |j(y,z)|>R/2\}\cup\{z\in Z\stm W\mid |j(x,z)-j(y,z)|>R/2\},
\]
and, by {\bf (NJ2)}, the $\nu_y$-measure of the last set is not greater than
\[
\fr 2R\int_{Z\stm W}|j(x,z)-j(y,z)|\,\nu_y(dz)\leq \fr{2C_2r}{R}.
\]
By {\bf (NJ0)}, we infer
\[
\int_{Z\stm W}\big|\psi_\ep(x+j(x,z))-\psi_\ep(x)\big|\,\nu_y(dz)\leq C_0\gk_\ep R+N\Big(\varpi(R/2)+\fr{2C_2r}{R}\Big).
\]
Assertion {\em (ii)} follows by sending first $\ep\to 0^+$ and then $R\to+\infty$, in view of \eqref{w.kappa}. As for {\em (i)}, by Taylor's theorem and {\bf (NJ0)} we have, for every $x\in\R^d$,
\[
|\II\psi_\ep(x)|\leq \fr12\,C_0\gk_\ep+\int_{Z\stm W}\big|\psi_\ep(x+j(x,z))-\psi_\ep(x)\big|\,\nu_x(dz),
\]
and the assertion follows from {\em (ii)}.
\eproof

\subsection{Comparison principle}
The comparison principle takes the following form.

\begin{theorem}\label{thm comparison whole}
Assume {\bf(H0)}, {\bf (H1)}, {\bf (H2)}, {\bf (A)}, {\bf (NJ0)}, {\bf (NJ2)}, {\bf (NJ3)}, {\bf (K)}, {\bf (NJ4)} with $M=\R^d$, and let $\gl>0$. Let $v\in\Bd(\R^d)\cap\USC(\R^d)$ and $w\in\Bd(\R^d)\cap\LSC(\R^d)$ be a sub and a supersolution of \eqref{eq5} in $\R^d$, respectively. Then
\beq\label{w.claim}
\lim_{k\to+\infty}\ \sup_{x,y\in\R^d}\Big(v(x)-w(y)-\fr k2|x-y|^2\Big)\leq 0.
\eeq
In particular, $v\leq w$ in $\R^d$.
\end{theorem}

Note that the limit in \eqref{w.claim} exists, since the supremum appearing therein is nonincreasing with respect to $k$. Before proving the theorem, we record two consequences.

\begin{corollary}\label{cor whole}
Assume that the hypotheses of Theorem~\ref{thm comparison whole} hold, and let $H_0:=1+\|H(\cdot,0)\|_\infty$.
\begin{itemize}
\item[\em (i)] If $v\in\Bd(\R^d)\cap\USC(\R^d)$ is a subsolution and $w\in\Bd(\R^d)\cap\LSC(\R^d)$ is a supersolution of \eqref{eq5} in $\R^d$, then $\gl v\leq H_0$ and $\gl w\geq -H_0$ in $\R^d$.
\item[\em (ii)] Every bounded solution of \eqref{eq5} in $\R^d$ is uniformly continuous.
\end{itemize}
\end{corollary}

\bproof
{\em (i)} The constant functions $-H_0/\gl$ and $H_0/\gl$ are, respectively, a sub and a supersolution of \eqref{eq5} in $\R^d$, see Remark~\ref{rem classical}, and the assertion follows from Theorem~\ref{thm comparison whole}.\smallskip

{\em (ii)} Let $u\in\Bd(\R^d)$ be a solution of \eqref{eq5} and denote by $m_k$ the supremum in \eqref{w.claim} with $v:=u^*$ and $w:=u_*$. Then $m_k\geq 0$, hence $m_k\to 0$ as $k\to+\infty$ by Theorem~\ref{thm comparison whole}. Since $u^*\leq u_*$, the function $u$ is continuous and
\[
|u(x)-u(y)|\leq m_k+\fr k2|x-y|^2\qquad\FORALL x,y\in\R^d,\ k>0,
\]
which yields the uniform continuity of $u$.
\eproof

\bproof[Proof of Theorem~\ref{thm comparison whole}]
For $k>0$, let us denote by $m_k$ the supremum appearing in \eqref{w.claim}. We argue by contradiction and we assume that there exists $\tau>0$ such that $m_k\geq 3\tau$ for all $k>0$. We choose $\gth>1$ such that
\beq\label{w.theta}
(\gth-1)\|w\|_\infty\leq \tau\qquad\AND\qquad (\gth-1)(D_0+2)<\gl\tau,
\eeq
where $D_0$ is the constant from {\bf (H1)}, and we set $w_\gth:=\gth w$. As in the proof of Proposition~\ref{prop2}, $w_\gth$ is a supersolution of
\[
\gl w_\gth-\II w_\gth+\gth H(x,\gth^{-1}Dw_\gth)-\tr[AD^2w_\gth]=0\ \ \IN \R^d.
\]
For $k>0$, we set
\[
M_k:=\sup_{x,y\in\R^d}\Big(v(x)-w_\gth(y)-\fr k2|x-y|^2\Big).
\]
Then $M_k\geq m_k-(\gth-1)\|w\|_\infty\geq 2\tau$ and $k\mapsto M_k$ is nonincreasing, hence
\beq\label{w.monotone}
\lim_{k\to+\infty}\big(M_{k/2}-M_k\big)=0.
\eeq

Let us set $N:=\|v\|_\infty+\|w_\gth\|_\infty+1$ and, for $\ep\in(0,1)$, let $\psi_\ep$ be the function defined in \eqref{w.psi}. For $k\in\N$, we set
\[
\Phi_{k,\ep}(x,y):=v(x)-w_\gth(y)-\fr k2|x-y|^2-\psi_\ep(x)\qquad\FOR (x,y)\in\R^{2d}.
\]
Note that $\Phi_{k,\ep}(x,y)\leq -1$ if $|x|\geq 2/\ep$, that $\Phi_{k,\ep}(x,y)<0$ if $k|x-y|^2\geq 2N$, and that $\sup_{\R^{2d}}\Phi_{k,\ep}\to M_k$ as $\ep\to 0^+$, since $\psi_\ep=0$ on $B_{1/\ep}$. Let $\go_k$ be a modulus of continuity of $H$ on $\R^d\tim B_{R_k}$, with $R_k:=\sqrt{2Nk}+2$, which exists by {\bf (H0)}. In view of \eqref{w.kappa} and of Lemma~\ref{lemma localization}-(i), we can choose $\ep_k\in(0,1)$ such that
\beq\label{w.choice}
\sup_{\R^{2d}}\Phi_{k,\ep_k}\geq M_k-\fr1k,\qquad \gk_{\ep_k}\leq \fr1k,\qquad \go_k(\gk_{\ep_k})\leq \fr1k,\qquad \|\II\psi_{\ep_k}\|_\infty\leq \fr1k.
\eeq
For every $k\geq 1/\tau$, we have $\sup_{\R^{2d}}\Phi_{k,\ep_k}\geq \tau>0$ and, by the upper semicontinuity of $\Phi_{k,\ep_k}$ and the above remarks, this supremum is attained at some point $(x_k,y_k)\in\R^{2d}$ satisfying $k|x_k-y_k|^2<2N$. Let us set $r_k:=x_k-y_k$. We have
\beq\label{w.rk}
|kr_k|\leq \sqrt{2Nk},\qquad \lim_{k\to+\infty}r_k=0,\qquad \lim_{k\to+\infty}k|r_k|^2=0.
\eeq
The last assertion follows from \eqref{w.monotone}: indeed, since $\psi_{\ep_k}\geq 0$, by the first inequality in \eqref{w.choice} we get
\[
M_{k/2}\geq v(x_k)-w_\gth(y_k)-\fr k4|r_k|^2\geq \Phi_{k,\ep_k}(x_k,y_k)+\fr k4|r_k|^2\geq M_k-\fr1k+\fr k4|r_k|^2.
\]
Furthermore, by \eqref{w.theta} and the fact that $M_k\geq 2\tau$,
\beq\label{w.lambda}
\gl\big(v(x_k)-w_\gth(y_k)\big)\geq \gl\,\Phi_{k,\ep_k}(x_k,y_k)\geq \gl\Big(2\tau-\fr1k\Big)\geq \gl\tau>(\gth-1)(D_0+2).
\eeq

Let us now fix $k\geq 1/\tau$. To ease notation, we write $\psi$ in place of $\psi_{\ep_k}$ and we set $\tilde v:=v-\psi\in\Bd(\R^d)\cap\USC(\R^d)$. The function $\tilde v(x)-w_\gth(y)-\fr k2|x-y|^2$ has a positive maximum at $(x_k,y_k)$. Let us set $u(x,y):=\tilde v(x)-w_\gth(y)$ for $(x,y)\in\R^{2d}$. By applying Proposition~\ref{app prop maximum principle} with $(\tilde v,w_\gth,k)$ in place of $(v,w,L)$, we find $\{(\xi_n,\eta_n)\}_{n\in\N}\subset \R^{2d}$,
$\{(X_n,Y_n)\}_{n\in\N}\subset \cS(d)\tim\cS(d)$ and $\{\phi_n\}_{n\in\N}\subset \C^2(\R^{2d})$ satisfying the properties listed in its statement, with $(\xi_n,\eta_n)$ in place of $(x_n,y_n)$. Let us set $p_n:=D_x\phi_n(\xi_n,\eta_n)$ and $q_n:=-D_y\phi_n(\xi_n,\eta_n)$, so that $(p_n,q_n)\to(kr_k,kr_k)$ as $n\to\infty$. Since $\psi$ is of class $C^2$, we have
\[
\big(p_n+D\psi(\xi_n),X_n+D^2\psi(\xi_n)\big)\in J^{2,+}v(\xi_n),\qquad (q_n,-Y_n)\in J^{2,-}w_\gth(\eta_n).
\]
By Proposition~\ref{prop jets}, we infer
\[
\left\{\,\bald
&\gl v(\xi_n)+H(\xi_n,p_n+D\psi(\xi_n))\leq \II(\xi_n,v,p_n+D\psi(\xi_n))+\tr\big[A(\xi_n)\big(X_n+D^2\psi(\xi_n)\big)\big],
\\&
\gl w_\gth(\eta_n)+\gth H(\eta_n, \gth^{-1} q_n)\geq \II(\eta_n, w_\gth,q_n)+\tr[A(\eta_n)(-Y_n)],
\eald
\right.
\]
where all the nonlocal terms are real numbers. Since $\II\psi(\xi_n)=\II(\xi_n,\psi,D\psi(\xi_n))$ is a real number as well, we have
$\II(\xi_n,v,p_n+D\psi(\xi_n))=\II(\xi_n,\tilde v,p_n)+\II\psi(\xi_n)$. By subtracting the above inequalities, we get
\beq\label{w.ineq n}
\gl\big(v(\xi_n)-w_\gth(\eta_n)\big)+H(\xi_n,p_n+D\psi(\xi_n))-\gth H(\eta_n,\gth^{-1}q_n)
\leq J_n+M_n+\II\psi(\xi_n)+\tr[A(\xi_n)D^2\psi(\xi_n)],
\eeq
where
\[
J_n:=\II(\xi_n,\tilde v,p_n)-\II(\eta_n,w_\gth,q_n),\qquad M_n:=\tr[A(\xi_n)X_n+A(\eta_n)Y_n].
\]
We now send $n\to\infty$ in \eqref{w.ineq n}. As in the proof of Proposition~\ref{prop2}, we have $u(\xi_n,\eta_n)\to u(x_k,y_k)$, hence $v(\xi_n)-w_\gth(\eta_n)\to v(x_k)-w_\gth(y_k)$ by the continuity of $\psi$, and $\limsup_n M_n\leq d'C_\gs^2k|r_k|^2$ by Lemma~\ref{lemma trace estimate}. The function $\II\psi$ is continuous by Lemma~\ref{lemma I well defined}, and $\tr[A(\xi_n)D^2\psi(\xi_n)]\leq d'C_\gs^2\gk_{\ep_k}$ by {\bf (A)}. Furthermore, by Lemma~\ref{lemma L1 upper bound}-(iii), applied with $(\tilde v,w_\gth,k,x_k,y_k)$ in place of $(v,w,L,\hx,\hy)$, we have
\[
\limsup_{n\to\infty}J_n\leq E_k+\fr 12 C_1k |r_k|^2+2\big([\tilde v]+C_0k|r_k|\big)\,\go_\nu(|r_k|), 
\]
where
\[
E_k:=\int_{Z\stm W}\big(\tilde v(x_k+j(x_k,z))-\tilde v(x_k)-w_\gth(y_k+j(y_k,z))+w_\gth(y_k)\big)\,\nu_{y_k}(dz).
\]
Since $[\tilde v]\leq 3N$, by taking into account \eqref{w.choice} we end up with
\beq\label{w.ineq k}
\bald
\gl\big(v(x_k)-w_\gth(y_k)\big)&+H(x_k,kr_k+D\psi(x_k))-\gth H(y_k,\gth^{-1}kr_k)\\
&\leq E_k+\Big(d'C_\gs^2+\fr 12 C_1\Big)k|r_k|^2+2\big(3N+C_0k|r_k|\big)\,\go_\nu(|r_k|) +\fr{1+d'C_\gs^2}{k}.
\eald
\eeq

Let us estimate $E_k$. Since $(x_k,y_k)$ is a maximum point of $\tilde v(x)-w_\gth(y)-\fr k2|x-y|^2$, the integrand $f_k(z)$ in the definition of $E_k$ satisfies
\[
f_k(z)\leq \fr k2\Big(|r_k+j(x_k,z)-j(y_k,z)|^2-|r_k|^2\Big)\leq k|r_k|\,|j(x_k,z)-j(y_k,z)|+\fr k2|j(x_k,z)-j(y_k,z)|^2.
\]
On the other hand, $f_k\leq [\tilde v]+[w_\gth]\leq 5N$ on $Z$. We infer that
\[
f_k(z)\leq k|r_k|\,|j(x_k,z)-j(y_k,z)|+\min\Big\{\fr k2|j(x_k,z)-j(y_k,z)|^2,\,5N\Big\}\qquad\FORALL z\in Z.
\]
Since $\min\{a,b\}\leq\sqrt{ab}$ for every $a,b\geq 0$, we derive
\[
f_k(z)\leq \Big(k|r_k|+\sqrt{5Nk/2}\,\Big)|j(x_k,z)-j(y_k,z)|\qquad\FORALL z\in Z\stm W,
\]
and hence, by {\bf (NJ2)},
\beq\label{w.Ek}
E_k\leq C_2\Big(k|r_k|^2+\sqrt{5N/2}\,\sqrt{k|r_k|^2}\,\Big).
\eeq

Finally, we estimate the left-hand side of \eqref{w.ineq k} from below. Since $|kr_k|\leq R_k-2$ and $|D\psi(x_k)|\leq\gk_{\ep_k}\leq 1$, by the third inequality in \eqref{w.choice} we have $H(x_k,kr_k+D\psi(x_k))\geq H(x_k,kr_k)-1/k$. Moreover, by {\bf (H1)} and {\bf (H2)}, the same computation as in the proof of Proposition~\ref{prop2} gives
\[
H(x_k,kr_k)\geq \gth H(y_k, \gth^{-1}kr_k)-\gth L_H|r_k|(|\gth^{-1}kr_k|^m+1)
+(\gth-1)\b|\gth^{-1}kr_k|^m-(\gth-1) D_0.
\]
By plugging these inequalities into \eqref{w.ineq k} and by recalling \eqref{w.lambda}, we get
\[
2(\gth-1)+|\gth^{-1}kr_k|^m\big(\b(\gth-1) -\gth L_H|r_k|\big)-\gth L_H|r_k|\leq 2C_0k|r_k|\,\go_\nu(|r_k|)+{} o_k(1),
\]
where $o_k(1)$ denotes a quantity, possibly changing from line to line, which goes to $0$ as $k\to+\infty$, in view of \eqref{w.Ek}, of \eqref{w.rk} and of the fact that $\go_\nu(|r_k|)\to 0$. By Young's inequality, applied as in the proof of Proposition~\ref{prop2}, we get, with the same constant $C_\gth$,
\[
2C_0k|r_k|\,\go_\nu(|r_k|)\leq \fr{\b(\gth-1)}{2}\,|\gth^{-1}kr_k|^m+C_\gth\,\go_\nu(|r_k|)^{m'}=\fr{\b(\gth-1)}{2}\,|\gth^{-1}kr_k|^m+o_k(1),
\]
where $m':=m/(m-1)$, and hence
\[
2(\gth-1)+|\gth^{-1}kr_k|^m\Big(\fr{\b(\gth-1)}{2} -\gth L_H|r_k|\Big)-\gth L_H|r_k|\leq o_k(1).
\]
Since $r_k\to 0$, for $k$ large enough we have $\b(\gth-1)>2\gth L_H|r_k|$ and, since $\b\leq 1$, also $\gth-1>\gth L_H|r_k|$. Hence $\gth-1\leq o_k(1)$ for all $k$ large enough, yielding a contradiction.
\eproof

\subsection{Existence of solutions}
The comparison principle yields the following counterpart of Theorem~\ref{thm existence}.

\begin{theorem}\label{thm existence whole}
Assume {\bf(H0)}, {\bf (H1)}, {\bf (H2)}, {\bf (A)}, {\bf (NJ0)}, {\bf (NJ2)}, {\bf (NJ3)}, {\bf (K)}, {\bf (NJ4)} with $M=\R^d$, let $\gl>0$ and let $H_0:=1+\|H(\cdot,0)\|_\infty$. Then there exists a unique bounded solution $u$ of \eqref{eq5} in $\R^d$. Furthermore, $u\in\BUC(\R^d)$ and $\|u\|_\infty\leq H_0/\gl$.
\end{theorem}

\begin{proof}
Uniqueness and the bound $\|u\|_\infty\leq H_0/\gl$ follow from Theorem~\ref{thm comparison whole} and Corollary~\ref{cor whole}-(i), while any bounded solution belongs to $\BUC(\R^d)$ by Corollary~\ref{cor whole}-(ii). It remains to prove the existence of a bounded solution. To this end, we use Perron's method as in \cite[Theorem~2.5]{DI25}, and we define a function $u:\R^d\to\R$ by setting
\[
u(x):=\sup\left\{ v(x)\,\mid\, \hbox{$v\in\Bd(\R^d)\cap\USC(\R^d)$ is a subsolution of \eqref{eq5} in $\R^d$,\ $v\geq-H_0/\gl$ in $\R^d$}\,\right\}.
\]
By Corollary~\ref{cor whole}-(i) we have $-H_0/\gl\leq u\leq H_0/\gl$, and $u^*$ is a subsolution of \eqref{eq5} by Proposition~\ref{prop sup inf}-(a). Let us show that $u_*$ is a supersolution of \eqref{eq5}. Once this is proved, Theorem~\ref{thm comparison whole} gives $u^*\leq u_*$, i.e. $u$ is a (continuous) solution of \eqref{eq5}.

We argue by contradiction and we assume that there exist $\varphi\in\C^2_{\rm b}(\R^d)$ and $\hx\in\R^d$ such that $u_*-\varphi$ attains its minimum over $\R^d$ at $\hx$, with $(u_*-\varphi)(\hx)=0$, and $F_\gl[\varphi](\hx)<0$, where $F_\gl$ is the operator defined in Section~\ref{sec viscosity}. Let us set $g(y):=|y|^2/(1+|y|^2)$ for $y\in\R^d$ and, for $\ga,\,\gd>0$,
\[
\varphi_{\ga,\gd}(x):=\varphi(x)-\ga\,g(x-\hx)+\gd\qquad\FOR x\in\R^d.
\]
Since $g\in\C^2_{\rm b}(\R^d)$, $g(0)=0$ and $Dg(0)=0$, we have $F_\gl[\varphi_{\ga,0}](\hx)\to F_\gl[\varphi](\hx)$ as $\ga\to 0^+$. By the continuity of $F_\gl[\varphi_{\ga,0}]$, we can therefore choose $\ga>0$, $r>0$ and then $\gd>0$, with $\gd<\ga r^2/(1+r^2)$, in such a way that
\[
F_\gl[\varphi_{\ga,\gd}](x)=F_\gl[\varphi_{\ga,0}](x)+\gl\gd<0\qquad\FORALL x\in B_{2r}(\hx).
\]
In view of Remark~\ref{rem classical}, $\varphi_{\ga,\gd}$ is a subsolution of \eqref{eq5} in $B_{2r}(\hx)$. Furthermore, since $u_*\geq\varphi$ in $\R^d$, we have $u_*-\varphi_{\ga,\gd}\geq \ga\, g(\cdot-\hx)-\gd$ in $\R^d$. Since the function $t\mapsto t/(1+t)$ is increasing on $[0,+\infty)$, we also have $g(x-\hx)\geq r^2/(1+r^2)$ for every $x\in\R^d\stm B_r(\hx)$, and hence, by the choice of $\gd$,
\[
\ga\, g(x-\hx)-\gd\geq \ga\,\fr{r^2}{1+r^2}-\gd>0\qquad\FORALL x\in\R^d\stm B_r(\hx).
\]
We infer that $\varphi_{\ga,\gd}<u_*\leq u$ in $\R^d\stm B_r(\hx)$. Let us set $\tilde u:=\max\{u,\varphi_{\ga,\gd}\}$. Then $\tilde u^*$ is a subsolution of \eqref{eq5} in $B_{2r}(\hx)$ by Proposition~\ref{prop sup inf}-(a). It is also a subsolution of \eqref{eq5} in $\R^d\stm \ol{B_r(\hx)}$, since $\tilde u^*\geq u^*$ in $\R^d$ with equality in $\R^d\stm \ol{B_r(\hx)}$, so that any function $\phi\in\C^2_{\rm b}(\R^d)$ such that $\tilde u^*-\phi$ attains its maximum over $\R^d$ at a point of this set is a test function for $u^*$ at the same point. Hence $\tilde u^*$ is a bounded subsolution of \eqref{eq5} in $\R^d$ satisfying $\tilde u^*\geq -H_0/\gl$, and consequently $\tilde u^*\leq u$ in $\R^d$ by the definition of $u$. On the other hand, let $(x_n)_n$ be a sequence converging to $\hx$ such that $u(x_n)\to u_*(\hx)=\varphi(\hx)$. Then
\[
\liminf_{n\to\infty}\big(\tilde u^*(x_n)-u(x_n)\big)\geq \lim_{n\to\infty}\big(\varphi_{\ga,\gd}(x_n)-u(x_n)\big)=\gd>0,
\]
yielding a contradiction.
\eproof

\subsection{Lipschitz regularity}
We proceed to show the following counterpart of Theorem~\ref{thm1}.

\begin{theorem}\label{thm Lip whole}
Assume {\bf(H0)}, {\bf (H1)}, {\bf (H2)}, {\bf (A)}, {\bf (NJ0)}, {\bf (NJ1)}, {\bf (NJ2)}, {\bf (KL)}, {\bf (NJ4)} with $M=\R^d$. Let $\gl\geq 0$ and let $u\in\BUC(\R^d)$ be a solution of \eqref{eq5} in $\R^d$. Then $u$ is Lipschitz continuous in $\R^d$. Moreover, if $\osc(u)\leq\rho$ for some positive constant $\rho$, and $H_0:=1+\|H(\cdot,0)\|_\infty$, then the Lipschitz constant of $u$ can be selected to depend only on $\rho,\,H_0$ and the constants appearing in {\bf(H1),\,(H2),\,(A),}  {\bf(NJ0),\,(NJ1),\,(NJ2),\,(KL)}.
\end{theorem}

\begin{remark}\label{rem BUC}
When $\gl=0$, the uniform continuity of $u$ in the statement above is indeed an assumption, as in \cite[Theorem~3.1]{BLT17}, while for $\gl>0$ this is guaranteed by Corollary~\ref{cor whole}-(ii).
\end{remark}

By combining Theorem~\ref{thm Lip whole} with Theorem~\ref{thm existence whole}, we get the following result.

\begin{corollary}\label{cor Lip whole}
Assume that the hypotheses of Theorem~\ref{thm Lip whole} hold, let $\gl>0$ and let $H_0:=1+\|H(\cdot,0)\|_\infty$. Then the unique bounded solution $u$ of \eqref{eq5} in $\R^d$ is Lipschitz continuous, with a Lipschitz constant depending only on $\gl$, $H_0$ and on the constants appearing in {\bf(H1)}, {\bf (H2)}, {\bf (A)}, {\bf (NJ0)}, {\bf (NJ1)}, {\bf (NJ2)}, {\bf (KL)}.
\end{corollary}

Indeed, $u\in\BUC(\R^d)$ and $\osc(u)\leq 2H_0/\gl$ by Theorem~\ref{thm existence whole}, so that Theorem~\ref{thm Lip whole} applies with $\rho:=2H_0/\gl$.

\begin{remark}\label{rem whole}
The Lipschitz constant provided by Corollary~\ref{cor Lip whole} depends on $\gl$ through the bound $\osc(u)\leq 2H_0/\gl$, in contrast with the periodic case, see Corollary~\ref{cor1}.
\end{remark}

\begin{proof}[Proof of Theorem~\ref{thm Lip whole}]
We follow the proof of Theorem~\ref{thm1}, of which we keep the notation, and we only detail the changes. Throughout the proof, we shall denote by $o_\ep(1)$ a quantity, possibly changing from line to line, which depends on $\ep$, on $L$, on $\rho$ and on the data, but not on the points $\hx,\hy$ introduced below, and which goes to $0$ as $\ep\to 0^+$ when $L$ is kept fixed.

\subsection*{\quad Step 1} The inequality $\gl\|u\|_\infty\leq H_0$ is trivial if $\gl=0$, and follows from Corollary~\ref{cor whole}-(i) if $\gl>0$. Hence the first step of the proof of Theorem~\ref{thm1} applies with $\inf_{\R^d}u$ in place of $\min_{\M}u$. We can therefore assume that $\inf_{\R^d}u=1$ and set $v:=\log u$. Then $v\geq 0$, $v\in\BUC(\R^d)$, and $[v]=\log([u]+1)\leq\ell(\rho):=\log(\rho+1)$.

\subsection*{\quad Step 2} Let $L\geq L_1$, where $L_1$ is the constant defined in \eqref{thm1.27}. We claim that \eqref{thm1.2+} holds. We argue by contradiction and we assume that
\[
\sup_{x,y\in\R^d}\big(v(x)-v(y)-L|x-y|\big)=:2\tau>0.
\]
Let $\psi_\ep$ be the function defined in \eqref{w.psi} with $N:=\ell(\rho)+1$, and set
\[
\Phi_\ep(x,y):=v(x)-v(y)-L|x-y|-\psi_\ep(x)\qquad\FOR (x,y)\in\R^{2d}.
\]
For $\ep>0$ small enough we have $\sup_{\R^{2d}}\Phi_\ep\geq\tau$, since $\psi_\ep=0$ on $B_{1/\ep}$. Moreover, $\Phi_\ep(x,y)\leq [v]-N\leq -1$ if $|x|\geq 2/\ep$, and $\Phi_\ep(x,y)<0$ if $L|x-y|>[v]$. By the continuity of $v$, we infer that $\Phi_\ep$ attains its maximum over $\R^{2d}$ at some point $(\hx,\hy)$, depending on $\ep$. From the inequality $\Phi_\ep(\hx,\hy)\geq\tau$ we get
\[
v(\hx)-v(\hy)\geq \tau+L|\hx-\hy|+\psi_\ep(\hx)>L|\hx-\hy|.
\]
In particular, $\hx\not=\hy$ and, by the uniform continuity of $v$, there exists $r_\tau>0$, independent of $\ep$, such that
\beq\label{w.lower bound}
r_\tau\leq |\hx-\hy|\leq \fr{\ell(\rho)}{L}.
\eeq
Furthermore, the choice of $(\hx,\hy)$ implies that the following inequality holds in place of \eqref{thm1.4}:
\beq\label{w.key}
v(x)-v(y)-(v(\hx)-v(\hy))\leq L|x-y|-L|\hx-\hy|+\psi_\ep(x)-\psi_\ep(\hx) \ \ \ \FOR x,y\in\R^d.
\eeq
Let us set $\tilde v:=v-\psi_\ep$ and $\gb:=1/|\hx-\hy|$. By Lemma~\ref{app lemma useful}, applied with $(\tilde v,v)$ in place of $(v,w)$, the function $\tilde v(x)-v(y)-\fr{L\gb}{2}|x-y|^2$ attains a (positive) maximum at $(\hx,\hy)$. We apply Proposition~\ref{app prop maximum principle} with $(\tilde v,v,L\gb)$ in place of $(v,w,L)$ and we obtain sequences $\{(x_n,y_n)\}_{n\in\N}$, $\{(X_n,Y_n)\}_{n\in\N}$ and $\{\phi_n\}_{n\in\N}$ which satisfy the properties listed in the second step of the proof of Theorem~\ref{thm1} with $w(x,y):=\tilde v(x)-v(y)$ and with $\tilde v$ in place of $v$ in \eqref{thm1.7}. Let $p_n,\,q_n$ be defined as in that proof and set $p_n^\ep:=p_n+D\psi_\ep(x_n)$. Since $(p_n^\ep,X_n+D^2\psi_\ep(x_n))\in J^{2,+}v(x_n)$ and $(q_n,-Y_n)\in J^{2,-}v(y_n)$, by Proposition~\ref{prop exp change} we get, in place of \eqref{thm1.11},
\beq \label{w.visc}\left\{\bald
&\ol{H}(x_n,p_n^\ep)\leq \JJ(x_n,v,p_n^\ep) +\tr [A(x_n)X_n]+\tr[A(x_n)D^2\psi_\ep(x_n)]+|\gs(x_n) p_n^\ep|^2,
\\
&
 \ol{H}(y_n,q_n)\geq \JJ(y_n,v, q_n)+\tr[A(y_n)(-Y_n)]+|\gs(y_n)q_n|^2.
\eald\right. \eeq

\subsection*{\quad Step 3} Let us set $p_\ep:=D\psi_\ep(\hx)$, so that $|p_\ep|\leq\gk_\ep$ and
\[
\lim_{n\to\infty}p_n^\ep=L\hp+p_\ep,\qquad \lim_{n\to\infty}q_n=L\hp,\qquad\hbox{where $\hp:=\gb(\hx-\hy)$.}
\]
Since $v(\hx)-v(\hy)>L|\hx-\hy|$ and $L\geq L_1$, the computations of the third step of the proof of Theorem~\ref{thm1} apply without any change and give \eqref{thm1.16}, namely
\[
\ol{H}(\hx,L\hp)-\ol{H}(\hy,L\hp)\geq \fr{\b}4\, e^{-[v]}L^{m+1}|\hx-\hy|.
\]
On the other hand, let $\go$ be a modulus of continuity of $H$ on $\R^d\tim B_R$ with $R:=e^{\ell(\rho)}(L+2)$, which exists by {\bf (H0)}. Since $0\leq v\leq\ell(\rho)$, as soon as $\gk_\ep\leq 1$ we have
\[
\ol{H}(\hx,L\hp+p_\ep)\geq \ol{H}(\hx,L\hp)-\go\big(e^{\ell(\rho)}\gk_\ep\big)=\ol{H}(\hx,L\hp)-o_\ep(1).
\]

\subsection*{\quad Step 4} We claim that
\beq\label{w.nonlocal}
\limsup_{n\to\infty}\Big( \JJ(x_n,v,p_n^\ep) -\JJ(y_n,v,q_n)\Big)
\leq
(Q_3+Q_4L+Q_5L^2)|\hx-\hy|+o_\ep(1),
\eeq
where $Q_3,\,Q_4,\,Q_5$ are the constants appearing in \eqref{thm1.23}. To prove this, we first note that the inequalities \eqref{eq0 Lip bound}--\eqref{eq2 Delta y upper bound} hold with $p_n^\ep$ in place of $p_n$, for a constant $C$ possibly depending on $\ep$. This is obvious for the first two. As for \eqref{eq2 Delta x upper bound}, it follows from Lemma~\ref{lemma Lip L1 upper bound}-(a), applied with $\psi_n:=\phi_n(\cdot,y_n)+\psi_\ep$, which satisfies $\max_{\R^d}(v-\psi_n)=(v-\psi_n)(x_n)$, $D\psi_n(x_n)=p_n^\ep$, and converges to $\eta(\cdot,\hy)+\psi_\ep$ in $\C^2_{\rm loc}(\R^d)$. Hence, by arguing as in the derivation of \eqref{eq limsup thm1.21}, we get
\[
\limsup_{n\to\infty}\Big( \JJ(x_n,v,p_n^\ep)-\JJ(y_n,v,q_n)\Big)
\leq
\int_Z \Psi_\ep(z)\,\nu_{\hy}(dz)
+
2K_0\big( e^{[v]}+1+C_0(L+\gk_\ep)\big)|\hx-\hy|,
\]
where
\[
\Psi_\ep(z):=e^{\gD_{\hx}v}-e^{\gD_{\hy}v}- \1_W(z)\big(L\du{\hp,j_{\hx}-j_{\hy}}+\du{p_\ep,j_{\hx}}\big).
\]
Note that $2K_0C_0\gk_\ep|\hx-\hy|=o_\ep(1)$ by \eqref{w.lower bound}. Let us estimate the integral of $\Psi_\ep$. For $z\in Z$, we set $\gd_\ep(z):=\psi_\ep(\hx+j_{\hx})-\psi_\ep(\hx)$. From \eqref{w.key} and from the fact that $(\hx,\hy)$ is a maximum point of $\tilde v(x)-v(y)-\fr{L\gb}{2}|x-y|^2$ we infer that, for every $z\in Z$,
\beq\label{w.increments}
\left\{\bald
&\gD_{\hx}v-\gD_{\hy}v\leq L|j_{\hx}-j_{\hy}|+\gd_\ep(z),\\
&\gD_{\hx}v-\gD_{\hy}v\leq L\du{\hp,j_{\hx}-j_{\hy}}+\fr{L\gb}2|j_{\hx}-j_{\hy}|^2+\gd_\ep(z),\\
&\gD_{\hx}v\leq L|j_{\hx}|+\gd_\ep(z),\qquad -\gD_{\hy}v\leq L|j_{\hy}|.
\eald\right.
\eeq
Moreover, by \eqref{w.kappa} and Taylor's theorem,
\beq\label{w.delta}
|\gd_\ep(z)|\leq\gk_\ep|j_{\hx}|\qquad\AND\qquad |\gd_\ep(z)-\du{p_\ep,j_{\hx}}|\leq\fr12\gk_\ep|j_{\hx}|^2.
\eeq

We first consider the integral over $Z\stm W$. By the mean value theorem and the first inequality in \eqref{w.increments}, for every $z\in Z$ we have $e^{\gD_{\hx}v}-e^{\gD_{\hy}v}\leq e^{[v]}\big(L|j_{\hx}-j_{\hy}|+|\gd_\ep(z)|\big)$. Hence, by {\bf (NJ2)} and by Lemma~\ref{lemma localization}-(ii) with $r:=\ell(\rho)$, we get, in place of \eqref{thm1.22},
\beq\label{w.far}
\int_{Z\stm W}(e^{\gD_{\hx}v}-e^{\gD_{\hy}v})\,\nu_{\hy}(dz) \leq e^{[v]}C_2 L|\hx-\hy|+o_\ep(1).
\eeq

Next, we consider the integral over $W$. Let us set $P_\ep:=\{z\in W\mid \Psi_\ep(z)\geq 0 \}$. For $z\in P_\ep$ we have
\[
e^{\gD_{\hx}v}-e^{\gD_{\hy}v}\geq L\du{\hp,j_{\hx}-j_{\hy}}+\du{p_\ep,j_{\hx}}\geq -L|j_{\hx}-j_{\hy}|-\gk_\ep|j_{\hx}|.
\]
By making use of this inequality, of \eqref{w.increments} and of the first inequality in \eqref{w.delta}, the argument employed to prove \eqref{thm1.18} shows that, for every $z\in P_\ep$,
\[
|\gD_{\hx}v-\gD_{\hy}v|\leq Q_1\big(L|j_{\hx}-j_{\hy}|+\gk_\ep|j_{\hx}|\big),\qquad |\gD_{\hx}v|,\,|\gD_{\hy}v|\leq Q_1(L+\gk_\ep)(|j_{\hx}|+|j_{\hy}|),
\]
with $Q_1=e^{\ell(\rho)}+1$. By plugging these inequalities into the chain of inequalities leading to \eqref{thm1.20}, and by using that $\gk_\ep\leq 1\leq L$ and $|j_{\hx}|,\,|j_{\hy}|\leq j(z)$, an elementary computation gives
\[
e^{\gD_{\hx}v}-e^{\gD_{\hy}v}\leq \gD_{\hx}v-\gD_{\hy}v+Q_2L^2|j_{\hx}-j_{\hy}|(|j_{\hx}|+|j_{\hy}|)+8Q_2L\gk_\ep\, j^2(z)\qquad\FORALL z\in P_\ep,
\]
where $Q_2$ is the constant appearing in \eqref{thm1.20}. Hence, by the second inequality in \eqref{w.increments} and the second inequality in \eqref{w.delta}, for every $z\in P_\ep$ we have
\[
\Psi_\ep(z)\leq \fr{L\gb}2|j_{\hx}-j_{\hy}|^2+Q_2L^2|j_{\hx}-j_{\hy}|(|j_{\hx}|+|j_{\hy}|)+\Big(8Q_2L+\fr12\Big)\gk_\ep\, j^2(z).
\]
By integrating this inequality over $P_\ep$ and by making use of {\bf (NJ1)} and {\bf (NJ0)}, we get, in place of \eqref{thm1.22+},
\beq\label{w.near}
\int_W\Psi_\ep(z)\,\nu_{\hy}(dz)\leq \int_{P_\ep}\Psi_\ep(z)\,\nu_{\hy}(dz)\leq C_1\Big(\fr 12 L+2Q_2 L^2\Big)|\hx-\hy|+o_\ep(1).
\eeq
The claim \eqref{w.nonlocal} follows from \eqref{w.far} and \eqref{w.near}, by the definition of $Q_3,\,Q_4,\,Q_5$.

\subsection*{\quad Steps 5 and 6} By {\bf (A)} and \eqref{w.kappa}, we have
\[
\lim_{n\to\infty}\big(|\gs(x_n)p_n^\ep|^2-|\gs(y_n)q_n|^2\big)=|\gs(\hx)(L\hp+p_\ep)|^2-|\gs(\hy)L\hp|^2\leq 2L^2C_\gs^2|\hx-\hy|+o_\ep(1)
\]
and $\tr[A(x_n)D^2\psi_\ep(x_n)]\leq d'C_\gs^2\gk_\ep=o_\ep(1)$, while \eqref{thm1.25} holds without any change.

\subsection*{Final Step} By subtracting the inequalities in \eqref{w.visc}, by sending $n\to\infty$ and by taking into account what was proved in the previous steps, we end up with
\[
\fr{\b}{4}e^{-\ell(\rho)}L^{m+1}|\hx-\hy|\leq
\Big(Q_3+(Q_4+d' C_\gs^2)L+(Q_5+2C_\gs^2)L^2\Big)|\hx-\hy|+o_\ep(1).
\]
Since $L\geq L_1\geq L_0$, in view of \eqref{thm1.26} and of \eqref{w.lower bound} this implies
\[
\Big(\fr{\b}{4}e^{-\ell(\rho)}L^{m+1}-Q_3-(Q_4+d' C_\gs^2)L-(Q_5+2C_\gs^2)L^2\Big)\,r_\tau\leq o_\ep(1),
\]
where the constant between brackets is positive. This gives a contradiction when $\ep$ is small enough. We conclude that \eqref{thm1.2+} holds for every $L\geq L_1$, and the assertion for $u$ follows as in the proof of Theorem~\ref{thm1}.
\eproof

\section{Examples}\label{sec examples}

In this section we present some examples of nonlocal operators which are covered by the results of this paper. In Examples~\ref{ex1} and \ref{ex3} we have $Z=\R^d$ and $j(x,z)=z$; the first one is classical. In Examples~\ref{ex4} and \ref{ex5} we exploit instead the possibility of choosing the measurable space $(Z,\F)$ and of letting both the jump function and the measures depend on $x$, and we compare our results with the ones available in the literature.

\begin{example}[Fractional Laplacians]\label{ex1} Let $0<s<1$. The fractional Laplacian $(-\Delta)^s$ is defined
for $u\in \C^2_{\rm b}(M)$ by
\[\bald
(-\Delta)^s u(x)&=\fr{4^s\gG(\fr d2+s)}{\pi^{d/2}|\gG(-s)|}
\lim_{r\to 0^+}\int_{\R^d\stm B_r(x)}\fr{u(x)-u(y)}{|x-y|^{d+2s}}{dy}
\\&\asymp\text{ (up to multiplication by a positive constant) } \lim_{r\to 0^+}\int_{\R^d\stm B_r(x)}\fr{u(x)-u(y)}{|x-y|^{d+2s}}dy
\\&
=\lim_{r\to 0^+}\int_{\R^d\stm B_r(0)}\fr{u(x)-u(x+z)+\1_B(z)\du{Du(x),z}}{|z|^{d+2s}}{dz}
\\&
=-\int_{\R^d}\fr{u(x+z)-u(x)-\1_B(z)\du{Du(x),z}}{|z|^{d+2s}}dz.
\eald
\]
Set $Z=\R^d$, $W=B$, $j(x,z)=z$, and $\nu_x(dz)=\fr{dz}{|z|^{d+2s}}$ for every $x\in M$.
Then,
\[
-(-\gD)^su(x)\asymp \int_Z [u(x+j(x,z))-u(x)-\1_W(z)\du{Du(x),j(x,z)}]\nu_x(dz).
\]
Noting that $j(z)=|z|$ and $j(x,z)=j(y,z)$, we find that {\bf(NJ0), (NJ1), (NJ2)}{, (KL)} are satisfied. When $M=\R^d$, condition {\bf (NJ4)} holds as well, see Remark~\ref{rem NJ4}.
\end{example}

\begin{example}[Absolutely continuous measures]\label{ex3} Let $\K:M\tim\R^d\to[0,+\infty)$ be a measurable function such that, for some constant $C>0$,
\[
\int_{\R^d}\K(x,z)\,dz\leq C\quad\AND\quad \int_{\R^d}|\K(x,z)-\K(y,z)|\,dz\leq C|x-y|\qquad\FORALL x,y\in M.
\]
For $u\in \C^2_{\rm b}(M)$, we set
\[
\II u(x)=\int_{\R^d}[u(x+z)-u(x)]\K(x,z)dz.
\]
If we set $Z=\R^d$, $W=\emptyset$, $j(x,z)=z$, and $\nu_x(dz)=\K(x,z)\,dz$, then
\[\bald
\II u(x)&=\int_Z[u(x+j(x,z))-u(x)]\nu_x(dz)
\\&
=\int_Z[u(x+j(x,z))-u(x)-\1_W (z)\du{Du(x),j(x,z)}]\nu_x(dz),
\eald
\]
and {\bf(NJ0), (NJ1), (NJ2)}{, (KL)} are satisfied (for {\bf (KL)}, note that $|\nu_x-\nu_y|(Z)=\int_{\R^d}|\K(x,z)-\K(y,z)|\,dz$ and see Remark~\ref{rem K rigidity}). When $M=\R^d$, condition {\bf (NJ4)} amounts to requiring that
\[
\lim_{R\to+\infty}\ \sup_{x\in\R^d}\int_{\R^d\stm B_R}\K(x,z)\,dz=0.
\]
If the second inequality above is replaced by $\int_{\R^d}|\K(x,z)-\K(y,z)|\,dz\leq\go(|x-y|)$ for some modulus of continuity $\go$, the same argument shows that {\bf (K)} holds with $\go_\nu:=\go$, so that the comparison principles and the existence results of this paper still apply, as well as the oscillation bound when $M=\M$.
\end{example}

\begin{example}[Jump operators with state-dependent intensities]\label{ex4}
Let $N\in\N$, let $q_1,\dots,q_N:M\to[0,+\infty)$ be bounded and Lipschitz continuous functions, and let $j_1,\dots,j_N:M\to\R^d$ be bounded and Lipschitz continuous vector fields. For $u\in\C^2_{\rm b}(M)$, set
\[
\II u(x):=\sum_{k=1}^N q_k(x)\big(u(x+j_k(x))-u(x)\big).
\]
Operators of this form arise as generators of pure jump Markov processes with finitely many types of jumps, which occur with state-dependent intensities. This is the case, for instance, of the density dependent Markov chains studied by Kurtz \cite{Kurtz70}, where the vectors $j_k$ are constant, and of the jump part of the generators of the piecewise-deterministic Markov processes introduced by Davis \cite{Davis84,Davis93}, when the transition measure is finitely supported.

If we set $Z=\{1,\dots,N\}$, endowed with the $\gs$-algebra of all its subsets, $W=\emptyset$, $j(x,k)=j_k(x)$ and $\nu_x=\sum_{k=1}^N q_k(x)\gd_k$, then
\[
\II u(x)=\int_Z[u(x+j(x,z))-u(x)-\1_W(z)\du{Du(x),j(x,z)}]\nu_x(dz).
\]
Conditions {\bf (NJ0), (NJ1), (NJ2), (KL)} are satisfied. Indeed, $\nu_x(Z)=\sum_k q_k(x)$ is bounded, the requirements involving integrals over $W$ are trivially satisfied, and, for all $x,y\in M$ and $\xi\in\{x,y\}$,
\[
\int_{Z}|j(x,z)-j(y,z)|\,\nu_\xi(dz)=\sum_{k=1}^N q_k(\xi)|j_k(x)-j_k(y)|,
\qquad
|\nu_x-\nu_y|(Z)=\sum_{k=1}^N|q_k(x)-q_k(y)|,
\]
so that {\bf (KL)} holds by Remark~\ref{rem K rigidity}. When $M=\R^d$, condition {\bf (NJ4)} holds as well, since the vector fields $j_k$ are bounded. If the functions $q_k$ are merely bounded and uniformly continuous, condition {\bf (K)} holds in place of {\bf (KL)}, and the comparison principles and the existence results of this paper still apply; on the torus, where condition {\bf (NJ2)} is not needed to this end, the vector fields $j_k$ can be taken merely continuous as well.

We point out that, in general, an operator of this kind cannot be put in the L\'evy-It\^o form considered in \cite{BLT17}, namely with $Z=\R^d$, a measure independent of $x$ and a jump function which is continuous in $x$. Actually, this is not possible even on an abstract measurable space. Assume, for instance, that $M=\R^d$, that the vectors $j_k$ are constant, nonzero and pairwise distinct, and that $\II$ can be represented as above for some measurable space $(Z,\F)$, some $W\in\F$, a measure $\nu_x\equiv\nu$ independent of $x$ and a jump function $j$ such that $j(\cdot,z)$ is continuous on $M$ for every $z\in Z$. Fix $x_0\in M$. If $\varphi\in\C^2_{\rm b}(M)$ vanishes in a neighborhood of $x_0$, then $\varphi(x_0)=0$ and $D\varphi(x_0)=0$, hence, by computing $\II\varphi(x_0)$ through the two representations of $\II$, we get
\beq\label{eq ex4 identity}
\sum_{k=1}^N q_k(x_0)\,\varphi(x_0+j_k)=\int_Z\varphi(x_0+j(x_0,z))\,\nu(dz).
\eeq
We exploit this identity with two different choices of $\varphi$. Let $r>0$ be so small that the closed balls of radius $r$ centered at the points $x_0,\,x_0+j_1,\dots,x_0+j_N$ are pairwise disjoint, and denote by $U_r$ their union. First, we take $\varphi\geq 0$ which vanishes on $U_r$ and is positive elsewhere. Then the left-hand side of \eqref{eq ex4 identity} is equal to zero, hence the nonnegative function $z\mapsto\varphi(x_0+j(x_0,z))$ vanishes $\nu$-a.e. on $Z$, i.e., $x_0+j(x_0,z)\in U_r$ for $\nu$-a.e. $z\in Z$. Since $r$ can be taken arbitrarily small, we infer that
\[
j(x_0,z)\in\{0,j_1,\dots,j_N\}\qquad\hbox{for $\nu$-a.e. $z\in Z$.}
\]
Next, we fix $k$ and we take $\varphi$ with values in $[0,1]$, equal to $1$ on the ball centered at $x_0+j_k$ and vanishing on the other balls which make up $U_r$. Then, by \eqref{eq ex4 identity} and the previous step, we get
\[
q_k(x_0)=\nu(\{z\in Z\mid j(x_0,z)=j_k\})\qquad\hbox{for every $k$.}
\]
By applying the first of these facts to all the points $x_0$ of a countable dense subset of $M$ and by the continuity of $j(\cdot,z)$, we infer that, for $\nu$-a.e. $z\in Z$, the map $j(\cdot,z)$ takes values in the finite set $\{0,j_1,\dots,j_N\}$ on the whole $M$, hence it is constant, $M$ being connected. In view of the second one, this implies that the functions $q_k$ are constant. Hence a representation of this kind is possible only when the intensities $q_k$ are constant. The same argument applies when $M=\M$, provided the vectors $j_k$ are nonzero and pairwise distinct modulo $\Z^d$.

When the vectors $j_k$ are constant, the comparison principle for such operators is also covered by \cite{CLLT24}, by writing $\II$ in L\'evy form on $\R^d$, with $\nu_x=\sum_{k=1}^N q_k(x)\gd_{j_k}$. This is no longer the case when the $j_k$ depend on $x$, since the measures $\sum_{k=1}^N q_k(x)\gd_{j_k(x)}$ are then not continuous in total variation away from the origin, as required in \cite{CLLT24}.
\end{example}

\begin{example}[Fractional Laplacians with variable coefficients]\label{ex5}
Let $s\in(0,1)$ and let $a:M\to[\ga,\gb]$ be a Lipschitz continuous function, for some constants $\gb\geq\ga>0$. For $u\in\C^2_{\rm b}(M)$, set
\[
\II u(x):=a(x)\int_{\R^d}\big[u(x+z)-u(x)-\1_B(z)\du{Du(x),z}\big]\,\fr{dz}{|z|^{d+2s}},
\]
namely $\II u=-a\,(-\gD)^s u$ up to multiplication by a positive constant, see Example~\ref{ex1}. The natural choice $Z=\R^d$, $W=B$, $j(x,z)=z$ and $\nu_x(dz)=a(x)\fr{dz}{|z|^{d+2s}}$ is not allowed, unless $a$ is constant: indeed, $\nu_x-\nu_y=(a(x)-a(y))\fr{dz}{|z|^{d+2s}}$ is not a finite measure when $a(x)\not=a(y)$, in contrast with condition {\bf (K)}, see Remark~\ref{rem K rigidity}. The operator $\II$ can be nevertheless recast in our framework by means of a change of variables. Let us set $c(x):=a(x)^{\fr1{2s}}$ for $x\in M$, and note that $c$ is Lipschitz continuous and takes values in $[\ga^{\fr1{2s}},\gb^{\fr1{2s}}]$. Since the function $z\mapsto \du{Du(x),z}|z|^{-d-2s}$ is odd, we have
\[
\int_{\R^d}\big(\1_{B_{c(x)}}(z)-\1_B(z)\big)\du{Du(x),z}\,\fr{dz}{|z|^{d+2s}}=0,
\]
while the change of variables $z\mapsto c(x)z$ gives
\[\bald
a(x)\int_{B_{c(x)}}&\big[u(x+z)-u(x)-\du{Du(x),z}\big]\,\fr{dz}{|z|^{d+2s}}\\
&=
\int_{B}\big[u(x+c(x)z)-u(x)-\du{Du(x),c(x)z}\big]\,\fr{dz}{|z|^{d+2s}}.
\eald\]
Hence
\[
\II u(x)=\int_{B}\big[u(x+c(x)z)-u(x)-\du{Du(x),c(x)z}\big]\,\fr{dz}{|z|^{d+2s}}
+a(x)\int_{\R^d\stm B_{c(x)}}\big[u(x+z)-u(x)\big]\,\fr{dz}{|z|^{d+2s}}.
\]
Accordingly, we take as $Z$ the disjoint union of $W:=\{1\}\tim B$ and $\{2\}\tim\R^d$, we set
\[
j(x,(1,z)):=c(x)z,
\qquad
j(x,(2,z)):=z,
\]
and we define the measure $\nu_x$ on $Z$ by
\[
\nu_x(dz):=\fr{dz}{|z|^{d+2s}}\quad\text{on $W$},
\qquad
\nu_x(dz):=a(x)\1_{\R^d\stm B_{c(x)}}(z)\fr{dz}{|z|^{d+2s}}\quad\text{on $\{2\}\tim\R^d$}.
\] With these choices, $\II$ takes the form considered in Section~\ref{sec assumptions}. Conditions {\bf (NJ0)} and {\bf (NJ1)} are satisfied since $|j(x,(1,z))|\leq \gb^{\fr1{2s}}|z|$ and $|j(x,(1,z))-j(y,(1,z))|\leq C|x-y||z|$ for all $x,y\in M$ and $z\in B$, where $C$ is a Lipschitz constant of $c$, the function $|z|^{2-d-2s}$ is integrable on $B$, and
\[
\nu_x(Z\stm W)=a(x)\int_{\R^d\stm B_{c(x)}}\fr{dz}{|z|^{d+2s}}=\fr{\go_d}{2s}\qquad\FORALL x\in M,
\]
where $\go_d$ denotes the $(d-1)$-dimensional measure of $\partial B$. Condition {\bf (NJ2)} is trivially satisfied, since $j$ does not depend on $x$ on $Z\stm W$. As for {\bf (KL)}, the measures $\nu_x$ and $\nu_y$ agree on $W$, and a direct computation gives
\[
|\nu_x-\nu_y|(Z)=|\nu_x-\nu_y|(Z\stm W)=\fr{\go_d}{s}\,\fr{|a(x)-a(y)|}{\max\{a(x),a(y)\}}\leq \fr{\go_d}{s\ga}\,|a(x)-a(y)|\qquad\FORALL x,y\in M,
\]
so that {\bf (KL)} holds in view of Remark~\ref{rem K rigidity}. When $M=\R^d$, condition {\bf (NJ4)} holds as well, since $\nu_x(\{(2,z)\mid |z|>R\})\leq \fr{\gb\go_d}{2s}R^{-2s}$ for all $x\in\R^d$ and $R>0$.

When $s>\fr12$, a simpler representation is available: by arguing as above, one can choose $Z=\R^d$, $W=B$, $j(x,z)=c(x)z$ and $\nu_x(dz)=\fr{dz}{|z|^{d+2s}}$ for every $x\in M$, which fits into the setting of \cite{BLT17}. In particular, the comparison principle and the Lipschitz estimates already follow from the results therein, also in the presence of a degenerate second-order term. When $s\leq\fr12$, this choice does not comply with {\bf (NJ2)}, nor with the analogous condition (J2) in \cite{BLT17}, since the function $|z|^{1-d-2s}$ is not integrable on $\R^d\stm B$, and this is the reason why the representation on a disjoint union introduced above is needed.

For operators of this kind, the comparison principle is also guaranteed by \cite[Section~5.1]{CLLT24} for all $s\in(0,1)$. In the absence of the second-order term, interior Lipschitz estimates have been obtained in \cite{BKLT15} for $s<\fr12$, and global ones follow from \cite{CLLT26} for $s\geq\fr12$. Hence the Lipschitz estimates in the presence of a degenerate second-order term provided in the present paper are new for $s\leq\fr12$, to the best of our knowledge.
\end{example}

\begin{remark}\label{rem sums}
The operators of the above examples can be added together or, more generally, to any operator satisfying our assumptions, by taking as $Z$ the disjoint union of the corresponding spaces, with $W$, $j$ and $\nu_x$ defined accordingly: the resulting operator still satisfies {\bf (NJ0), (NJ1), (NJ2), (KL)}, as well as {\bf (NJ4)} when $M=\R^d$. One can describe in this way, for instance, a dynamics where small jumps are governed by a singular L\'evy measure, while large jumps occur with finitely many state-dependent intensities, as in Example~\ref{ex4}. Note that, since equation \eqref{eq5} is nonlinear, the results of this paper for the sum of two operators cannot be deduced from the corresponding results for each of them.
\end{remark}

\begin{appendix}

\section{On the maximum principle}\label{app maximum principle}

In this appendix we state the version of the maximum principle for semicontinuous functions used in the proofs of Proposition~\ref{prop2}, Proposition~\ref{prop1}, Theorem~\ref{thm1} and Theorems~\ref{thm comparison whole} and \ref{thm Lip whole}, and we derive it from a result of Ishii and Roch \cite{IR21}. Its specific feature is that the test functions touch $v(x)-w(y)$ from above globally on $\R^{2d}$, in accordance with the formulation of the sub and supersolution tests given in Proposition~\ref{prop jets}. The results of this appendix are stated in $\R^d$; in view of the identification of Section~\ref{sec notation}, they apply to the periodic setting as well.

\begin{proposition}\label{app prop maximum principle}
Let $v\in \Bd(\R^d)\cap\USC(\R^d)$, $w\in \Bd(\R^d)\cap\LSC(\R^d)$ and $L>0$ be such that
\[
v(x)-w(y)-\fr{L}{2}|x-y| ^2
\]
has a positive maximum at $(\hx,\hy)\in\R^{2d}$. Set
$u(x,y):=v(x)-w(y)$ and $\eta(x,y):=\fr{L}{2}|x-y|^2$. Then there exist
$\{(x_n,y_n)\}_{n\in\N}\subset \R^{2d}$, $\{(X_n,Y_n)\}_{n\in\N}\subset \cS(d)\tim\cS(d)$,
and $\{\phi_n\}_{n\in\N}\subset \C^2(\R^{2d}) $ such that, for each $n\in\N$, the following holds:
\begin{align}
\notag
\lim_{n\to\infty}(x_n,y_n)&=(\hx,\hy),
\\
\notag
\max_{\R^{2d}}(u-\phi_n)&=(u-\phi_n)(x_n,y_n),
\\
\notag
(D_x\phi_n(x_n,y_n),X_n)&\in J^{2,+}v(x_n),
\\
\notag
(D_y\phi_n(x_n,y_n),Y_n)&\in J^{2,+}(-w)(y_n),
\\
\label{claim maximum principle}
\bmat X_n&0\\0&Y_n\emat
&\leq
L\bmat I_d  & -I_d \\ -I_d &  I_d
\emat
+\dfrac1nI_{2d},
\\
\notag
\lim_{n\to \infty}\phi_n &= \eta \ \ \IN \C^2_{\rm loc}(\R^{2d}).
\end{align}
\end{proposition}

\bproof
Let us set $\psi(\xi):=\fr{L}{2}|\xi|^2$, so that
\[
D\psi(\xi)=L\xi,\qquad D^2\psi (\xi)=L I_d.
\]
We compute the following for the function $\eta(x,y)=\psi(x-y)$:
\[
D_x\eta(x,y)=D\psi(x-y), \qquad D_y\eta(x,y)=-D\psi(x-y),
\]
\[\bald
D^2\eta(x,y)
&=\bmat D_x^2\eta(x,y)&D_xD_y\eta(x,y)\\ D_xD_y \eta(x,y)&D_y^2\eta(x,y)\emat
\\&=\bmat D^2 \psi(x-y) &-D^2\psi(x-y) \\ -D^2 \psi(x-y)& D^2\psi(x-y)\emat
\\&=L\bmat I_d  & -I_d \\ -I_d &  I_d
\emat.
\eald
\]
Set
\[
E:=D^2\eta(\hx,\hy)=L\bmat I_d  & -I_d \\ -I_d &  I_d\emat\in\cS(2d),
\]
and, for $\ep>0$,
\[
\eta_\ep(x,y)=\eta(x,y)+2\ep L\eta(x-\hx,y-\hy)=\eta(x,y)+\fr{\ep}{2}\big|E(x-\hx,y-\hy)\big|^2,
\]
so that $\eta\leq\eta_\ep$ on $\R^{2d}$, $\eta_\ep(\hx,\hy)=\eta(\hx,\hy)$, $D\eta_\ep(\hx,\hy)=D\eta(\hx,\hy)$ and
\[
D^2\eta_\ep(\hx,\hy)=(1+2\ep L)E=E+\ep E^2,
\]
where we have used that $E^2=2LE$.
Note that
\[
\lim_{\ep\to 0^+}\eta_\ep=\eta \ \ \IN \C^2_{\rm loc}(\R^{2d}).
\]
According to \cite[Theorem~4.2]{IR21}, applied with $U=V=\R^d$, $v$ and $-w$ in place of $u$ and $v$, $\varphi=\eta$, $\varphi_\ep=\eta_\ep$ and $W$ a compact neighborhood of $(\hx,\hy)$ (see also \cite{BI08,JK06}), there exist
$\{(x_j,y_j)\}_{j\in\N}\subset \R^{2d}$, $\{(X_j,Y_j)\}_{j\in\N}\subset \cS(d)\tim\cS(d)$,
and $\{\chi_j\}_{j\in\N}\subset \C^2(\R^{2d}) $ such that, for each $j\in\N$, the following holds:
\begin{align}
\label{eq1}
\lim_{j\to\infty}(x_j,y_j)&=(\hx,\hy),
\\
\notag
\max_{\R^{2d}}(u-\chi_j)&=(u-\chi_j)(x_j,y_j),
\\
\notag
(D_x\chi_j(x_j,y_j),X_j)&\in J^{2,+}v(x_j),
\\
\notag
(D_y\chi_j(x_j,y_j),Y_j)&\in J^{2,+}(-w)(y_j),
\\
\label{eq2}
\bmat X_j&0 \\ 0 &Y_j\emat&\leq D^2\chi_j(x_j,y_j),
\\
\label{eq3}
\lim_{j\to \infty}\chi_j &= \eta_\ep \ \ \IN \C^2(\R^{2d}),\qquad \chi_j=\eta_\ep \ \ \ON \R^{2d}\stm W.
\end{align}
Considering a simultaneous  limit as $j\to\infty$ and $\ep\to 0^+$, we get the assertion. Notice that \eqref{claim maximum principle} follows from  \eqref{eq1}, \eqref{eq2} and \eqref{eq3}
by extracting a further subsequence if necessary, since $(1+2\ep L)E\leq E+4\ep L^2 I_{2d}$.
\eproof

The next lemma provides an upper bound for the second-order terms evaluated at pairs of matrices satisfying \eqref{claim maximum principle}. It is used in the proofs of Proposition~\ref{prop2}, Proposition~\ref{prop1}, Theorem~\ref{thm1} and Theorems~\ref{thm comparison whole} and \ref{thm Lip whole}.

\begin{lemma}\label{lemma trace estimate}
Let $A(x)=\gs^\mathrm{T}(x)\gs(x)$ for some Lipschitz and bounded matrix-valued function
$\gs:\R^d\to\R^{d'\tim d}$ with $d'\in\N$, satisfying {\bf (A)} with $M=\R^d$ and constant $C_\gs$.
For every pair of matrices $(X,Y)\in \cS(d)\tim\cS(d)$ satisfying
\eqref{claim maximum principle}, the following inequality holds:
\[
\tr[A(x)X +A(y)Y ]
\leq Ld' C_\gs^2|x-y|^2
+\fr{2d'C_\gs^2}{n}.
\]
\end{lemma}

\bproof We compute that, for any orthonormal basis $v_i\in\R^{d'}$, $i=1,\ldots,d'$,
\begin{align*}
\tr[A(x )X &+A(y )Y ]
=\tr[\gs(x )X \gs^\mathrm{T}(x )+\gs(y )Y \gs^\mathrm{T}(y )]
\\&
=\sum_{i=1}^{d'}\du{(\gs(x )X \gs^\mathrm{T}(x ) +\gs(y )Y \gs^\mathrm{T}(y ))v_i,v_i}
\\&
=\sum_{i=1}^{d'}\du{X  \gs^\mathrm{T}(x ) v_i,\gs^\mathrm{T}(x )v_i}
+\du{Y \gs^\mathrm{T}(y ) v_i,\gs^\mathrm{T}(y ) v_i}
\\&
=\sum_{i=1}^{d'} \du{\bmat X \gs^\mathrm{T}(x )v_i\\ 0\emat,\bmat \gs^\mathrm{T}(x )v_i\\\gs^\mathrm{T}(y )v_i \emat}
+\du{\bmat 0\\ Y \gs^\mathrm{T}(y )v_i \emat,\bmat \gs^\mathrm{T}(x )v_i \\ \gs^\mathrm{T}(y ) v_i\emat}
\\&
=\sum_{i=1}^{d'}
\du{\bmat X \gs^\mathrm{T}(x ) v_i\\ Y \gs^\mathrm{T}(y )v_i \emat,\bmat \gs^\mathrm{T}(x )v_i \\ \gs^\mathrm{T}(y )v_i\emat }
\\
&=\sum_{i=1}^{d'}
\du{\bmat X  & 0\\0&Y
\emat
\bmat \gs^\mathrm{T}(x )v_i \\
\gs^\mathrm{T}(y )v_i\emat,\bmat \gs^\mathrm{T}(x )v_i \\ \gs^\mathrm{T}(y )v_i\emat }
\\
&\leq \sum_{i=1}^{d'} \du{\left(L \bmat I_d & -I_d \\ -I_d &I_d \emat +\fr 1n I_{2d}\right)
\bmat \gs^\mathrm{T}(x )v_i \\ \gs^\mathrm{T}(y )v_i\emat,\bmat \gs^\mathrm{T}(x )v_i \\ \gs^\mathrm{T}(y )v_i\emat }
\\
&= \sum_{i=1}^{d'} L \du{\bmat I_d & -I_d \\ -I_d &I_d \emat
\bmat \gs^\mathrm{T}(x )v_i \\ \gs^\mathrm{T}(y )v_i\emat,\bmat \gs^\mathrm{T}(x )v_i \\ \gs^\mathrm{T}(y )v_i\emat }
+\fr{1}{n}(|\gs^\mathrm{T}(x )v_i|^2+|\gs^\mathrm{T}(y ) v_i|^2)
\\
&= \sum_{i=1}^{d'} L \du{
\bmat \gs^\mathrm{T}(x )v_i- \gs^\mathrm{T}(y )v_i\\-\gs^\mathrm{T}(x )v_i+ \gs^\mathrm{T}(y )v_i\emat,\bmat \gs^\mathrm{T}(x )v_i \\ \gs^\mathrm{T}(y )v_i\emat }
+\fr{1}{n}(|\gs^\mathrm{T}(x )v_i|^2+|\gs^\mathrm{T}(y ) v_i|^2)
\\
&\leq \sum_{i=1}^{d'} L |(\gs^\mathrm{T}(x )- \gs^\mathrm{T}(y ))v_i|^2
+\fr{2d' C_\gs^2}{n}
\\
&\leq Ld'C_\gs^2|x -y |^2
+\fr{2d'C_\gs^2}{n}.
\end{align*}
This completes the proof. \eproof

We end this appendix with the following elementary lemma, which was used in the proofs of Proposition~\ref{prop1}, Theorem~\ref{thm1} and Theorem~\ref{thm Lip whole}.

\begin{lemma}\label{app lemma useful}
Let $v,w\in C(\R^d)$ and assume that the function
\
$v(x)-w(y)-L|x-y|$
\
attains a maximum at  $(\hx,\hy)\in\R^{2d}$ with $\hx\not=\hy$. Let us set $\gb:=1/|\hx-\hy|$.
Then the function
\[
v(x)-w(y)-\fr{L\gb}{2}|x-y|^2,
\qquad
(x,y)\in\Rd\times\Rd,
\]
also attains a maximum at $(\hx,\hy)$.
\end{lemma}

\bproof
The assertion directly follows from the following computation:
\[
|x-y|\leq \fr 12\left(|\hx-\hy|+\fr{|x-y|^2}{|\hx-\hy|}\right)=|\hx-\hy|+\fr{\gb}{2}(|x-y|^2-|\hx-\hy|^2).\qedhere
\]
\eproof

\smallskip

\section{Real analysis tools}\label{app real analysis}

In this appendix we collect some convergence results for integrals with respect to a sequence of measures $(\mu_n)_n$ converging to a measure $\mu$ in the sense of condition \mutwo below, which is the form in which condition {\bf (K)} enters our arguments when $\mu_n:=\nu_{y_n}$ and $\mu:=\nu_{\hy}$ for a sequence $y_n\to\hy$. The main result is Lemma~\ref{Fatou limsup}, a Fatou-type lemma for the $\limsup$ of integrals of functions which are only bounded from above by an integrable function; it is used in the proofs of Lemma~\ref{lemma L1 upper bound}, Theorem~\ref{thm1} and Proposition~\ref{prop2}. For completeness, we also derive monotone and dominated convergence theorems in the same setting.

Let $(Z,\F)$ be a measurable space and let $\mu,\, (\mu_n)_n$ be positive  measures on $Z$ satisfying
\begin{enumerate}
\item[\muone] \quad $\displaystyle\lim_{n\to +\infty}\mu_n(A)=\mu(A)\qquad\FORALL A\in\F.$
\end{enumerate}
Note that \muone readily implies that
\beq\label{app consequence cond1}
\lim_n \int_Z s\,d\mu_n=\int_Z s\,d\mu\qquad\hbox{for every simple function $s:Z\to[0,+\infty)$}.
\eeq

\begin{lemma}[Fatou's lemma for measures]\label{Fatou's lemma for measures}
Let $(f_n)_n$ be a sequence of nonnegative measurable functions from $(Z,\F)$ to $(\R,\Bor(\R))$. Let $\mu,(\mu_n)_n$
be positive measures satisfying condition \muone.
Then
\[
\int_Z \liminf_n f_n\, d\mu
\leqslant
 \liminf_n
\int_Z f_n\, d\mu_n.
\]
\end{lemma}

\bproof
Let us set $g_n(z):=\inf_{k\geq n} f_k(z)$ for all $z\in Z$ and $n\in\N$. Then $(g_n)_n$ is an increasing sequence of nonnegative functions from $Z$ to $\R$, converging pointwise to the function
\[
f(z):=\liminf_n f_n(z),\qquad z\in Z.
\]
Let $s$ be a simple function such that $0\leq s\leq f$ on $Z$. Let us set $A:=\{z\in Z\mid s(z)>0\}.$ Fix $\alpha\in (0,1)$ and set $A_n:=\{z\in Z\mid g_n(z)>\alpha s(z)\}$. Then $A_n\subseteq A_{n+1}$ for all $n\in\N$ and $A\subseteq \bigcup_n A_n$.
For every $k\leq n$, we have
\[
\int_Z f_n\,d\mu_n
\geq
\int_Z g_n\, d\mu_n
\geq
\int_{A_k} g_n\, d\mu_n
\geq
\alpha \int_{A_k} s\, d\mu_n
\to
\alpha \int_{A_k} s\, d\mu
\quad
\AS\ n\to +\infty.
\]
By sending $k\to +\infty$ and by using the fact that the sequence $(A_n)_n$ is increasing, we get
\[
\liminf_{n} \int_Z f_n\, d\mu_n
\geq
\alpha \sup_k \int_{A_k} s\, d\mu
=
\alpha \int_A s\, d\mu
=
\alpha\int_Z s\, d\mu
\quad
\FORALL \alpha\in (0,1).
\]
By sending $\alpha\to 1^-$ and by the definition of the integral of $f$, we get the assertion.
\eproof

Let us now assume that the following stronger condition holds:\medskip
\begin{itemize}
\item[\mutwo]
there exist a constant $K>0$ and an infinitesimal sequence $(\delta_n)_n$ such that, for every bounded and measurable function $f:Z\to [0,+\infty)$,

\[
\int_Z f \,d\mu_n-\delta_n K\|f\|_\infty
\leq
\int_Z f\, d\mu
\leq
\int_Z f\, d\mu_n
+\delta_n K\|f\|_\infty.
\]
\end{itemize}
Note that \mutwo implies \muone, as one can see by choosing $f=\1_A$ with $A\in\F$.
Clearly, the following holds.

\begin{lemma}\label{app lemma trivial}
Let  $f:Z\to\R$ be bounded and measurable. Then $f\in \LL^1(Z,\mu)$ if and only if $f\in \LL^1(Z,\mu_n)$ for every $n\in\N$.
\end{lemma}

We proceed to show that the convergence \eqref{app consequence cond1} can be extended to a larger class of bounded and measurable functions.

\begin{lemma}\label{app lemma trivial2}
Let  $f:Z\to [0,+\infty)$ be bounded and measurable. Then
\[
\lim_n\int_Z f\, d\mu_n =\int_Z f\,d\mu.
\]
\end{lemma}

\bproof
Without loss of generality, we can assume that $f\in \LL^1(Z,\mu)$, since otherwise the assertion trivially holds in view of Lemma~\ref{app lemma trivial}. The assertion now follows from condition \mutwo.
\eproof

Given $f:Z\to\R$, we define the functions $f^+,f^-:Z\to\R$ as
\[
f^+(z):=f(z)\vee 0\quad\AND\quad f^-(z):=(-f(z))\vee 0\qquad\FORALL\  z\in Z,
\]
so that $f=f^+-f^-$. We derive the following.

\begin{lemma}\label{app lemma trivial3}
Let $f:Z\to\R$ be a bounded and measurable function such that either $f^+$ or $f^-$ belongs to $\LL^1(Z,\mu)$. Then
\begin{enumerate}
\item[\mutwop] \quad $\displaystyle\int_Z f \,d\mu_n-{2\delta_n K}\|f\|_\infty
\leq
\int_Z f\, d\mu
\leq
\int_Z f\, d\mu_n
+2\delta_n {K}\|f\|_\infty.$
\end{enumerate}
In particular, for any such $f$ we have
\[
\lim_n\int_Z f\, d\mu_n =\int_Z f\,d\mu.
\]
\end{lemma}

\bproof
Clearly, $f^+,f^-$ are bounded and satisfy $\|f^\pm\|_\infty \leq\|f\|_\infty$. Up to replacing $f$ with $-f$, we can assume that $f^+$ belongs to $\LL^1(Z,\mu)$, and hence to $\LL^1(Z,\mu_n)$ for all $n\in\N$ by Lemma~\ref{app lemma trivial}.
By applying \mutwo to $f^+$ and $f^-$ and by using the linearity of the integral, we get \mutwop.
The last assertion is nontrivial if and only if $f\in\LL^1(Z,\mu)$. In this case, it follows from Lemma~\ref{app lemma trivial2} applied to $f^+$ and $f^-$ and the linearity of the integral.
\eproof

We are now in a position to prove a Fatou-type lemma for the $\limsup$.

\begin{lemma}[Fatou for $\limsup$]\label{Fatou limsup}
Let $\mu,(\mu_n)_n$ be measures on $(Z,\F)$ satisfying condition \mutwo.
Let $f_n, g:Z\to \R$ be measurable and bounded functions such that
\[
f_n(z)\leq g(z) \quad\text{ for all $z\in Z$
and  $n\in\N$.}
\]
Let us assume that $g\in \LL^1(Z,\mu)$.
Then
$$\limsup_n\int_Z f_n\,d\mu_n\leq \int_Z\limsup_n f_n\,d\mu.$$
 \end{lemma}

\bproof
By assumption, $f^+_n\leq g^+$, hence $f^+_n\in \LL^1(Z,\mu_n)$ for all $n\in\N$ in view of Lemma~\ref{app lemma trivial}.
This implies that $\int_Z f_n\,d\mu_n\in [-\infty,+\infty)$ for all $n\in\N$. Up to trivial cases and by possibly extracting a subsequence, we can assume that $f_n\in \LL^1(Z,\mu_n)$ for all $n\in\N$. By applying Lemma~\ref{Fatou's lemma for measures} to the functions $(g-f_n)_n$ and by taking into account Lemma~\ref{app lemma trivial3}, we infer
\begin{flalign*}
\int_Z g\,d\mu -\limsup_n \int_Z f_n\,d\mu_n
=
\liminf_n \int (g-f_n)\,d\mu_n
&\geq
\int_Z \liminf_n \big(g-f_n\big)\,d\mu\\
&=
\int_Z g\,d\mu-\int_Z \limsup_n f_n\,d\mu.
\end{flalign*}
The assertion readily follows from this since $g$ belongs to $\LL^1(Z,\mu)$.
\eproof

We continue by proving a weak version of the Monotone Convergence Theorem.

\begin{theorem}[Monotone Convergence Theorem for measures]
Let $\mu,(\mu_n)_n$ be measures on $(Z,\F)$ satisfying condition \mutwo. Let $(f_n)_n$ be an increasing sequence of nonnegative measurable functions from $Z$ to $\R$ converging pointwise to a function $f$.
Let us assume that $f$ is bounded. Then
\[
\lim_n
\int_Z f_n\, d\mu_n
=
\int_Z f\, d\mu.
\]
\end{theorem}

\bproof
By assumption \mutwo and from the fact that $\|f_n\|_\infty \leq \|f\|_\infty$, we have
\[
\int_Z f_n\, d\mu_n
\leq
\int_Z f_n\, d\mu + \delta_n K\|f\|_\infty
\qquad
\FORALL n\in\N.
\]
By taking the limsup of this inequality and by making use of the standard Monotone Convergence Theorem to handle the right-hand side term, we infer
\[
\limsup_n \int_Z f_n\, d\mu_n
\leq
\int_Z f\, d\mu.
\]
The assertion follows in view of Lemma~\ref{Fatou's lemma for measures}.
\eproof

Finally, we prove a form of the Dominated Convergence Theorem adapted to the case of varying measures.

\begin{theorem}[Dominated Convergence Theorem for measures]
Let $\mu,(\mu_n)_n$ be measures on $(Z,\F)$ satisfying condition \mutwo. Let $(f_n)_n,\,f,\,g$ be measurable functions from $Z$ to $\R$ such that:
\begin{itemize}
\item[\em(i)]\ \ $|f_n(z)|\leq g(z)\quad\FORALL z\in Z\AND n\in\N$;\smallskip
\item[\em(ii)]\ \ $g$ is bounded and in $\LL^1(Z,\mu)$;\smallskip
\item[\em(iii)]\ \ $\lim_n f_n(z)=f(z)$ for all $z\in Z$.
\end{itemize}
Then
\[
\lim_n
\int_Z f_n\, d\mu_n
=
\int_Z f\, d\mu.
\]
\end{theorem}

\bproof
By conditions (i)--(ii) and Lemma~\ref{app lemma trivial}, we have $\|f_n\|_\infty\leq\|g\|_\infty$ and
$f_n\in\LL^1(Z,\mu_n)$ for each $n\in\N$. By Lemma~\ref{app lemma trivial3}, condition \mutwo holds with $f_n$ in place of $f$, hence
\beq\label{app eq dominated convergence}
\left| \int_Z f_n\,d\mu_n-\int_Z f_n\,d\mu\right|
\leq
2\delta_n K\|g\|_\infty
\qquad
\FORALL n\in\N.
\eeq
By the standard Dominated Convergence Theorem we have
\[
\lim_n \int_Z f_n\,d\mu =\int_Z f\,d\mu.
\]
By taking the limsup of \eqref{app eq dominated convergence} as $n\to +\infty$ we get the assertion.
\eproof

\end{appendix}

\bibliography{discount}
\bibliographystyle{siam}

\end{document}